\ifdefined\pdfminorversion
\fi
\ifdefined\pdfobjcompresslevel
\fi
\ifdefined\pdfgentounicode
  \input{glyphtounicode}
\fi
\documentclass[11pt,reqno]{amsart}
\usepackage[T1]{fontenc}
\usepackage{lmodern}
\usepackage{amsmath,amssymb,amsthm,mathtools}
\usepackage{microtype,needspace}
\DeclareMicrotypeSet[expansion]{papertext}{encoding=T1}
\UseMicrotypeSet[expansion]{papertext}
\usepackage{geometry}
\usepackage[colorlinks=true,linkcolor=blue,citecolor=blue,urlcolor=blue]{hyperref}
\newcommand{\papertitlelink}[2]{\href{https://doi.org/#1}{#2}}
\makeatletter
\NewCommandCopy\paper@nativecite\cite
\RenewDocumentCommand{\cite}{o m}{%
  \begingroup
  \IfNoValueTF{#1}{\def\paper@printed{\paper@nativecite{#2}}}%
                   {\def\paper@printed{\paper@nativecite[#1]{#2}}}%
  \in@{,}{#2}%
  \ifin@ \paper@printed
  \else \hyper@link{cite}{cite.#2}{\begin{NoHyper}\paper@printed\end{NoHyper}}%
  \fi\endgroup}
\renewcommand{\eqref}[1]{\textup{\hyperref[#1]{\tagform@{\ref*{#1}}}}}
\makeatother
\newtheorem{theorem}{Theorem}[section]
\newtheorem{proposition}[theorem]{Proposition}
\newtheorem{lemma}[theorem]{Lemma}
\newtheorem{corollary}[theorem]{Corollary}
\theoremstyle{remark}

\newcommand{\B}{\mathbb B}
\newcommand{\D}{\mathbb D}
\newcommand{\Sph}{\mathbb S}
\newcommand{\M}{\mathcal M}
\newcommand{\N}{\mathcal N}
\newcommand{\Sz}{\mathcal S}
\newcommand{\Id}{\mathrm{Id}}

\newcommand{\ind}{\mathbf 1}
\newcommand{\dd}{\,d}
\allowdisplaybreaks

\newcommand{\manuscriptrevision}{112}
\hypersetup{
  pdftitle={Sharp weighted endpoints for the spherical Szeg\H{o} projection and related singular integrals},
  pdfauthor={Chunxu Xu},
  pdfsubject={Revised manuscript, version \manuscriptrevision}
}
\title[Weighted endpoints for the spherical Szeg\H{o} projection]
  {Sharp weighted endpoints for the spherical\\
   Szeg\H{o} projection and related singular integrals}

\author[Chunxu Xu]{Chunxu Xu}
\newcommand{\xuinstitution}{School of Science, Nanjing Forestry University}
\newcommand{\xulocation}{Nanjing 210037, P.R. China}
\newcommand{\xuemail}{xuchunxu1968385450@foxmail.com}
\address{\xuinstitution, \xulocation}
\email{\xuemail}
\thanks{\textit{Email}\enspace\href{mailto:\xuemail}{\xuemail}\nopunct}
\makeatletter
\renewcommand{\@setauthors}{%
  \par\nobreak\vspace{1.15\baselineskip}%
  \begingroup
    \centering\normalfont\normalsize
    \authors\par
    \nobreak\smallskip
    \small\xuinstitution\\
    \xulocation\par
  \endgroup}
\let\@setaddresses\relax
\makeatother
\newcommand{\paperclassification}{32A25, 42B20, 46L52}
\newcommand{\paperkeywords}{Szeg\H{o} projection, maximal truncations, $A_1$ weights, noncommutative weak type}
\date{}
\begin{document}
\begin{abstract}
On the unit sphere in $\mathbb C^n$, $n\ge2$, the Szeg\H{o} projection on
operator-valued functions has weak type $(1,1)$ for a positive scalar weight $w$
exactly when $w\in A_1$. The same condition characterizes a common projection
estimate for the radial family. For $A\ge2$ the supremum of either weak constant
over $[w]_{A_1}\le A$ has order $A\log(e+A)$, uniformly over nonzero semifinite
von Neumann algebras. Smooth weights and scalar indicators give the lower bound.
Two sequences of smooth weights with comparable $A_1$ and Fujii--Wilson $A_\infty$
characteristics have weak constants differing by a logarithmic factor.

For H\"older kernels with the standard size bound, bounded column integrals over annuli
and uniformly $L^2$-bounded scalar truncations, one projection controls hard truncations
and regularizations with Poisson-type errors. For $1<s\le2$ and positive $u\in L^s$,
the weak constant from $(M(u^s))^{1/s}$ to $u$ is at most $C\log(e+s/(s-1))$,
where $M$ is the uncentered maximal operator. For the Szeg\H{o} projection a single
target $u$ attains this order for all $1<s\le2$ and gives an unbounded map from
$L^1(Mu)$ to weak $L^1(u)$, although $u,Mu\in L^p$ for every $1\le p<\infty$.
Separated tests characterize full logarithmic growth. For each $0<\alpha<1$ some kernel has hard-truncation growth $A(\log(e+A))^\alpha$.
We give two-weight criteria for decreasing profiles and exact boundary $L^2$ norms
for powers transverse to a complex subsphere.
\end{abstract}
\maketitle
\raggedbottom

\begingroup
\small
\noindent\textit{2020 Mathematics Subject Classification.}\enspace\paperclassification.\par
\par
\endgroup

\section{Introduction}
Let $\B^n$ be the unit ball in $\mathbb C^n$, $n\ge2$, and let its boundary
$\Sph$ carry normalized surface measure $\sigma$. The Szeg\H{o} projection $\Sz$ is the orthogonal projection in
$L^2(\sigma)$ onto $H^2(\Sph)$, the closure of the holomorphic polynomials.
With $\langle x,y\rangle=\sum_{j=1}^nx_j\overline{y_j}$, its radial approximants are
\begin{equation}\label{eq:kernel}
 \Sz_r F(x)=\int_\Sph K_r(x,y)F(y)\,d\sigma(y),\qquad
 K_r(x,y)=(1-r\langle x,y\rangle)^{-n}\quad(0<r<1).
\end{equation}
Write $\Sz_1=\Sz$ and $K=K_1$ off the diagonal (Rudin~\cite{RudinBall}).
On matrices the kernel acts entrywise against $\sigma$. Which scalar weights control
the large singular values of $\Sz F$? How much weighted trace must be discarded to
bound every $\Sz_rF$ on the same subspace at each point? We seek estimates independent
of the matrix size.

\subsection*{The one-weight endpoint}
A weight is a measurable scalar function that is positive and finite $\sigma$-almost
everywhere. On the compact sphere local integrability is equivalent to integrability.
Put $\rho(x,y)=|1-\langle x,y\rangle|^{1/2}$, $Q=2n$ and $D_0=\sqrt2$.
The metric $\rho$ has homogeneous dimension $Q$ and diameter $D_0$.
Write $B(x,t)=B_\rho(x,t)=\{y:\rho(x,y)<t\}$ and $cB(x,t)=B(x,ct)$ for $c,t>0$.
A ball of radius greater than $D_0$ is the whole sphere.
Write $\ind_E$ for the indicator of $E$, $w(E)=\int_Ew\,d\sigma$, and
$\langle f\rangle_E=\sigma(E)^{-1}\int_Ef\,d\sigma$ for $\sigma(E)>0$. Set
\[
 [w]_{A_1}=\sup_B\frac{\langle w\rangle_B}{\operatorname*{ess\,inf}_B w},
 \qquad
 [w]_{A_p}=\sup_B\langle w\rangle_B
       \langle w^{-1/(p-1)}\rangle_B^{p-1}\quad(1<p<\infty).
\]
Essential infima use $\sigma$. A positive numerator over zero has value $+\infty$.
For $1\le p<\infty$, $w\in A_p$ means $[w]_{A_p}<\infty$. The whole-sphere ball
then gives $w\in L^1(\sigma)$. For nonnegative quantities, $X\lesssim_n Y$ means
$X\le C_nY$, and $X\asymp_n Y$ means $X\lesssim_n Y$ and $Y\lesssim_n X$. Subscripts specify
the permitted dependence of the comparison constants.

For the scalar Cauchy integral on the ball, Lee and Rim~\cite{LeeRim} characterized
strong $L^p$ boundedness by $A_p$ for $1<p<\infty$. On bounded strongly pseudoconvex domains,
Wagner and Wick~\cite{WagnerWick} proved weighted strong estimates. Stockdale and
Wagner~\cite[Theorem~1.4]{StockdaleWagner} proved the scalar weak $(1,1)$ bound for
$A_1$ weights on $C^3$ boundaries. Duong, Lanzani, Li and
Wick~\cite[Theorem~1.1]{DuongLanzaniLiWick} obtained a quantitative $L^2$ bound
on $C^2$ boundaries for projections defined by Leray--Levi type measures.
Here we treat both the boundary operator and the whole radial family on
operator-valued inputs.

Fix a nonzero von Neumann algebra $\M$ with a normal faithful semifinite trace $\tau$.
Use the algebra and traces
\[
 \N=L^\infty(\Sph)\bar\otimes\M,\qquad
 \Phi_w(F)=\int_\Sph \tau(F(x))w(x)\,d\sigma(x)\quad(F\ge0).
\]
Put $L^p(w)=L^p(\N,\Phi_w)$, $\|F\|_{p,w}=\Phi_w(|F|^p)^{1/p}$ for $1\le p<\infty$,
$L^p_0=L^p(\N,\Phi_1)$ and $L^p(\M)=L^p(\M,\tau)$.
For a closed densely defined operator $X$ affiliated with $\N$, write
\[
 d_{t,w}(X)=\Phi_w\big(\ind_{(t,\infty)}(|X|)\big),\qquad
 \|X\|_{1,\infty(w)}=\sup_{t>0}t\,d_{t,w}(X).
\]
Here $\ind_{(t,\infty)}(|X|)$ is the spectral projection of $(X^*X)^{1/2}$ above $t$.
Finite quasi-norm defines $L^{1,\infty}(w)$. On $L^2_0$ each $\Sz_r$, $0<r\le1$,
is the scalar operator tensored with the identity on $L^2(\M)$.
A \emph{finite-corner test} is a bounded $F=pFp\in\N$ with a constant projection
$p\in\M$ of finite trace. Such tests belong to $L^2_0$. We take only tests of finite
source norm. The norm $\|\cdot\|_\infty$ on $\N$ is the operator norm.

For a source weight $v$ and a target weight $u$, let $W(v,u)$ be the infimum of the
constants $C\ge0$ such that $\|\Sz F\|_{1,\infty(u)}\le C\|F\|_{1,v}$ on these tests.
Let $V(v,u)$ be the infimum of the $C\ge0$ such that for every test $F$ and $\lambda>0$
there exists a projection $e\in\N$ satisfying
\begin{equation}\label{eq:cut}
 \sup_{0<r<1}\|e\Sz_rF e\|_\infty\le\lambda,\qquad
 \lambda\Phi_u(1-e)\le C\|F\|_{1,v}.
\end{equation}
We call $e$ a \emph{common cut}. For $m\times m$ matrices with the usual trace,
$\Phi_u(1-e)=\int_\Sph(m-\operatorname{rank}e(x))u(x)\,d\sigma(x)$.
Thus one may discard directions depending on $x,F,\lambda$, using the same $e(x)$
at every radius. For scalars the discarded directions form a single exceptional set.
For nonempty $J\subset(0,1)$, $V_J(v,u)$ restricts \eqref{eq:cut} to $r\in J$.
Write $W(w)=W(w,w)$, $V(w)=V(w,w)$ and $V_J(w)=V_J(w,w)$. Throughout, the
infimum of an empty set of admissible constants is $+\infty$.

\begin{theorem}\label{thm:generalnecessity}
For every scalar weight $w$ on $\Sph$ one has
\[
 w\in A_1\quad\Longleftrightarrow\quad W(w)<\infty
 \quad\Longleftrightarrow\quad V(w)<\infty .
\]
For $w\in A_1$, with constants independent of $\M$,
\begin{equation}\label{eq:central}
 c_n[w]_{A_1}\ \le\ W(w)\ \le\ 2V(w)\
 \le\ C_n[w]_{A_1}[w]_{A_2}.
\end{equation}
The boundary operator extends uniquely from tests to $L^1(w)\to L^{1,\infty}(w)$ with weak constant $W(w)$.
The infimum in \eqref{eq:cut} remains $V(w)$ when $u=v=w$, $F$ ranges over $L^1(w)$,
and $r=1$ is included. For nonempty $J\subset(0,1)$,
\[
 V_J(w)<\infty\quad\Longleftrightarrow\quad
 \begin{cases}
 w\in A_1, & \sup J=1,\\
 w(\Sph)<\infty\ \text{and}\ \operatorname*{ess\,inf}_{\Sph}w>0, & \sup J<1 .
 \end{cases}
\]
\end{theorem}
For necessity, normalized indicators of shrinking balls recover the kernel column
$K(\cdot,y)$. Its modulus is $\rho(\cdot,y)^{-Q}$, so its weak distribution tests
ball averages. To measure the sharp growth once $w\in A_1$, keep $\M$ fixed and put
\[
 \mathcal W_\M(A)=\sup_{[w]_{A_1}\le A}W(w),\qquad
 \mathcal V_\M(A)=\sup_{[w]_{A_1}\le A}V(w)\qquad(A\ge1).
\]
In Euclidean space Lerner, Ombrosi and P\'erez~\cite[Theorem~1.1]{LernerOmbrosiPerez}
proved the scalar upper bound $CA\log(e+A)$, and Lerner, Nazarov and
Ombrosi~\cite[Theorem~1.1]{LernerNazarovOmbrosi} proved the matching lower bound
for the Hilbert transform. We obtain both bounds on the sphere. The lower bound
comes from indicators of unions of balls whose centers lie on a real circle.

The same tests detect the failure of a two-weight estimate. Let
$Mf(x)=\sup_{B\ni x}\langle|f|\rangle_B$ be the uncentered maximal function and put $M_su=(M(u^s))^{1/s}$ for $1\le s\le2$.
Reguera and Thiele~\cite{RegueraThiele} proved failure with source $Mu$ and target $u$
for the Hilbert transform, and Criado and Soria~\cite{CriadoSoria} treated Euclidean
homogeneous singular kernels. On the sphere we ask how the best estimate with source
$M_su$ deteriorates as $s\downarrow1$, and whether one target exhibits the full loss.
\begin{theorem}\label{thm:logarithmic}
Fix a nonzero semifinite von Neumann algebra $\M$. For $1<s\le2$ write $s'=s/(s-1)$.

\textup{(i)} For $A\ge2$,
\begin{equation}\label{eq:sharp-scalar-growth}
 \mathcal W_{\M}(A)\asymp_n\mathcal V_{\M}(A)
                  \asymp_n A\log(e+A).
\end{equation}
Smooth strictly positive weights suffice for the lower bound.

\textup{(ii)} For $1<s\le2$, every positive $u$ with $u^s\in L^1(\sigma)$ satisfies
\[
 W(M_su,u)\le2V(M_su,u)\le C_n\log(e+s').
\]
For each $s$ some smooth strictly positive $u_s$ satisfies $W(M_su_s,u_s)\ge c_n\log(e+s')$.

\textup{(iii)} There is a single positive $u$, with $u,Mu\in L^p(\sigma)$ for every $1\le p<\infty$, such that
\[
 W(M_su,u)\asymp_n V(M_su,u)\asymp_n\log(e+s')\quad(1<s\le2),
 \qquad W(Mu,u)=\infty .
\]
There are also smooth positive pairs $(v,u)$ with $Mu\le v$ and arbitrarily large $W(v,u)$.

All lower bounds use scalar indicators times a nonzero finite-trace projection. The upper bounds hold on the full source spaces and include $r=1$ on the common projection. The constants are independent of $\M$.
\end{theorem}

For $w\in A_1$, write $[w]_{A_\infty}=\sup_B w(B)^{-1}\int_B M(w\ind_B)\,d\sigma$
for its Fujii--Wilson characteristic. To see the role of the supremum in part~\textup{(i)},
consider the two sequences of smooth weights in \eqref{eq:smooth-weight-comparison}.
For $L=2^{QJ}$, $J\to\infty$, both characteristics have order $L$ on each sequence.
Their weak constants have orders $L\log(e+L)$ and $L$, respectively.
The dependence on a restricted set of radii is given in \eqref{eq:restricted-growth}.

\subsection*{Truncations of spherical kernels}
For the upper bound in Theorem~\ref{thm:logarithmic} we split the input into levels
of $M_su$. On each target level, integrating weak $L^1$ and strong $L^2$ bounds for
the spectral tails gives the logarithmic cost of a common cut. This argument also
applies to the kernels below. For Euclidean truncations Hong, Lai and Xu~\cite[Theorem~1.1]{HongLaiXu}
derived the unweighted weak endpoint from size, an order-two integral H\"ormander
condition and a noncommutative strong maximal bound. Hong, Lai, Ray and
Xu~\cite[Theorem~1.1(i),(ii)]{HongLaiRayXu} obtained the requisite strong bounds for
standard nonconvolution kernels. On the real line Ga{\l}\k{a}zka, Jiao, Os\k{e}kowski and
Wu~\cite{Galazka} proved weighted strong maximal truncation bounds for a class of odd
convolution kernels and $1<p<\infty$. For $A_1$ weights, Fan, Jiao, Wu and
Zhou~\cite[Theorem~1.3]{FanJiaoWuZhou} use a weighted strong maximal bound and
integral regularity with a weight-dependent exponent. Our hypotheses on the sphere
use individual scalar $L^2$ truncation bounds and cancellation of the kernel columns.

Write $d=\rho(x,y)$. For a measurable scalar kernel $k$ off
the diagonal and $h>0$, let $U_h$ have kernel $\ind_{\{d>h\}}k(x,y)$.
For $\alpha>0$ write
\[
 p_h^\alpha(x,y)=\frac{h^\alpha}{(h+\rho(x,y))^{Q+\alpha}} .
\]
For the general kernel estimates, fix $0<\beta\le1$ and $\Lambda>0$. Suppose $|k(x,y)|\le\Lambda d^{-Q}$ and,
whenever $\rho(x,x')\le d/2$,
\begin{equation}\label{eq:class-holder}
 |k(x,y)-k(x',y)|+|k(y,x)-k(y,x')|
 \le \Lambda d^{-Q}\big(\rho(x,x')/d\big)^\beta .
\end{equation}
The size and H\"older bounds are imposed on a representative off the diagonal.
These bounds give joint continuity there. Full support of $\sigma$ makes this representative unique. Suppose also that
\begin{equation}\label{eq:class-annuli}
 \sup_{0<h\le1}\|U_h\|_{L^2(\sigma)\to L^2(\sigma)}\le\Lambda,\qquad
 \sup_{0<b<c}\operatorname*{ess\,sup}_{y\in\Sph}
 \left|\int_{b<\rho(z,y)\le c} k(z,y)\,d\sigma(z)\right|\le\Lambda .
\end{equation}
For each $0<h\le1$ take any collection of measurable scalar kernels
$k_{h,\theta}$ satisfying
\begin{equation}\label{eq:class-error}
 |k_{h,\theta}(x,y)-\ind_{\{d>h\}}k(x,y)|
 \le\Lambda p_h^\beta(x,y).
\end{equation}
For each $h$, let $\Theta_h$ index these kernels and $T_{h,\theta}$ their integral operators.
The $\sigma\times\sigma$-null set in \eqref{eq:class-error} may depend on $(h,\theta)$.
In the next estimate the supremum runs over $0<h\le1$, $\theta\in\Theta_h$, after taking each operator norm.
We allow empty $\Theta_h$ and assign zero to an empty supremum of norms.
\begin{theorem}\label{thm:scalar-kernel-criterion}
Assume the size bound above and \eqref{eq:class-holder}--\eqref{eq:class-error}. Let $1<s\le2$, $s'=s/(s-1)$, $u>0$,
$u^s\in L^1(\sigma)$ and $F\in L^1(M_su)$. For every $\lambda>0$
there is a projection $e\in\N$ satisfying
\begin{equation}\label{eq:class-conclusion}
 \begin{gathered}
 \max\!\left\{\sup_{0<h\le1}\|eU_hFe\|_\infty,\
                \sup_{h,\theta}\|eT_{h,\theta}Fe\|_\infty\right\}\le\lambda,\\
 \lambda\Phi_u(1-e)\le C_{n,\beta}\Lambda\log(e+s')\|F\|_{1,M_su}.
 \end{gathered}
\end{equation}
The constant is independent of $\M$. The same cut controls every weak operator
limit of a sequence from this family on scalar $L^2(\sigma)$. Each limit is first
tensored with the identity on $L^2(\M)$. Its weak $(1,1)$ extension to $L^1_0$
acts on $L^1(M_su)$ since $M_su\ge\|u\|_{L^s(\sigma)}>0$.
\end{theorem}

For $F\in L^1(w)$ and $w\in A_1$,
Theorem~\ref{thm:scalar-kernel-criterion} bounds $\Phi_w(1-e)$ by
$C_{n,\beta}\Lambda[w]_{A_1}\log(e+[w]_{A_\infty})\|F\|_{1,w}/\lambda$.
The corresponding scalar Euclidean estimate is due to Hyt\"onen and
P\'erez~\cite[Corollary~1.4]{HytonenPerezMaximal}. For the Szeg\H{o} projection this yields
\begin{equation}\label{eq:mixed-endpoint}
 c_n[w]_{A_1}\le W(w)\le2V(w)
 \le C_n[w]_{A_1}\min\big\{[w]_{A_2},\,\log(e+[w]_{A_\infty})\big\}.
\end{equation}

Which kernels attain the logarithmic order? For a family $\mathcal T$ let
$V_{\mathcal T}(v,u)$ denote the common-cut constant in \eqref{eq:cut} for its members,
and put $\mathcal V_{\mathcal T}(A)=\sup_{[w]_{A_1}\le A}V_{\mathcal T}(w,w)$
in a fixed algebra. For $\mathcal U=\{U_h:0<h\le1\}$ set $U^*f=\sup_{0<h\le1}|U_hf|$.
Its scalar constant is
\[
 \mathfrak V_k(A)=\sup_{[w]_{A_1}\le A}
 \|U^*\|_{L^1(w\,d\sigma)\to L^{1,\infty}(w\,d\sigma)} .
\]
It equals $\mathcal V_{\mathcal U}(A)$ for $\M=\mathbb C$, as proved after
\eqref{eq:interior-radii}. We characterize its growth by tests with separated supports.
Fix a continuous function $\chi:[0,\infty)\to[0,1]$, zero on \([0,1]\) and one on
\([2,\infty)\). Let \(T^\chi_h\) have kernel
\(k^\chi_h(x,y)=\chi(\rho(x,y)/h)k(x,y)\), extended by zero on the diagonal.
For \(t\ge2\) set \(s_t=t/(t-1)\). Take disjoint compact sets \(E,G\)
of positive measure, a bounded probability density \(g\ge0\) supported
on \(E\), a nonempty finite list of scales \(h_j\in(0,1]\), and a scalar \(f\in L^1(\sigma)\)
supported on $G$. Support restrictions on densities and functions mean vanishing almost everywhere
outside the indicated set. Let $D_k(t)$ be the supremum of
\begin{equation}\label{eq:test}
  \frac{\displaystyle\min_{x\in E}\max_j |T^\chi_{h_j} f(x)|}
       {\displaystyle\int_G |f| M_{s_t}g\dd\sigma}
\end{equation}
over all such data with $f\ne0$, allowing the data to depend on $t$.
Continuity gives the minimum, and the whole-sphere average gives
$1=\|g\|_1\le\|g\|_{s_t}\le M_{s_t}g\le\|g\|_\infty$, so the denominator is finite and positive.

\begin{theorem}\label{thm:sharpness-criterion}
Assume $|k(x,y)|\le\Lambda\rho(x,y)^{-Q}$ and \eqref{eq:class-holder}--\eqref{eq:class-annuli}. Then the hard truncations satisfy
\begin{equation}\label{eq:iff}
 \mathfrak V_k(A)\asymp A\log(e+A)\ (A\to\infty)
 \quad\Longleftrightarrow\quad
 \liminf_{t\to\infty}\frac{D_k(t)}{\log t}>0 .
\end{equation}
The testing condition is also equivalent to $cA\log(e+A)\le\mathcal V_{\mathcal U}(A)\le CA\log(e+A)$ for all $A\ge A_0$ and all nonzero semifinite algebras, with $c,C,A_0$ depending only on the kernel and the dimension.
\end{theorem}
Section~\ref{sec:sharp-tests} shows that indicators and dyadic scales suffice in this
criterion. Attenuating the kernel on disjoint balls gives every intermediate
logarithmic power in the next theorem.

\begin{theorem}\label{thm:intermediate}
For every $0<\alpha<1$ there exists a spherical kernel $k_\alpha$ satisfying the size bound and \eqref{eq:class-holder}--\eqref{eq:class-annuli} with the following property. For every family $\mathcal T$ satisfying \eqref{eq:class-error} for $k_\alpha$ and having members at arbitrarily small scales,
\[
 \mathcal V_{\mathcal T}(A)\asymp A\bigl(\log(e+A)\bigr)^\alpha
 \qquad(A\ge2).
\]
The lower constant depends only on $n$ and $\alpha$. The upper constant may also depend on the common error bound and exponent in \eqref{eq:class-error}. Both are uniform in $A$ and $\M$.
Moreover, $\rho(x,y)^Q|k_\alpha(x,y)|$ tends uniformly to zero as $\rho(x,y)\downarrow0$.
\end{theorem}

Table~\ref{tab:orders} places these kernels between the two cases for H\"older multiples of $K$.

\begin{table}[!ht]
\caption{Sharp common projection constants for hard truncations, $A\ge2$. In the amplitude rows, $0\ne a$ is H\"older continuous on $\Sph\times\Sph$.}\label{tab:orders}
\centering\small
\begin{tabular}{@{}lll@{}}
\hline
Kernel & Order & Result \\
\hline
$aK$, $a(y,y)=0$ for every $y$ & $A$ & Corollary~\ref{cor:amplitude-sharp} \\
$k_\alpha$ constructed for each $0<\alpha<1$ & $A(\log(e+A))^\alpha$ & Theorem~\ref{thm:intermediate} \\
$aK$, $a(y,y)\ne0$ for some $y$ & $A\log(e+A)$ & Corollary~\ref{cor:amplitude-sharp} \\
\hline
\end{tabular}
\end{table}

\subsection*{Radial targets and power weights}
Part~\textup{(iii)} of Theorem~\ref{thm:logarithmic} gives a fixed pair for which the
necessary ball test holds and the weak estimate fails. More precisely, set
\[
 \mathcal A(v,u)=\sup_B\frac{\langle u\rangle_B}{\operatorname*{ess\,inf}_B v}
               =\|Mu/v\|_\infty .
\]
Lemma~\ref{lem:necessary} gives $\mathcal A(v,u)\lesssim_n W(v,u)$, and the
counterexample has $\mathcal A(v,u)=1$. If at most $N$ sets $\{2^j\le v<2^{j+1}\}$, $j\in\mathbb Z$, have positive measure,
the worst boundary constant under $\mathcal A(v,u)\le1$ has order $1+\log N$
(Theorem~\ref{thm:weight-entropy}). Decreasing radial targets give a class where ball
testing suffices. Edmunds and Kokilashvili~\cite{EdmundsKokilashvili} studied a related
strong-type problem for Euclidean radial factors.

\begin{theorem}\label{thm:radial-pair}
Let $\mu$ be a nonzero finite positive Borel measure on $\Sph$ with support $E$. Assume that for some $\kappa\ge1$ and $0\le d<2n$,
\begin{equation}\label{eq:center-growth}
 \mu(B(\eta,s))\le\kappa(s/t)^d\,\mu(B(\eta,t))
 \qquad(\eta\in E,\ 0<t\le s).
\end{equation}
Let $\psi:[0,D_0]\to[0,\infty]$ be nonincreasing and suppose that $u(x)=\int_E\psi(\rho(x,\xi))\,d\mu(\xi)$ is positive almost everywhere and integrable. For every positive locally integrable source weight $v$,
\begin{equation}\label{eq:pair}
 c_n\mathcal A(v,u)\ \le\ W(v,u)\ \le\ 2V(v,u)\
 \le\ C_{n,d,\kappa}\mathcal A(v,u).
\end{equation}
If $\mathcal A(v,u)<\infty$, the common projection estimate holds on all of $L^1(v)$ and includes the boundary operator. All constants are independent of the algebra.
\end{theorem}
Taking $\mu=\delta_\xi$ gives Theorem~\ref{thm:radial-pair} with $d=0$ and $\kappa=1$.
In particular, a decreasing point power has linear one-weight growth. The scalar
Euclidean analogue for maximal singular integrals is due to
Buckley~\cite[Theorem~2.14(i)]{Buckley}.

Fix $\xi\in\Sph$. Set $h(x)=|1-\langle x,\xi\rangle|$ and $w_\alpha=h^\alpha$ off
$\{\xi\}$. For every $\alpha\in\mathbb R$ take operator norms over nonzero finite-corner
tests of finite source norm, allowing value $+\infty$. Let $N_{p,\alpha}$ denote the
$L^p(w_\alpha)$ norm of $\Sz$. For $1<p<\infty$ and a nonempty finite
$I\subset(0,1]$, put $T_IF=(\Sz_rF)_{r\in I}$. We use the simultaneous factorization norm
\[
 \|(X_i)\|_{L^p(w;\ell_\infty(I))}
 =\inf_{X_i=a y_i b}
       \|a\|_{2p,w}\big(\max_{i\in I}\|y_i\|_\infty\big)\|b\|_{2p,w},
 \quad a,b\in L^{2p}(w),\quad y_i\in\N .
\]
Let $N^*_{p,\alpha}$ be the supremum of the corresponding operator norms of $T_I$
over the finite nonempty $I\subset(0,1)$.

\begin{theorem}\label{thm:strong}
For the point power $w_\alpha$, each of $W(w_\alpha)$ and $V(w_\alpha)$ is finite exactly when $-n<\alpha\le0$. In this range,
\begin{equation}\label{eq:weak-main}
 W(w_\alpha)\asymp_n V(w_\alpha)\asymp_n [w_\alpha]_{A_1}
 \asymp_n (n+\alpha)^{-1}.
\end{equation}
For $1<p<\infty$ the norms $N_{p,\alpha}$ and $N^*_{p,\alpha}$ are finite exactly when
\begin{equation}\label{eq:range}
 -n<\alpha<n(p-1).
\end{equation}
In this range,
\begin{equation}\label{eq:strong-main}
 N_{p,\alpha}\asymp_{n,p} N^*_{p,\alpha}
 \asymp_{n,p} \frac1{n+\alpha}+\frac1{n(p-1)-\alpha}.
\end{equation}
The comparisons are uniform in the pole $\xi$ and the algebra $\M$.
\end{theorem}
Sections~\ref{sec:general} and~\ref{sec:logarithmic} prove the $A_1$ characterization
and the lower bounds. Section~\ref{sec:bump} constructs the common projection.
For $w\in A_1$ and $F\in L^1(w)$ the radial and hard limits are $\Sz F$ and
$\Sz F-\tfrac12 F$, respectively. On a common projection of arbitrarily small
discarded $\Phi_w$-trace, both compressed differences tend to zero in operator norm
(Corollary~\ref{cor:hard-normalization}).
Section~\ref{sec:sharp-tests} proves the testing criterion and constructs the intermediate
examples. Sections~\ref{sec:profiles} and~\ref{sec:point-powers} treat radial profiles
and point powers. Section~\ref{sec:subspace} computes the exact boundary $L^2$ norm
for powers transverse to a complex subsphere.

\section{Radial kernels and the one-weight endpoint}\label{sec:general}
Testing $\Sz$ on shrinking balls gives the necessary $A_1$ condition. For sufficiency
we use a dyadic Calder\'on--Zygmund decomposition as in Cadilhac, Conde-Alonso and
Parcet~\cite[Section~1]{CadilhacCondeParcet}. A weighted $L^2$ estimate controls the
good part. Integrating the radial derivative of the kernel gives one positive majorant
for the mean-zero terms.

\subsection{Kernel variation and strong estimates}\label{sec:geometry}
At $r=0$ put $\Sz_0F=\int_\Sph F\,d\sigma$, so $K_0=1$.
By Xia~\cite[Example~1.1]{Xia}, $\rho$ is a metric and its balls satisfy
\begin{equation}\label{eq:balls}
 \sigma(B_\rho(x,s))\asymp_n\min\{s^{2n},1\}.
\end{equation}
Write $b(t)=\sigma(B_\rho(\xi,t))$, independent of $\xi$ by unitary invariance. The first coordinate $y\mapsto y_1$ sends $\sigma$ to
\begin{equation}\label{eq:push}
 d\mu_n(w)=(n-1)(1-|w|^2)^{n-2}\,dA(w)\qquad(w\in\D),
\end{equation}
where $dA$ is normalized area measure on the unit disk $\D$. Indeed, in the parametrization $y=(r e^{i\varphi},\sqrt{1-r^2}\,\eta)$, $\eta\in\partial\B^{n-1}$, the radial, angular and $2n-3$ fiber directions are orthogonal. Their length factors are $(1-r^2)^{-1/2}$, $r$ and $\sqrt{1-r^2}$, respectively. Normalizing their product gives \eqref{eq:push}. After rotating $\xi$ to $e_1=(1,0,\ldots,0)$, the level set $\rho(y,\xi)=t$ maps into the circle $|1-y_1|=t^2$, which has planar area zero. Thus $b$ is continuous and $b(t)=1$ for $t\ge D_0$. At the diameter the open ball
omits precisely $-\xi$. This distinction matters for the center measures in
Section~\ref{sec:centers}, which may have atoms.

\begin{lemma}\label{lem:variation}
Let $c\in\Sph$, $s>0$, $R=\rho(x,c)$ and $R\ge Ls$, where $L$ is a sufficiently large dimensional constant. Then
\begin{equation}\label{eq:variation}
 \int_0^1\sup_{y\in B_\rho(c,s)}
 \big|\partial_r K_r(x,y)-\partial_r K_r(x,c)\big|\dd r
 \le C_n\,\frac{s}{R}\,R^{-2n}.
\end{equation}
In particular, $|K_r(x,y)-K_r(x,c)|\le C_nsR^{-2n-1}$ for $y\in B_\rho(c,s)$ and $0\le r\le1$, and $|K_r(x,y)|\le C_n\rho(x,y)^{-2n}$ off the diagonal. These bounds also hold with the kernel variables interchanged.
\end{lemma}
\begin{proof}
In this proof $0\le r\le1$. For $|v|\le1$, we have $|1-rv|\asymp(1-r)+|1-v|$. For $r\ge1/2$
this follows from $1-rv=(1-r)+r(1-v)$ and $\operatorname{Re}(1-v)\ge0$.
For $r<1/2$ both sides are comparable to one. This proves the size bound.

Put $u=\langle x,y\rangle$ and $u_0=\langle x,c\rangle$.
Since $1-|u_0|^2\le2|1-u_0|=2R^2$, the components of $x$ and $y$
perpendicular to $c$ have norms at most $\sqrt{2}R$ and $\sqrt{2}s$,
respectively. Since
$|1-\langle c,y\rangle|\le s^2$, it follows that
$|u-u_0|\le s^2+2sR$. Choose $L$ so that the last bound is at most
$R^2/2$. Then $|1-v|\asymp R^2$ throughout the segment from $u_0$ to $u$.
On this segment the derivative in $v$ of $nv(1-rv)^{-n-1}$
is bounded by $C_n((1-r)+R^2)^{-n-2}$. The integrand in \eqref{eq:variation} is therefore at most
$C_nsR((1-r)+R^2)^{-n-2}$. Its integral is at most $C_nsR^{-2n-1}$.
Since $K_0=1$, integration up to any $r\le1$ also gives the undifferentiated
estimate. It extends to $\rho(y,c)\le R/2$. Indeed, if
$R/L\le\rho(y,c)\le R/2$, then $\rho(x,y)\ge R/2$, so the size estimate bounds
the difference by $C_nR^{-2n}\le C_n L\,\rho(y,c)R^{-2n-1}$.
Conjugate symmetry gives the estimates in the other variable. In particular $K$
satisfies \eqref{eq:class-holder} with $\beta=1$ on its full stated range.
\end{proof}

We use the factorization norm from the introduction with $\M$ and $\tau$ for tuples in a fiber.
\begin{lemma}\label{lem:strongfamily}
Suppose $1<p<\infty$ and $\|\Sz\|_{L^p_0\to L^p_0}\le M_p$. For $w\in A_p$, $F\in L^p(w)$ and every nonempty finite $I\subset(0,1]$,
\begin{equation}\label{eq:weightedfamily}
 \|(\Sz_r F)_{r\in I}\|_{L^p(w;\ell_\infty(I))}
 \le C_{n,p}(1+M_p)[w]_{A_p}^{\max\{1,1/(p-1)\}}\|F\|_{L^p(w)}.
\end{equation}
In particular, the hypothesis holds with $M_2=1$ for every $\M$.
\end{lemma}
\begin{proof}
For $0<r<1$ let
\[
 Q_rG(x)=\int_{-\pi}^{\pi}\frac{1-r^2}{|1-re^{it}|^2}\,
                  G(e^{it}x)\,\frac{dt}{2\pi},\qquad Q_1=\Id .
\]
For a multi-index $\mu\in\mathbb N_0^n$ write $z^\mu=\prod_jz_j^{\mu_j}$ and $|\mu|=\sum_j\mu_j$, where $\mathbb N_0=\{0,1,\ldots\}$. On a homogeneous holomorphic polynomial of degree $j$, the circle Poisson integral $Q_r$ acts by $r^j$. By coordinate rotations, $\Sz(z^\mu\bar z^\nu)$ is zero unless $\mu\ge\nu$ componentwise, in which case it is a multiple of $z^{\mu-\nu}$. Thus the radial reproducing formula gives $\Sz_r F=Q_r\Sz F$ on polynomials with finite-corner coefficients. Boundedness of $K_r$, the hypothesis on $\Sz$ and density extend the identity to $L^p_0$ for each $r<1$.
If a measurable set $E$ is invariant under $z\mapsto e^{it}z$ for all real $t$,
rotation averaging makes $\ind_E$ orthogonal to every positive-degree Hardy monomial. Thus
\begin{equation}\label{eq:rotation-indicator}
 \Sz_r\ind_E=\sigma(E)\qquad(0\le r\le1).
\end{equation}

If a positive integrable $u$ is invariant under $x\mapsto e^{it}x$, these rotations preserve $\Phi_u$. The circle Poisson kernels are even probability densities with the convolution law. Hence $(Q_{e^{-t}})_{t\ge0}$ is a semigroup of positive unital contractions preserving $\Phi_u$, self-adjoint on $L^2(u)$. Uniform convergence on continuous functions with finite-corner coefficients gives strong continuity on $L^2(u)$ by density. The same approximation and contractivity give $Q_rG\to G$ in $L^p(u)$
as $r\uparrow1$ for $1<p<\infty$. Junge and Xu~\cite[Corollary~5.11(i)]{JungeXu} give
\[
 \|(Q_rG)_{r\in I}\|_{L^p(u;\ell_\infty(I))}\le C_p\|G\|_{p,u},
 \qquad 1<p<\infty ,
\]
for finite $I\subset(0,1]$, including $r=1$. Taking $u=1$ and $G=\Sz F$ gives the unweighted tuple estimate.

To pass to weights, put $X=L^p(\M)$ and $Y=L^p(\M;\ell_\infty(I))$. For a finite tuple $U$ we have the isometry
\begin{equation}\label{eq:fiber-norm}
 \|U\|_{L^p(w;\ell_\infty(I))}
 =\left(\int_\Sph\|U(x)\|_Y^p w(x)\dd\sigma(x)\right)^{1/p}.
\end{equation}
Apply H\"older's inequality to the two fiber norms in a global
factorization to bound the right side by the left side. Conversely, for
a simple tuple choose almost minimizing factorizations on a common
finite partition. On each atom take the middle factors to be contractions
and rescale the outer factors to have equal $L^{2p}(\M)$ norms. Joining
the factors gives the reverse inequality. The norm of a tuple supported in one coordinate is the $L^p$ norm of that entry. Thus on either side of \eqref{eq:fiber-norm} the approximation error is at most the sum of the coordinate $L^p$ errors. Approximation by simple tuples proves the identity.

The tuple kernel from $X$ to $Y$ sends $a$ to $(K_r(x,y)a)_{r\in I}$.
For $F\in L^p_0$ and $x$ at distance at least $\delta>0$ from its
support, $K_r(x,y)\to K(x,y)$ uniformly in $x$ and in $y$ in the
support. As $F\in L^1(\sigma;X)$, the integrals converge uniformly
there. Their limit equals $\Sz F$ almost everywhere by the $L^p_0$
convergence of $Q_r\Sz F$. This gives the representation at $r=1$.
The norm of $a\mapsto(c_i a)_{i\in I}$ is $\max_i|c_i|$ by polar
factorization and the coordinate lower bound. Lemma~\ref{lem:variation}
and \eqref{eq:balls} thus give the Dini estimates in both variables
uniformly in $I$. By \eqref{eq:fiber-norm}, the unweighted tuple estimate implies
weak type $(p,p)$ between the Bochner spaces with fibers $X$ and $Y$.
Lorist~\cite[Theorem~6.1]{Lorist}, with initial exponent $p_0=p$, now gives
\eqref{eq:weightedfamily} with constants independent of $I$.

For $r<1$ the weighted extension equals the integral in \eqref{eq:kernel},
since $w^{-1/(p-1)}$ is integrable on the whole sphere and H\"older's
inequality embeds $L^p(w)$ into $L^1(\sigma;X)$. On
$L^p(w)\cap L^p_0$ the extensions agree also at $r=1$. Approximation
in $L^p((1+w)\,d\sigma;X)$ gives convergence in both source norms,
and the two output limits agree on each set $\{1/m\le w\le m\}$.
Finally, $\Sz$ is an orthogonal projection on scalar $L^2$, hence a
contraction on its Hilbert tensor product with $L^2(\M)$.
\end{proof}
Weak compactness gives one projection for all radii.
\begin{corollary}\label{cor:goodcut}
Let $w\in A_2$, $D=[w]_{A_2}$ and $G\in L^2(w)\cap L^2_0$. For every $u>0$ there is a projection $e_G$ such that
\[
 \sup_{0<r\le1}\|e_G\Sz_rG e_G\|_\infty\le u,\qquad
 \Phi_w(1-e_G)\le C_nD^2 u^{-2}\|G\|_{L^2(w)}^2 .
\]
\end{corollary}
\begin{proof}
For $G=0$ take $e_G=1$. Otherwise put $X_r=\Sz_rG$. By \eqref{eq:weightedfamily} every finite subfamily has factorization norm at most $B=C_nD\|G\|_{2,w}>0$. On such a subfamily write $X_r=a y_r b$, where $\|y_r\|_\infty\le1$ and $\|a\|_{4,w}=\|b\|_{4,w}\le(2B)^{1/2}$. Then
\[
 \begin{pmatrix}aa^*&X_r\\ X_r^*&b^*b\end{pmatrix}
 =\operatorname{diag}(a,b^*)
  \begin{pmatrix}1&y_r\\y_r^*&1\end{pmatrix}
  \operatorname{diag}(a^*,b)\ge0 .
\]
Testing on $(1,\pm1)^{\mathsf T}$ and $(1,\pm\mathrm{i})^{\mathsf T}$ shows that $H=(aa^*+b^*b)/2$ dominates both signs of $\operatorname{Re}X_r$ and $\operatorname{Im}X_r$, with $\|H\|_{2,w}\le2B$. These order constraints are weakly closed in the weakly compact positive ball of radius $2B$ in $L^2(w)$. Every finite set of constraints has a solution, so one $H$ works for all $0<r\le1$. For $e_G=\ind_{[0,u/2]}(H)$, the compressed real and imaginary parts each have norm at most $u/2$ and $\Phi_w(1-e_G)\le(4B/u)^2$.
\end{proof}

\subsection{The common projection and radial convergence}\label{subsec:stopping}
For projections $e,f$ write $e\wedge f$ for their meet and $e\vee f$ for their join.
For $a\ge0$ we use $\Phi_a$ on the central support $\{a>0\}$, assigning trace zero
on its complement. For a measurable operator $X$, its spectral projections define
$d_{t,a}(X)$ even if this trace is infinite. At every $t>0$ one has
\begin{equation}\label{eq:right-cut}
 d_{t,a}(X)=\inf\{\Phi_a(1-q):q\in\N\text{ is a projection},\ \|Xq\|_\infty\le t\}.
\end{equation}
The spectral cut $q=\ind_{[0,t]}(|X|)$ is admissible and discards trace $d_{t,a}(X)$.
For the converse, put $P_m=\ind_{(t,m]}(|X|)$ for $m>t$. Each nonzero vector
$\xi$ in the range of $P_m$ satisfies $\|X\xi\|>t\|\xi\|$. Thus $P_m\wedge q=0$
for every admissible $q$. The polar decomposition of $(1-q)P_m$ identifies $P_m$ with
a subprojection of $1-q$. Let $m\uparrow\infty$ and use normality of $\Phi_a$.
The same formula holds in any von Neumann algebra equipped with a normal semifinite trace.

Taking the meet of the right spectral cuts for $X$ at $s$ and $Y$ at $t$ gives
$d_{s+t,a}(X+Y)\le d_{s,a}(X)+d_{t,a}(Y)$ by \eqref{eq:right-cut}.
Convergence in unweighted measure means $d_{t,1}(X_j-X)\to0$ for every $t>0$.

If $u(\Sph)=\infty$, the whole-sphere average gives both $\mathcal A(v,u)=\infty$
and $Mu=\infty$ everywhere. Otherwise $Mu\le C_0v$ almost everywhere implies $\langle u\rangle_B\le C_0\operatorname*{ess\,inf}_Bv$ on each ball. Conversely, under this ball bound, $\{Mu>t\}$ is covered by countably many balls of average greater than $t$, so $C_0v\ge t$ almost everywhere there. Taking all positive rational $t$ gives $\mathcal A(v,u)=\|Mu/v\|_\infty$.

For $w\in A_1$, differentiation and $M(w\ind_B)\le Mw$ give $1\le[w]_{A_\infty}\le[w]_{A_1}$. Hyt\"onen, P\'erez and Rela~\cite[Theorem~1.1]{HytonenPerezRela} show that
$\langle w^s\rangle_B^{1/s}\le C_n\langle w\rangle_{2B}$ for $1<s\le1+c_n/[w]_{A_\infty}$, with $0<c_n\le1$. The dilation is $2B$ because $\rho$ is a metric. Since $2B$ also contains each $x\in B$, taking the supremum gives
\begin{equation}\label{eq:reverse-maximal}
 M_sw\le C_n Mw\le C_n[w]_{A_1}w \quad\text{almost everywhere}.
\end{equation}

A two-sided compression controls a spectral distribution at a cost of at most twice
the discarded trace. We use this fact to pass from a radial estimate to the boundary
weak estimate.

\begin{lemma}\label{lem:necessary}
Let $\lambda>0$, let $X$ be a measurable operator and let $e$ be a projection with $\|eXe\|_\infty\le\lambda$. For every normal semifinite trace $\varphi$ on the algebra,
\[
 \varphi\big(\ind_{(\lambda,\infty)}(|X|)\big)\le2\varphi(1-e).
\]
For scalar weights $v,u$ and $J\subset(0,1)$ with $\sup J=1$, one has $W(v,u)\le2V_J(v,u)\le2V(v,u)$ on the common test class. For all such weights, $\mathcal A(v,u)\le C_n W(v,u)$. In particular, finite
$W(v,u)$ forces $u(\Sph)<\infty$ and $\operatorname*{ess\,inf}_\Sph v>0$.
\end{lemma}
\begin{proof}
Let $h$ be the complement of the right support
of $X-eXe$. For an operator $Y$ this support is
$\ind_{(0,\infty)}(|Y|)$. In
$X-eXe=X(1-e)+(1-e)Xe$, the first term has right support at most $1-e$
and the second has left support at most $1-e$. Left and right supports
have equal trace by polar decomposition. Hence
$\varphi(1-h)\le2\varphi(1-e)$, and $Xh=eXeh$ has norm at most
$\lambda$. Formula \eqref{eq:right-cut} with trace $\varphi$ gives the claimed bound.
If $X\ge0$, the quadratic form on each nonzero vector in the range of
$\ind_{(\lambda,m]}(X)$ is strictly greater than $\lambda$ times its squared norm.
The compression bound implies that this projection has zero meet with $e$.
The same polar decomposition gives the sharper upper bound $\varphi(1-e)$.

The factor two for a general compression is sharp even in $M_2$. Take
$X=\left(\begin{smallmatrix}0&1\\1&0\end{smallmatrix}\right)$ and
$e=\operatorname{diag}(1,0)$. Then $eXe=0$ and $|X|=1$, so at $0<\lambda<1$
the spectral projection has trace $2$ while $\operatorname{Tr}(1-e)=1$.

In $L^2_0$ the convex set $\{X:\|X\|_\infty\le\lambda\}$ is norm closed. Indeed, if $X_j$ lies in this set, then $d_{\lambda+\delta,1}(X)\le\delta^{-2}\|X-X_j\|_{L^2_0}^2$ for $\delta>0$.
It is therefore weakly closed as well. Given a test $F$ and a cut $e$ for $J$, take $r_j\in J$ tending to $1$.
Then $e\Sz_{r_j}Fe\to e\Sz Fe$ in $L^2_0$, so $e$ controls the boundary image at the same height.
The trace inequality just proved gives $W(v,u)\le2V_J(v,u)$, and restriction gives $V_J(v,u)\le V(v,u)$.

Suppose $W(v,u)<\infty$. Testing $fp$ with $0<\tau(p)<\infty$ gives the scalar
weak estimate with constant $W(v,u)$, since the factor $\tau(p)$ cancels.
Put $D_N=\{v\le N\}$ for positive integers $N$. Almost every $y$ belongs to some $D_N$
and is a Lebesgue point of both $\ind_{D_N}$ and $v\ind_{D_N}$ with their indicated
values. For this $N$ and large $j$, normalize $\ind_{D_N\cap B(y,1/j)}$ to have
integral one and denote it by $f_j$. These bounded tests satisfy
$\int f_jv\,d\sigma\to v(y)$. The off-diagonal formula and continuity of $K$
give $\Sz f_j(x)\to K(x,y)$ for almost every $x\ne y$. Fatou's lemma on each strict
superlevel set therefore gives
\begin{equation}\label{eq:kernel-column-test}
 \sup_{\lambda>0}\lambda\,u\{x:|K(x,y)|>\lambda\}
 =\sup_{s>0}\frac{u(B(y,s))}{s^Q}
 \le W(v,u)v(y).
\end{equation}
The equality uses $|K(x,y)|=\rho(x,y)^{-Q}$. By \eqref{eq:balls} the middle
quantity is at most $C_n Mu(y)$. Conversely, if $y\in B(c,s)$ and $s\le D_0$,
then $B(c,s)\subset B(y,2s)$ and $\sigma(B(c,s))\ge c_ns^Q$. For larger balls use
$B(y,2D_0)=\Sph$. Thus $Mu(y)$ is bounded by a dimensional multiple of the same
quantity. Taking the essential supremum after division by $v(y)$ proves the ball
bound. The whole-sphere test gives the two remaining assertions.
\end{proof}

Let $(t_j)$ be a finite or countable family of measurable scalar functions and let $p\in\M$ be a projection with $0<\tau(p)<\infty$. For $\lambda>0$ put $E=\{\sup_j|t_j|>\lambda\}$. With target weight $u$, the least discarded trace is
\begin{equation}\label{eq:scalar-corner-cut}
 \inf_{\sup_j\|e(t_jp)e\|_\infty\le\lambda}\Phi_u(1-e)
   =\tau(p)\,u(E).
\end{equation}
Indeed, on $\{|t_j|>\lambda\}$ the compression to $p\wedge e$ equals $t_j(p\wedge e)$, so $p\wedge e=0$ there. Countability gives the same conclusion on $E$ up to a null set. The polar decomposition of $\ind_E(1-e)p$ identifies $\ind_Ep$ with a subprojection of $\ind_E(1-e)$, giving the lower bound. Taking $e=1-\ind_Ep$ attains it.

For $f\in L^1(\sigma)$, \eqref{eq:kernel} is continuous in $r<1$ at each $x$ by dominated convergence on compact intervals. For any nonempty $J\subset(0,1)$ the pointwise supremum equals that on a countable dense subset of $J$. Thus \eqref{eq:scalar-corner-cut} gives the least cost for the whole family $(\Sz_r f)p$, $r\in J$.

If $R=\sup J<1$, the test detects a different condition. For any scalar weights $v,u$ and nonempty $J\subset(0,1)$ with this property,
\begin{equation}\label{eq:interior-radii}
 2^{-n}\frac{u(\Sph)}{\operatorname*{ess\,inf}_{\Sph} v}
 \le V_J(v,u)\le 2(1-R)^{-n}\frac{u(\Sph)}{\operatorname*{ess\,inf}_{\Sph} v}.
\end{equation}
Fix $r\in J$. For almost every $y$ the tests $f_j$ in \eqref{eq:kernel-column-test} give
$\Sz_r f_j\to K_r(\cdot,y)$ uniformly by continuity on $\Sph\times\Sph$.
Since $|K_r|\ge(1+r)^{-n}$, for $0<\lambda<(1+r)^{-n}$ and large $j$ the entire sphere
is a strict superlevel set. Formula \eqref{eq:scalar-corner-cut} gives $\lambda u(\Sph)\le B\int f_jv\,d\sigma$ for every finite admissible $B$.
Let $j\to\infty$, then $\lambda\uparrow(1+r)^{-n}$, and take the essential infimum in $y$.

For the upper bound it suffices to treat $u(\Sph)<\infty$ and $m=\operatorname*{ess\,inf}_{\Sph}v>0$. We use polar decomposition and Cauchy--Schwarz in the form
\begin{equation}\label{eq:polar-form}
 2|\langle b\xi,\eta\rangle|
 \le \langle |b|\xi,\xi\rangle+\langle |b^*|\eta,\eta\rangle
 \qquad(b\in\M).
\end{equation}
For unbounded $b$ the corresponding form estimate follows by spectral truncation.
For a test $F$ put $D=\int_\Sph(|F|+|F^*|)\,d\sigma$ and
$e=\ind_{[0,(1-R)^n\lambda]}(D)$ in $\M$. Integrate \eqref{eq:polar-form} with
$b=F(y)$ against $|K_r(x,y)|\le(1-R)^{-n}$ for unit vectors $\xi,\eta$ in the range
of $e$. This gives $\|e\Sz_rFe\|_\infty\le\lambda$ for every $r\in J$.
Since $\tau(D)=2\|F\|_{L^1_0}\le2m^{-1}\|F\|_{1,v}$ and
$\Phi_u(1-e)=u(\Sph)\tau(1-e)$, Chebyshev's inequality gives \eqref{eq:interior-radii}.

For $w\in A_1$ the whole-sphere test gives $w\ge w(\Sph)/[w]_{A_1}$ almost everywhere. Thus a scalar $f\in L^1(w\,d\sigma)$ belongs to $L^1(\sigma)$. For $h_j\downarrow h>0$, dominated convergence on $\{\rho(x,y)>h\}$ gives
$U_{h_j}f(x)\to U_hf(x)$. The rational scales in $(0,1]$ therefore give the full
hard-truncation supremum. Formula \eqref{eq:scalar-corner-cut} applies with
$E=\{\sup_h|U_hf|>\lambda\}$.

This also identifies the scalar common-cut constant for $\mathcal U$ on bounded tests
with the full weak norm of $U^*$. Indeed, set $f_N=f\ind_{\{|f|\le N\}}$ for
$f\in L^1(w\,d\sigma)$. These functions converge to $f$ in both $L^1(w\,d\sigma)$
and $L^1(\sigma)$. At every fixed positive scale the kernel is bounded. Hence
$\ind_{\{U^*f>\lambda\}}\le\liminf_N\ind_{\{U^*f_N>\lambda\}}$.
Fatou's lemma gives the same weak constant on all scalar inputs. Applying
\eqref{eq:scalar-corner-cut} to $f_Np$ transfers each scalar lower bound to any
nonzero finite-trace corner.

Fix $w\in A_1$. Write $A=[w]_{A_1}$, $D=[w]_{A_2}$. Use a dyadic system of Hyt\"onen and Kairema~\cite[Theorem~2.2]{HytonenKairema}. Start at a generation whose centers are separated by more than the
diameter of $\Sph$. Its only cell is $\Sph$, and compactness gives
finitely many cells at each finer level. For each cell $P$ we can choose a center $c_P$ and a scale $s_P$ so that
\[
 B_\rho(c_P,c_n s_P)\subset P\subset B_\rho(c_P,s_P).
\]
The scales decrease by a fixed factor at each generation, so
\eqref{eq:balls} gives $\sigma(\widehat P)\le C_n\sigma(P)$ for the
parent $\widehat P$. Let $P^*=B_\rho(c_P,Ls_P)$ with $L$ from Lemma~\ref{lem:variation}, and put $m_P=\operatorname*{ess\,inf}_Pw$. The $A_1$ inequality and doubling give
\begin{equation}\label{eq:dilation}
 w(P^*)\le C_n A\,\sigma(P)m_P.
\end{equation}
The same reasoning on the annuli $2^jLs_P\le\rho(x,c_P)<2^{j+1}Ls_P$, $j\ge0$, gives
\begin{equation}\label{eq:wvar}
 \int_{(P^*)^c}\int_0^1\sup_{y\in P}
 |\partial_r K_r(x,y)-\partial_r K_r(x,c_P)|\dd r\,w(x)\dd\sigma(x)
 \le C_n A m_P .
\end{equation}
Indeed the integral in $r$ is at most $C_n2^{-j}(2^jLs_P)^{-2n}$ on that annulus. Its weight is at most $A m_P$ times the measure of the outer ball. Formula \eqref{eq:balls} and summation in $j$ prove \eqref{eq:wvar}.

Take $F\ge0$ constant on the cells of generation $N$, with bounded
values in $p\M p$ for a constant finite-trace projection $p$. Write
$F_P=\sigma(P)^{-1}\int_P F\,d\sigma$. We stop at height $t>0$.

At the root discard $p_0=\ind_{(t,\infty)}(F_\Sph)$ on the whole sphere.
Its weighted trace satisfies
\[
 w(\Sph)\tau(p_0)\le A t^{-1}\|F\|_{1,w}
\]
because $\sigma(\Sph)=1$ and $w(\Sph)\le A w(y)$ almost everywhere.
Put $q=p-p_0$. Then $\|qFq\|_{1,w}\le\|F\|_{1,w}$, and for any
projection $e\le q$ we have $e\Sz_r(qFq)e=e\Sz_rFe$ since $q$ is
constant. Since $\Sz_rF=p\Sz_rF p$, the final projection $e+(1-p)$
discards trace $w(\Sph)\tau(p_0)+\Phi_w(q-e)$ in the original algebra.
We work in $q\M q$ from now on, write its identity as $1$, and denote
the compressed input again by $F$. Thus $F_\Sph\le t1$.

Start with $q_\Sph=1$ in this corner and run the recursion through
generation $N$. All sums and joins over $P$ below use the proper cells
of this finite tree. For each such cell define
\[
 p_P=\ind_{(t,\infty)}(q_{\widehat P}F_Pq_{\widehat P}),
 \qquad q_P=q_{\widehat P}-p_P .
\]
The spectral projections of the compressed average give
$q_PF_Pq_P\le tq_P$, $p_PF_Pq_P=0$, and
\begin{equation}\label{eq:stop}
 t p_P\le p_PF_Pp_P\le C_n t p_P .
\end{equation}
For the upper bound, compress
$F_P\le [\sigma(\widehat P)/\sigma(P)] F_{\widehat P}$ by
$p_P\le q_{\widehat P}$ and use the retained parent bound. Along a
branch the $p_P$ are mutually orthogonal, so
\begin{equation}\label{eq:stopsum}
 t\sum_P \sigma(P)m_P\tau(p_P)
 \le\sum_P\int_P\tau(p_PF(y)p_P)w(y)\dd\sigma(y)
 \le\|F\|_{1,w}.
\end{equation}
The first inequality uses \eqref{eq:stop} and $w\ge m_P$ on $P$. For
the second, cyclicity of the trace and $\sum_{P\ni y}p_P\le1$ give
$\sum_{P\ni y}\tau(p_PF(y)p_P)\le\tau(F(y))$.

Let $E$ be the complement of $\bigvee_P\ind_{P^*}p_P$ in the reduced
corner. By subadditivity of the trace, \eqref{eq:dilation} and
\eqref{eq:stopsum},
$\Phi_w(1-E)\le\sum_P w(P^*)\tau(p_P)\le C_n A t^{-1}\|F\|_{1,w}$.

Write $q_N(x)$ for the retained projection on the terminal cell
containing $x$. Along each branch expand
$q_{\widehat P}Fq_{\widehat P}-q_PFq_P$ using
$q_{\widehat P}=p_P+q_P$. Adding and subtracting $p_PF_Pp_P$ gives
\begin{align}
 F&=g+\sum_P b_P,\qquad
 g=q_NFq_N+\sum_P\ind_P p_PF_Pp_P,\label{eq:decomposition}\\
 b_P&=\ind_P\big(p_P(F-F_P)p_P+p_PFq_P+q_PFp_P\big).\nonumber
\end{align}
Each $b_P$ has mean zero. The diagonal difference integrates to zero
by definition of $F_P$, and $p_PF_Pq_P=q_PF_Pp_P=0$ by spectral
orthogonality. The summands of $g$ have orthogonal supports at each
point. On a terminal cell $F=F_P$, so \eqref{eq:stop} and the
retained bound give $0\le g\le C_nt1$. By \eqref{eq:dilation} and
\eqref{eq:stopsum},
\[
 \|g\|_{1,w}\le\|F\|_{1,w}+C_nt\sum_Pw(P)\tau(p_P)
 \le C_n A\|F\|_{1,w}.
\]
It follows that
\begin{equation}\label{eq:goodmass}
 \|g\|_{2,w}^2\le C_n A t\|F\|_{1,w}.
\end{equation}
The block estimate below also allows the redistribution of the stopped average used in Section~\ref{sec:bump}.
\begin{lemma}\label{lem:block}
Let $P$ be a proper cell, and let $\psi\ge0$ be supported on $P$ with $\int_P\psi\,d\sigma=\sigma(P)$. Put
\[
 b_P^\psi=b_P+(\ind_P-\psi)p_PF_Pp_P .
\]
Then $\int_P b_P^\psi\,d\sigma=0$. For every bounded measurable scalar $a$ on $P$,
\begin{equation}\label{eq:block}
 \left\|\int_P a(y)b_P^\psi(y)\,d\sigma(y)\right\|_{L^1(\M)}
 \le C_n\|a\|_\infty\,t\,\sigma(P)\tau(p_P).
\end{equation}
The choice $\psi=\ind_P$ gives the original block $b_P$.
\end{lemma}
\begin{proof}
The normalization of $\psi$ preserves the zero integral. Write $p=p_P$, $q=q_P$. The diagonal part is $\ind_PpFp-\psi pF_Pp$. Positivity gives
\[
 \int_P\tau(pFp)\,d\sigma
 =\int_P\psi\,\tau(pF_Pp)\,d\sigma=\sigma(P)\tau(pF_Pp).
\]
Thus the diagonal contribution to \eqref{eq:block} is at most $2\|a\|_\infty\sigma(P)\tau(pF_Pp)$. For $Z=\int_P a pFq\,d\sigma$, apply Cauchy--Schwarz to the matrix coefficients of $F^{1/2}q$ and $F^{1/2}p$ on $P$. This gives
\[
 \|Z\|_\infty\le\|a\|_\infty\sigma(P)
    \|pF_Pp\|_\infty^{1/2}\|qF_Pq\|_\infty^{1/2}.
\]
Since $pZ=Z$, we have $\|Z\|_1=\tau(|Z^*|)\le\tau(p)\|Z\|_\infty$.
Adjunction with $\bar a$ gives the same bound for the other off-diagonal term. Now use \eqref{eq:stop} and $qF_Pq\le tq$.
\end{proof}

\begin{proof}[Proof of Theorem~\ref{thm:generalnecessity}]
With $u=v=w$, Lemma~\ref{lem:necessary} gives
$[w]_{A_1}\lesssim_n W(w)\le2V(w)$. It remains to bound $V(w)$ when $w\in A_1$. First
use \eqref{eq:decomposition} for a positive dyadic input. On $P^*$
the compression $E\Sz_rb_PE$ vanishes for $0<r\le1$, since each term
of $b_P$ has the constant factor $p_P$ on the left or right and the
operators commute with constant left and right multiplication. Put
$Y_P(x,r)=\ind_{(P^*)^c}(x)\Sz_rb_P(x)$. Away from $P^*$ the
off-diagonal formula holds up to $r=1$ and $Y_P(x,0)=0$.
In the derivative we may subtract $\partial_rK_r(x,c_P)$ since
$\int_P b_P\,d\sigma=0$. Put
\[
 H_P(x)=\int_0^1
 \big(|\operatorname{Re}\partial_rY_P(x,r)|
       +|\operatorname{Im}\partial_rY_P(x,r)|\big)\dd r .
\]
This positive operator dominates both signs of the real and imaginary
parts of every $Y_P(x,r)$. At fixed $x,r$ apply Lemma~\ref{lem:block}
to $a(y)=\partial_rK_r(x,y)-\partial_rK_r(x,c_P)$. Each real or
imaginary part has trace norm at most $\|\partial_rY_P(x,r)\|_1$.
Integration and \eqref{eq:wvar} give
\[
 \|H_P\|_{1,w}\le C_n A\,t\,\sigma(P)\tau(p_P)m_P.
\]
Thus $H=\sum_P H_P$ satisfies $\|H\|_{1,w}\le C_n A\|F\|_{1,w}$
by \eqref{eq:stopsum}. Since $E\Sz_r b_P E=E Y_P(\cdot,r)E$,
compression to $E\wedge\ind_{[0,\lambda/4]}(H)$ bounds each real and
imaginary part of $\Sz_r\sum_P b_P$ by $\lambda/4$ in norm.
Intersect with the cut for $g$ at $\lambda/2$ from
Corollary~\ref{cor:goodcut}. This gives $\|e\Sz_rFe\|_\infty\le\lambda$
for $0<r\le1$. Including the root cost, \eqref{eq:goodmass} gives
\[
 \Phi_w(1-e)\le C_n A\|F\|_{1,w}
 \left(\frac1t+\frac{D^2t}{\lambda^2}+\frac1\lambda\right).
\]
With $t=\lambda/D$ and $D\ge1$, the cost is at most
$C_n A D\|F\|_{1,w}/\lambda$. For a general dyadic $F$, intersect
the cuts at $\lambda/4$ for $(\operatorname{Re}F)_\pm$ and
$(\operatorname{Im}F)_\pm$, where $X_\pm=(|X|\pm X)/2$ for self-adjoint $X$. Their $L^1(w)$ norms sum to at most
$2\|F\|_{1,w}$.

At $w=1$, the dyadic bound for $r=1$ and the right-support estimate
of Lemma~\ref{lem:necessary} extend $\Sz$ from dyadic tests to
$L^1_0$ by completeness of $L^{1,\infty}(1)$. If $F=pFp$ is a bounded test, its dyadic averages converge in
$L^2_0$, since the partitions generate the Borel sets. The convergence
also holds in $L^1_0$ by $\|U\|_{L^1_0}\le\tau(p)^{1/2}\|U\|_{L^2_0}$
in this corner. Uniqueness of the limit in $\Phi_1$-measure identifies
the extension on tests with the original $L^2_0$ projection.

Since $w\ge w(\Sph)/A$, convergence in $L^1(w)$ implies convergence
in $L^1_0$. The boundary images then converge in $\Phi_1$-measure and
the images at each fixed $r<1$ converge in $L^1_0$ by boundedness of $K_r$.

We give the density argument for two weights. Suppose a linear family $(T_i)$ is continuous, coordinate by coordinate, from $L^1(v)$ into unweighted measure. On a dense linear test space assume that at every height $t>0$ one common cut has discarded $u$-trace at most $B\|G\|_{1,v}/t$. Fix $F\ne0$ and $0<\epsilon<1/2$. Choose tests $F_j$ with $\|F-F_j\|_{1,v}\le\epsilon^2 4^{-j}\|F\|_{1,v}$ for $j\ge1$. Cut $F_1$ at height $(1-\epsilon)\lambda$ and each increment $F_j-F_{j-1}$, $j\ge2$, at height $\epsilon 2^{1-j}\lambda$. The heights sum to $\lambda$. Each increment has source norm at most $5\epsilon^2 4^{-j}\|F\|_{1,v}$. The meet $e$ therefore satisfies
\[
 \lambda\Phi_u(1-e)\le B\|F\|_{1,v}
 \left(\frac{1+\epsilon^2/4}{1-\epsilon}+\frac{5\epsilon}{4}\right).
\]
For each $i$ the compressed series converges in operator norm, and its partial sums converge in unweighted measure to $eT_iFe$. Hence the common cut works at height $\lambda$. Letting $\epsilon\downarrow0$ shows that the infimum of admissible constants on the full space equals the test-space infimum. For $F=0$ take $e=1$.

For $v\in L^1(\sigma)$ the dyadic simple functions are dense in scalar
$L^1(v\,d\sigma)$. In the fiber, for $b=u_b|b|\in L^p(\M)$, $1\le p<\infty$,
put $q_j=\ind_{(1/j,j]}(|b|)$. The bounded elements $bq_j$ converge to $b$ in
$L^p(\M)$. Both supports of $bq_j$ lie below the finite-trace projection $q_j\vee u_bq_j u_b^*$.
Simple tensors therefore give the required density in $L^1(v)$. Apply the argument with $v=u=w$ to obtain the asserted upper bound on $L^1(w)$. On finite-corner tests the $L^2_0$ limit in Lemma~\ref{lem:necessary} includes $r=1$ on the cut. Applying the density argument with any $B>V(w)$ and restricting full-space cuts back to the original tests proves equality of the two infima.
For $\sup J=1$ the characterization of $V_J(w)$ now follows from Lemma~\ref{lem:necessary}. For $\sup J<1$ it follows from \eqref{eq:interior-radii} with $u=v=w$. The optimal boundary constant on the full space is justified next.
\end{proof}

We will also use lower semicontinuity with a change of trace. Suppose $X_j\to X$
in unweighted measure and $u$ is a positive locally integrable target weight. Then
for $m>0$ and $0<\delta<\lambda$ the distribution inequality gives
\begin{equation}\label{eq:target-lsc}
 d_{\lambda,\min(u,m)}(X)
 \le \frac{\|X_j\|_{1,\infty(u)}}{\lambda-\delta}
       +m\,d_{\delta,1}(X-X_j).
\end{equation}
Take the lower limit in $j$, then let $m\uparrow\infty$ and $\delta\downarrow0$.
Multiplying by $\lambda$ and taking the supremum gives
$\|X\|_{1,\infty(u)}\le\liminf_j\|X_j\|_{1,\infty(u)}$.

Now suppose $u,v$ are locally integrable and $W(v,u)<\infty$.
Lemma~\ref{lem:necessary} gives $\mathcal A(v,u)<\infty$. The whole-sphere test then gives
$v\ge u(\Sph)/\mathcal A(v,u)>0$ almost everywhere. By the unweighted weak estimate,
$L^1(v)$ convergence of tests implies convergence of their boundary images in unweighted
measure. The preceding inequality extends the boundary estimate to all of $L^1(v)$
with the same optimal constant $W(v,u)$.
If $V(v,u)<\infty$, its test cuts include $r=1$ by Lemma~\ref{lem:necessary}.
The summable approximation gives the same infimum $V(v,u)$ over all
$F\in L^1(v)$ and $0<r\le1$. For a restricted family with $V_J(v,u)<\infty$,
Lemma~\ref{lem:necessary} when $\sup J=1$, and \eqref{eq:interior-radii} otherwise,
again give a positive lower bound for $v$. Thus the test and full-space infima also agree for $V_J(v,u)$.

We say $X_r$ converges \emph{bilaterally almost uniformly} to $X$ for a trace $\Phi$
if for every $\epsilon>0$ there is a projection $e$ with $\Phi(1-e)<\epsilon$ and
$\|e(X_r-X)e\|_\infty\to0$.

\begin{corollary}\label{cor:bau}
If $w\in A_1$ and $F\in L^1(w)$, then $\Sz_r F\to\Sz F$ bilaterally almost uniformly with respect to $\Phi_w$ as $r\uparrow1$.
\end{corollary}
\begin{proof}
We give the density argument in a form used below. Suppose a linear family $(Z_i)$ on $L^1(v)$ has a common cut at each height $t>0$ with discarded $u$-trace at most $B\|G\|_{1,v}/t$ for each $G$. Assume $\|Z_iP\|_\infty\to0$ on a dense linear class as $i$ tends to the specified limit. For $F\in L^1(v)$ choose $P_j$ from this class with $\|F-P_j\|_{1,v}\le2^{-2j}$. Cut $Z_i(F-P_j)$ at height $2^{-j}$ for all $i$. The meet $e$ over $j\ge J$ discards trace at most $B\sum_{j\ge J}2^{-j}$. For each such $j$,
\[
 \limsup_i\|eZ_iF e\|_\infty
 \le 2^{-j}+\limsup_i\|Z_iP_j\|_\infty=2^{-j}.
\]
Thus the compressed limit is zero. The argument also applies when the limit on the dense class is uniform in an additional family parameter.

Take $Z_r=\Sz_r-\Sz$, $v=u=w$. Theorem~\ref{thm:generalnecessity} at height $t/2$ gives the cut for $Z_r$. Polynomials in $z,\bar z$ with bounded finite-corner coefficients are dense in $L^1(w)$ by Stone--Weierstrass on the scalar factors of simple tensors. For each such $P$, $\Sz P$ is a holomorphic polynomial and $\Sz_rP(x)=(\Sz P)(rx)$ converges uniformly in operator norm.
\end{proof}

\subsection{Strong bounds and passage to the boundary}\label{subsec:compare-strong}
The preceding weak estimate used Lemma~\ref{lem:strongfamily} only at $p=2$, where
$\Sz$ is an orthogonal projection on $L^2_0$.
We now verify its unweighted hypothesis for every $1<p<\infty$. For a bounded finite-corner test $F=u|F|$, split
$|F|$ at $\lambda$ and multiply each part by $u$. The distribution
inequality for a sum, followed by Theorem~\ref{thm:generalnecessity}
with $w=1$ on the upper part and the $L^2_0$ contraction on the
lower part, bounds $\Phi_1(\ind_{(2\lambda,\infty)}(|\Sz F|))$ by
\[
 \frac{C_n}{\lambda}\Phi_1\!\left(|F|\ind_{(\lambda,\infty)}(|F|)\right)
 +\frac1{\lambda^2}\Phi_1\!\left(|F|^2\ind_{[0,\lambda]}(|F|)\right).
\]
For $1<p<2$, integrate against $p\lambda^{p-1}\,d\lambda$ and use
Tonelli's theorem. At a spectral value $t>0$ the two terms are
multiples of $t\int_0^t\lambda^{p-2}\,d\lambda$ and
$t^2\int_t^\infty\lambda^{p-3}\,d\lambda$, both bounded by $C_p t^p$.
Density gives the $L^p_0$ estimate. Duality and self-adjointness on
$L^2_0$ give the estimate for $p>2$. Thus $M_p\le C_{n,p}$ in
Lemma~\ref{lem:strongfamily} for $1<p<\infty$.

We will use the following consequence for arbitrary scalar weights $v,u$. For each bounded finite-corner test $F$ of finite source norm, $\Sz_rF=Q_r\Sz F\to\Sz F$ in $L^p_0$, by density of polynomials and the contractivity of the Poisson averages in Lemma~\ref{lem:strongfamily}. For $u_m=\min\{u,m\}$ the same convergence holds in $L^p(u_m)$, since $\|G\|_{p,u_m}\le m^{1/p}\|G\|_{L^p_0}$. Hence $\|\Sz F\|_{p,u_m}\le\liminf_{r\uparrow1}\|\Sz_r F\|_{p,u}$. Letting $m\uparrow\infty$ and taking the supremum over unit tests gives
\begin{equation}\label{eq:radial-liminf}
 \|\Sz\|_{L^p(v)\to L^p(u)}
 \le \liminf_{r\uparrow1}\|\Sz_r\|_{L^p(v)\to L^p(u)} .
\end{equation}
The norms in \eqref{eq:radial-liminf} are taken on finite-corner tests of finite $L^p(v)$ norm and may be infinite.

\section{Scalar lower bounds and the two-weight obstruction}\label{sec:logarithmic}
\subsection{Scalar tests for the Szeg\H{o} projection}
Write $d\nu=g\,d\sigma$ for a density $g$. For sets $G,H$, $\operatorname{dist}_\rho(G,H)$ is the infimum of $\rho(x,y)$ over $G\times H$. We adapt the weight constructions of
Reguera and Thiele~\cite{RegueraThiele} and Criado and Soria~\cite{CriadoSoria} to $\rho$-balls. We test the indicator of the stopped balls
and measure its image on a subset of the remaining leaves.

\Needspace{12\baselineskip}
\begin{lemma}\label{lem:log-tree}
Fix a ball $B_0$ of radius $0<R_0\le1/10$ and an integer $J\ge2$. Put $L=2^{QJ}$. There are disjoint finite unions of balls $G,H\subset B_0$ and a bounded probability density $g$ vanishing off $G\cup H$, with $\nu(G),\nu(H)\ge c_n$. One has
\begin{align}
 Mg(x)&\le C_n g(x)\quad(x\in G),\label{eq:tree-tests}\\
 \log(e+R_0^Q\|g\|_\infty)&\le C_n L .\label{eq:tree-size}
\end{align}
There is a union $E$ of balls of $H$ with $\nu(E)\ge\nu(H)/2\ge1/8$ and $\sigma(E)\gtrsim_n\sigma(H)$ such that
\begin{equation}\label{eq:log-level}
 \operatorname{Re}\Sz\ind_G(y)>\lambda,\qquad \lambda=c_nJ,\quad y\in E.
\end{equation}
The construction gives $\operatorname{dist}_\rho(G,H)\ge8R_0 h^L$, where $h=\eta 2^{-J}$ is the smallest child-to-parent radius ratio and $\eta>0$ depends only on $n$. On the separated sets we use the absolutely convergent kernel integrals for $\Sz$.
\end{lemma}
\begin{proof}
\emph{Mass and radii.}
Give $B_0$ mass one. Put $q=2^{-Q}$ and $s_j=2^{-j}R$ in a parent $B(c,R)$.
At each of the $J$ distances $s_j$ assign the fraction $1-q$ of the remaining mass
to an active child. Stop the remainder at $c$. A child receiving the fraction $p$
of the parent's mass has radius $\eta R p^{1/Q}$, where $\eta$ depends only on $n$.
The resulting masses and radii are
\[
\begin{array}{lccc}
 &\text{distance from }c&\text{mass fraction }p&\text{radius}\\
 \text{active child }j\ (1\le j\le J)&s_j&(1-q)q^{j-1}&
        \eta(2^Q-1)^{1/Q}s_j\\
 \text{stopped child}&0&q^J&\eta s_J .
\end{array}
\]
Repeat only in active balls. The stopped fraction is $q^J=1/L$, so after $L$ generations the active mass is $(1-1/L)^L\in[1/4,e^{-1}]$. Let $G$ be the union of the stopped balls and $H$ the union of the last active balls. Spread the assigned masses uniformly on these balls to define $g$. Then $\nu(H)=(1-1/L)^L$ and $\nu(G)=1-\nu(H)$.

\emph{Placement and sign.}
Take all centers on the real circle $\xi(t)=c_0\cos t+e_0\sin t$, where $c_0$ is the root center and $e_0$ is a unit vector Hermitian-orthogonal to $c_0$.
Such a vector exists since $n\ge2$. The squared $\rho$-distance from $\xi(t)$ to $\xi(t+\alpha)$ is $1-\cos\alpha$. Thus the forward quarter circle from $c$ contains a unique point $p_s(c)$ at distance $s$ for $0\le s\le1$. Center the $j$th active ball at $p_{s_j}(c)$.

For distinct points $u,v$ on this circle their Hermitian product is real, so $K(u,v)=d^{-Q}$ for $d=\rho(u,v)$. Moving each center by at most $4\eta d$ changes $K$ by at most $C_n\eta d^{-Q}$ by two applications of Lemma~\ref{lem:variation}, with intermediate distance at least $(1-4\eta)d$. Let $L_0$ be the separation constant in Lemma~\ref{lem:variation}. Choose $\eta<1/100$ with $4L_0\eta\le1-4\eta$ and $C_n\eta\le1/2$. Then
\begin{equation}\label{eq:positive-sector}
 \operatorname{Re}K(x,y)\ge\tfrac12d^{-Q}
 \qquad(x\in B(u,4\eta d),\ y\in B(v,4\eta d)).
\end{equation}
All children lie inside the parent since $s_1+2\eta s_1<R$. For two distinct children let $s$ be their larger scale,
counting the central child at $s_J$. Their center distance is at least $s/2$ by the
reverse triangle inequality, and is $s$ if one child is central. Both radii are at
most $2\eta s\le4\eta d$. Hence \eqref{eq:positive-sector} holds on their product and
the gap is at least $s/3$. In a parent $P$ of radius $R$ the child radii satisfy
$\sum_C r_C^Q=\eta^Q R^Q$. By \eqref{eq:balls} we may choose $\eta$ small enough
that the children together occupy at most half the surface measure of $P$.

If a parent has mass $m$ and radius $R$, a child of radius $r=\eta R p^{1/Q}$ has mass $pm$ and hence $pm/r^Q=\eta^{-Q}m/R^Q$. Put $D=\eta^{-Q}$. Multiplication along a path shows that a ball of radius $r$ at generation $i$ has mass $b_ir^Q$, where $b_i=R_0^{-Q}D^i$. By \eqref{eq:balls}, $g\asymp_n b_i$ wherever the path ends at that generation.

\emph{The maximal function on a stopped ball.}
Fix $x$ in a ball stopped at generation $k$. Group the mass outside the stopped ball by the generation $i\le k$ where its branch first leaves the path to $x$. If a sibling at that generation meets $B(x,t)$, its scale satisfies $s\le3t$ by the gap estimate. The scales halve and only the smallest occurs twice. Thus the total mass from that generation in $B(x,t)$ is at most $C_n b_i\sum_{s\le3t}s^Q\le C_n b_i t^Q$, with the sum over sibling scales. The stopped ball itself contributes at most $C_n b_k\sigma(B(x,t))$. Since $b_{i+1}=Db_i$ and $D\ge2$, we have $\sum_{i=1}^k b_i\le2b_k$. For $t\le1$, \eqref{eq:balls} now bounds the centered average by $C_n b_k$. For $t>1$ use the unit total mass. Doubling gives the same bound for uncentered averages, proving \eqref{eq:tree-tests}.

The density formula also gives $R_0^Q\|g\|_\infty\le C_n D^L$. Every child radius is at least $h=\eta 2^{-J}$ times its parent's radius. For a stopped ball and a terminal active ball, let $R$ be the radius of their last
common parent. At the split the gap is at least $2^{-J}R/3\ge8hR$, and $R\ge R_0h^{L-1}$. Hence $G$ and $H$ are separated by at least $8R_0h^L$.

\emph{The lower bound on a set of leaves.}
Fix $y\in H$ and follow its terminal ball back to the root. Write $j_i$ for the index of the active child on this path at generation $i$. For each stopped ball, the first split from this path puts $y$ and the ball in distinct children. Thus every stopped ball contributes positively to $\operatorname{Re}\Sz\ind_G(y)$ by \eqref{eq:positive-sector}. Keep only the central stopped child at each of the $L$ parents on the path. For a parent of radius $R$ this child has measure comparable to $(\eta 2^{-J}R)^Q$, and the two centers are at distance $2^{-j_i}R$. Consequently
\[
 \operatorname{Re}\Sz\ind_G(y)\ge c_nY(y),\qquad
 Y(y)=\sum_{i=1}^L q^{J-j_i}.
\]
Under the conditional probability $\nu(\,\cdot\mid H)$ the indices $j_i$ are independent, each with probability $(1-q)q^{j-1}/(1-q^J)$ at $j$. Indeed the mass of a terminal path is the product of its child fractions, and $\nu(H)=(1-q^J)^L$. Each summand of $Y$ lies in $[0,1]$. Since $Lq^J=1$ and $q\le1/16$,
\[
 \mu=\mathbb EY=\frac{(1-q)J}{q(1-q^J)}\ge15J,
 \qquad \operatorname{Var}Y\le\sum_{i=1}^L\mathbb E q^{J-j_i}=\mu .
\]
The event $Y\ge\mu/2$ is a union $E$ of terminal balls. Chebyshev's inequality gives
$\nu(H\setminus E)/\nu(H)\le4\operatorname{Var}(Y)/\mu^2\le4/\mu<1/2$.
The terminal density is comparable to $b_L$ on all of $H$, hence
$\sigma(E)\gtrsim_n\sigma(H)$. On $E$ the lower bound for the real part is at least
$c_n\mu/2$, which gives the strict inequality in \eqref{eq:log-level} after reducing
the constant in $\lambda$.
\end{proof}

To construct the weight we use the maximal-power estimate of Coifman and Rochberg~\cite{CoifmanRochberg}.
\begin{lemma}\label{lem:log-maximal}
For bounded $f\ge0$ of positive integral and $0<\delta<1$,
\begin{equation}\label{eq:max-power}
 [(Mf)^\delta]_{A_1}\le C_n/(1-\delta).
\end{equation}
\end{lemma}
\begin{proof}
Fix a ball $B\ni x$ and put $u=Mf(x)$. On $B$ the maximal function of $f\ind_{(3B)^c}$ is bounded by $C_nu$ because any contributing ball has radius at least that of $B$ and lies in a ball through $x$ of comparable volume. When $v>2C_nu$, $Mf>v$ on $B$ implies $M(f\ind_{3B})>v/2$. The weak $(1,1)$ bound there and the trivial estimate at smaller $v$ give
\[
 \sigma(B\cap\{Mf>v\})/\sigma(B)\le\min\{1,C_nu/v\}
\]
after increasing $C_n$, since $\int_{3B}f\le u\sigma(3B)$. Integration against $\delta v^{\delta-1}\,dv$ gives \eqref{eq:max-power}.
\end{proof}

\begin{proof}[Lower bounds in Theorem~\ref{thm:logarithmic}]
Let $G,H,E,\lambda$ be as in Lemma~\ref{lem:log-tree}. Use the normalized surface density $a=\ind_H/\sigma(H)$. Then $\int_E a\,d\sigma\ge c_n$. Since $g\asymp_n b_L$ on $H$ and $\nu(H)\ge1/4$, we have $\sigma(H)\asymp_n b_L^{-1}$ and $a\le C_ng$. Thus \eqref{eq:tree-tests} gives
\begin{equation}\label{eq:log-source}
 \int_G Ma\,d\sigma\le C_n\int_G Mg\,d\sigma\le C_n\nu(G)\le C_n .
\end{equation}

Set $s_L=L/(L-1)$ and $v=M_{s_L}a$. The testing weight $w=a+v/L$ has the explicit form
\[
 \sigma(H)w=\ind_H+L^{-1}(M\ind_H)^{1-1/L}.
\]
The whole-sphere average gives $v\ge1$. Since $Ma\le v$ and \eqref{eq:max-power} gives $Mv\le C_nLv$, we have $Mw\le C_nLw$. For $x\in G$, the root ball gives $M\ind_H(x)\ge\sigma(H)/\sigma(B_0)$. The indicator identity above yields
\begin{equation}\label{eq:root-majorant}
 \frac{v}{Ma}=(M\ind_H)^{-1/L}
 \le\left(\frac{\sigma(B_0)}{\sigma(H)}\right)^{1/L}\le C_n
 \qquad\text{on }G.
\end{equation}
The root radius cancels because $\sigma(H)\asymp_n R_0^Q D^{-L}$ and $\sigma(B_0)\asymp_n R_0^Q$. On $G$ we have $w=v/L$ and $Mw\ge Ma$, which gives $[w]_{A_1}\ge c_n L$. Also $w(G)\le C_n/L$ by \eqref{eq:log-source} and $w(E)\ge c_n$ by the surface measure estimate for $E$. Therefore
\begin{equation}\label{eq:log-witness}
 c_n L\le[w]_{A_1}\le C_n L,\qquad
 \frac{\lambda w(E)}{w(G)}\ge c'_n JL .
\end{equation}
The same construction determines the Fujii--Wilson characteristic. Put
$b=\sigma(B_0)$, $m=\sigma(H)$ and $\delta=1-1/L$. Integrating
$\sigma(B_0\cap\{M\ind_H>t\})\le\min\{b,C_nm/t\}$ against
$\delta t^{\delta-1}\,dt$ gives
$\int_{B_0}(M\ind_H)^\delta\,d\sigma\le C_n L b^{1/L}m^\delta$.
The bound on $(b/m)^{1/L}$ in \eqref{eq:root-majorant} now gives
$w(B_0)\le1+C_n(b/m)^{1/L}\le C'_n$.

Write $A_i$ for the union of the active parents at generation $i$, with $A_0=B_0$.
For each parent $P$ let $P^\circ$ be the part outside its children. All these sets
are pairwise disjoint and $\sigma(P^\circ)\ge\sigma(P)/2$. For an integrable weight
$\omega$, the ball $P$ itself gives $M(\omega\ind_{B_0})\ge\omega(P)/\sigma(P)$ on
$P^\circ$. Summing first over parents at each generation gives
\[
 \int_{B_0} M(\omega\ind_{B_0})\,d\sigma
 \ge \tfrac12\sum_{i=0}^{L-1}\omega(A_i).
\]
Every $A_i$ contains $H$, so $w(A_i)\ge1$. This proves $[w]_{A_\infty}\gtrsim_n L$.

Let $w_\epsilon=\mathcal R_\epsilon w$, where $\mathcal R_\epsilon$ averages over
$U(n)$ against a nonnegative smooth approximate identity. Rotation invariance gives
$Mw_\epsilon\le\mathcal R_\epsilon(Mw)\le[w]_{A_1}w_\epsilon$. Also
$w_\epsilon\to w$ in $L^1(\sigma)$, so for each fixed tree and small enough $\epsilon$,
$w_\epsilon(B_0)\le 2w(B_0)$ and $w_\epsilon(A_i)\ge1/2$ at every level.
The masses of $E$ and $G$ converge as well. We may therefore choose a smooth strictly
positive weight $w_J=w_\epsilon$ such that
\begin{equation}\label{eq:tree-characteristics}
 [w_J]_{A_\infty}\asymp_n [w_J]_{A_1}\asymp_n L,\qquad
 \frac{\lambda w_J(E)}{w_J(G)}\gtrsim_n JL .
\end{equation}
Here we used $[w_J]_{A_\infty}\le[w_J]_{A_1}$. Write $L_J=2^{QJ}$. For $A\ge C_nL_2$
choose the largest $J$ with $C_nL_J\le A$, taking the upper constant in
\eqref{eq:tree-characteristics}. Since $L_{J+1}/L_J=2^Q$, we have
$L_J\asymp_n A$ and $J\asymp_n\log A$. For $2\le A<C_nL_2$, take $w=1$ and
$\ind_\Sph$ at height $1/2$.

For $F=\ind_Gp$, $0<\tau(p)<\infty$, both the source norm and the boundary distribution are multiplied by $\tau(p)$. A common radial cut for this test also controls the boundary image by Lemma~\ref{lem:necessary}. Formula \eqref{eq:scalar-corner-cut} for that image gives the same lower quotient.

For the two-weight lower bound, use the same $a$. Put $u_\epsilon=\mathcal R_\epsilon(1+a)$ and $v_\epsilon=\mathcal R_\epsilon(1+v)$. For $1\le s\le s_L$, Minkowski's inequality on each ball and rotation invariance give
\[
 M_s u_\epsilon\le\mathcal R_\epsilon\big(M_s(1+a)\big)
 \le\mathcal R_\epsilon(1+M_{s_L}a)=v_\epsilon .
\]
Since the rotation averages converge in $L^1$, \eqref{eq:log-level}, \eqref{eq:log-source} and \eqref{eq:root-majorant} imply that for sufficiently small $\epsilon$ we have $u_\epsilon(E)\ge c_n$ and $v_\epsilon(G)\le C_n$. Thus $\ind_G$ has weak quotient at least $c_nJ$ with source $v_\epsilon$ or $M_su_\epsilon$. Multiplying by $p$ preserves this quotient. For prescribed $s>1$ with $s'\ge L_2$, choose $J$ so that $L_J\le s'<2^QL_J$. Then $s\le s_L$ and $J\asymp_n\log(e+s')$. For $2\le s'<L_2$ take the constant target and input one. At $s=1$ the smooth positive pairs $(v_\epsilon,u_\epsilon)$ satisfy $Mu_\epsilon\le v_\epsilon$ and give unbounded quotients as $J\to\infty$.
\end{proof}

The smooth target in part~\textup{(ii)} depends on $s$. Indeed, if $u>0$ is bounded,
then $M_su\ge u(\Sph)$ by the whole-sphere average and
$\Phi_u(1-e)\le\|u\|_\infty\Phi_1(1-e)$. Hence
$V(M_su,u)\le V(1)\|u\|_\infty/u(\Sph)$ for $1\le s\le2$.
To obtain one target for all $s$, we put a test of each depth in a separate ball.

\begin{proof}[Proof of Theorem~\ref{thm:logarithmic}\textup{(iii)} for a fixed target]
We place a copy of the construction for each $J_j=j+2$, $j\ge1$, in a separate root ball. The depth is $L_j=2^{QJ_j}$. Put $\eta_j=\exp(-L_j^2)$ and
\[
 r_j=2^{-j-5}\eta_j^{1/Q}.
\]
Fix a pole $c_*$. On one circle through it take $c_j=p_{2^{-j}}(c_*)$ as in Lemma~\ref{lem:log-tree} and set $B_j=B(c_j,r_j)$. For $i\ne j$ the center distances are at least
$|2^{-i}-2^{-j}|\ge\tfrac12\max(2^{-i},2^{-j})$. Since $r_i\le2^{-i-5}$, the two
root balls are at distance at least $\tfrac14\max(2^{-i},2^{-j})$.
In $B_j$ take $G_j,H_j,E_j,\lambda_j$ from Lemma~\ref{lem:log-tree}. Then
$\operatorname{Re}\Sz\ind_{G_j}>\lambda_j=c_nJ_j$ on $E_j$. Since
$\sigma(E_j)\gtrsim_n\sigma(H_j)$, the normalized leaf density
$a_j=\ind_{H_j}/\sigma(H_j)$ satisfies $\int_{E_j}a_j\,d\sigma\gtrsim_n1$.

Set $u=1+\sum_j\eta_j a_j$ and $v=Mu$. From \eqref{eq:tree-size},
\[
 \|\eta_j a_j\|_\infty\le C_n 2^{jQ} e^{C_n L_j},
 \qquad \|\eta_j a_j\|_1=e^{-L_j^2}.
\]
For each fixed $1\le p<\infty$, the disjoint supports give
\[
 \|u-1\|_p^p
 \le\sum_j\|\eta_j a_j\|_\infty^{p-1}\|\eta_j a_j\|_1<\infty .
\]
For fixed $p$ the displayed series is bounded by a constant depending only on $n,p$,
since its terms are eventually at most $e^{-L_j^2/2}$. Thus $\|u\|_p\le C_{n,p}$.
The strong $L^p$ bound for $M$ gives $v\in L^p(\sigma)$ for $1<p<\infty$, and
$v\in L^2(\sigma)\subset L^1(\sigma)$.

Fix $j$ and take $1\le s\le L_j/(L_j-1)$. Monotonicity of power means and
\eqref{eq:root-majorant} give $M_s a_j\le C_n Ma_j$ on $G_j$.
Hence $\int_{G_j}M_s a_j\,d\sigma\le C_n$ by \eqref{eq:log-source}.

To control the other balls, put $h_j=\sum_{i\ne j}\eta_i a_i$. Any ball through
$y\in G_j$ meeting the support of some $a_i$, $i\ne j$, has radius at least
$c2^{-j}$ and measure at least $c_n2^{-jQ}$ by \eqref{eq:balls}. On $G_j$ this gives
\[
 M_sh_j\le M_2h_j\le C_n2^{jQ/2}\|u-1\|_2\le C_n'2^{jQ/2}.
\]
Minkowski's inequality on each ball gives $M_su\le1+\eta_j M_s a_j+M_s h_j$.
Since $\sigma(G_j)\le C_n r_j^Q$ and
$2^{jQ/2}r_j^Q=2^{-5Q-jQ/2}\eta_j$, we obtain
\begin{equation}\label{eq:fixed-target-cost}
 \int_{G_j}M_su\,d\sigma\le C_n\eta_j
 \qquad\bigl(1\le s\le L_j/(L_j-1)\bigr).
\end{equation}
The level set at height $\lambda_j$ has target mass at least $u(E_j)\gtrsim_n\eta_j$.
By \eqref{eq:fixed-target-cost} the weak quotient of $\ind_{G_j}$ is at least $c_n'J_j$. Taking $s=1$ and letting $j\to\infty$ gives $W(Mu,u)=\infty$,
with $\mathcal A(v,u)=\|Mu/v\|_\infty=1$.

For $s>1$ and $s'\ge L_1$, choose $j$ with $L_j\le s'<L_{j+1}=2^QL_j$.
Then $s\le L_j/(L_j-1)$ and $J_j\asymp_n\log(e+s')$. For $2\le s'<L_1$ use
the constant input one at height $1/2$. Its target mass is $u(\Sph)\ge1$ and its
source norm is at most $\|M_2u\|_1\le\|M_2u\|_4\le C_n\|u\|_4\le C_n'$ by
the $L^2$ maximal inequality applied to $u^2$. Since $L_1$ depends only on $n$,
this also gives the claimed lower bound. Tensoring these indicators with any
nonzero finite-trace projection preserves their quotients. Part~\textup{(ii)}
now yields the two comparisons in part~\textup{(iii)}.
\end{proof}

\subsection{Non-degeneracy on a set of centers}
Under the hypotheses of Theorem~\ref{thm:scalar-kernel-criterion}, suppose $\mathcal T$ has members at arbitrarily small scales. For measurable sets \(E,G\) of positive measure at distance \(\Delta>0\),
\begin{equation}\label{eq:sep-indicator}
 \mathcal V_{\mathcal T}(A)\ge\frac{w(E)}{w(G)}
 \operatorname*{ess\,inf}_{x\in E}\left|\int_G k(x,y)\,d\sigma(y)\right|
 \qquad ([w]_{A_1}\le A).
\end{equation}
For \(h<\Delta\) the error on \(E\) is at most \(\Lambda\sigma(G)h^\beta\Delta^{-Q-\beta}\).
Thus \(|T_{h,\theta}\ind_G|\) exceeds any positive height below the essential infimum almost
everywhere on \(E\) at a sufficiently small available scale. Apply \eqref{eq:scalar-corner-cut}
to \((T_{h,\theta}\ind_G)p\) and let the height increase, using \(\|\ind_Gp\|_{1,w}=w(G)\tau(p)\)
for a nonzero finite-trace projection \(p\).

If \(k\) is nonzero at an off-diagonal point, continuity gives separated balls \(E,G\)
and a phase \(|\zeta|=1\) with \(\operatorname{Re}(\zeta k)\ge c>0\) on \(E\times G\).
Taking \(w=1+(A-1)\ind_E\) gives \([w]_{A_1}\le A\) and
\(\mathcal V_{\mathcal T}(A)\ge c\sigma(E)A\) for all \(A\ge2\).

Hyt\"onen's Euclidean condition~\cite[Definition~2.1.1(1)]{Hyt} tests every center and scale.
The next theorem allows the direction and phase to vary with the center and scale.
\begin{theorem}\label{thm:local-nondegeneracy}
Assume $|k(x,y)|\le\Lambda\rho(x,y)^{-Q}$ and \eqref{eq:class-holder}--\eqref{eq:class-annuli}. Let the members of $\mathcal T$ satisfy \eqref{eq:class-error} with common constants and occur at arbitrarily small scales. Suppose there exist a
measurable set \(D\subset\Sph\) with \(\sigma(D)>0\) and constants
\(\eta>0\), \(\Gamma\ge1\), \(r_*>0\) such that
\begin{equation}\label{eq:nd}
 \text{for every }y\in D,\ 0<s<r_*,
 \quad\text{some }z\in\Sph\text{ satisfies}\quad
 s\le \rho(z,y)\le\Gamma s,\qquad |k(z,y)|\ge \eta s^{-Q}.
\end{equation}
Then \(\mathcal V_{\mathcal T}(A)\asymp A\log(e+A)\) for \(A\ge2\). Smooth positive weights and scalar indicators times a nonzero finite-trace projection give
the lower order, with constants independent of $\M$.
\end{theorem}

In \eqref{eq:nd} the size bound already gives $\rho(z,y)\le(\Lambda/\eta)^{1/Q}s$.
We use $\Gamma$ for the spacing of the scales. The next estimate controls the source
integral uniformly in the root radius.

For every bounded probability density $g$, with $d\nu=g\,d\sigma$, and every measurable set $E$,
\begin{equation}\label{eq:relative-maximal}
 \left\|\frac{M(g\ind_E)}{Mg}\right\|_{L^2(\nu)}
       \le C_n \nu(E)^{1/2}.
\end{equation}
The Euclidean ratio estimate is due to Criado and Soria~\cite[Lemma~1, (2.4)]{CriadoSoria}. Here $Mg\ge1$ because
$\nu(\Sph)=1$ and the whole sphere is a ball. Use the finite adjacent dyadic systems of Hyt\"onen and Kairema~\cite[Theorem~4.1]{HytonenKairema}. For any ball $B\ni x$ one
of these systems has a cube $P\supset B$ contained in a ball $\widetilde B\ni x$ with
$\sigma(\widetilde B)\le C_n\sigma(B)$. Then $Mg(x)\ge\nu(P)/\sigma(\widetilde B)$ and
\[
 \frac{\langle g\ind_E\rangle_B}{Mg(x)}
 \le C_n\,\frac{\nu(P\cap E)}{\nu(P)}
\]
when $\nu(P)>0$, with zero numerator otherwise. In each system the cube ratios are conditional expectations of $\ind_E$ for the successive dyadic partitions of $(\Sph,\nu)$. Doob's $L^2$ inequality bounds their maximal function by $2\sqrt{\nu(E)}$ in $L^2(\nu)$, first for finitely many generations and then by monotone convergence. Summing over the finitely many systems proves \eqref{eq:relative-maximal}.

\begin{lemma}\label{lem:transfer}
Let \(J\ge2\), \(L\ge2\), and \(B_0=B(c_0,R_0)\) with \(R_0\le1/10\).
Let $k$ be a measurable kernel satisfying $|k(x,y)|\le\Lambda\rho(x,y)^{-Q}$ off the diagonal. Suppose a bounded probability density \(g\) is supported in \(B_0\), and put $\dd\nu=g\,\dd\sigma$. Let $G,H\subset B_0$ be measurable sets with positive separation and put $f_G(x)=\int_G k(x,y)\dd\sigma(y)$ on $H$. Assume that
\[
 Mg\le Cg\ \text{on }G,\qquad
 \sigma(B_0)\|g\|_\infty\le C e^{CL},\qquad
 \int_H |f_G|\,\dd\nu\ge cJ .
\]
There exist a weight \(w\) with \([w]_{A_1}\le C'_n L\), a level \(t>0\) and a measurable set \(E\subset H\cap\{|f_G|>t\}\) such that
\begin{equation}\label{eq:quotient}
 \frac{t w(E)}{\int_G w\dd\sigma}\ge c'J L .
\end{equation}
The constant in the characteristic bound depends only on $n$, and $c'$ depends
only on $n,c,C$. The weight can be chosen smooth and strictly positive. For any family satisfying \eqref{eq:class-error} at arbitrarily small scales, there is a member \(T\) with \(|T\ind_G|>t/2\) almost everywhere on the same set \(E\).
\end{lemma}
\begin{proof}
Put $X=|f_G|$ on $H$ and $X=0$ elsewhere. Write $b=\sup_{s>0}s\,\nu\{X>s\}^{3/4}$. Separation and the kernel size bound give boundedness of $X$. Since $\nu$ is a probability measure,
\[
 cJ\le\int X\dd\nu
 \le\int_0^\infty\min\{1,(b/s)^{4/3}\}\dd s=4b .
\]
Choose $t>0$ with $tm^{3/4}>b/2$, where $E=\{X>t\}$ and $m=\nu(E)$. Set $a=g\ind_E$. The bound $Mg\le Cg$ on $G$, Cauchy--Schwarz and \eqref{eq:relative-maximal} give
\[
 \int_G Ma\,\dd\sigma\le C\int_G\frac{Ma}{Mg}\,\dd\nu\le C'\sqrt m .
\]
Let $\delta=1-1/L$ and $v=(M(a^{1/\delta}))^\delta$. Since $a\le\|g\|_\infty$, we have $v\le\|g\|_\infty^{1-\delta}(Ma)^\delta$. H\"older's inequality gives
\[
 \int_G v\,\dd\sigma
 \le (\sigma(G)\|g\|_\infty)^{1/L}
          \left(\int_G Ma\,\dd\sigma\right)^\delta
 \le C m^{1/4},
\]
using $G\subset B_0$, $\delta\ge1/2$ and $m\le1$. Put $w_0=a+v/L$. Power means give $Ma\le v$, and \eqref{eq:max-power} gives $Mv\le C_nLv$. Hence $[w_0]_{A_1}\le C_nL$. As $a=0$ on $G$, we have $w_0(G)\le C m^{1/4}/L$ and $w_0(E)\ge m$. The quotient in \eqref{eq:quotient} is at least $cLtm^{3/4}\ge c'JL$.

The whole-sphere average of $a^{1/\delta}$ is positive. Rotation averaging as in the proof of \eqref{eq:tree-characteristics} therefore gives a smooth positive weight with the same upper bound on its characteristic and arbitrarily small relative changes in both test masses.

On $H$, the error estimate following \eqref{eq:sep-indicator} gives $\|T_{h,\theta}\ind_G-f_G\|_\infty<t/2$ for all sufficiently small available scales. Hence $|T_{h,\theta}\ind_G|>t/2$ almost everywhere on $E$.
\end{proof}

\begin{proof}[Proof of Theorem~\ref{thm:local-nondegeneracy}]
Constants may depend on the kernel bounds, the constants in \eqref{eq:nd}, and \(n\).
Fix \(0<\gamma<1/40\) sufficiently small. If \(s\le\rho(z,y_0)\le\Gamma s\)
and \(|k(z,y_0)|\ge\eta s^{-Q}\), one of the eighth roots of unity
\(\zeta\) rotates \(k(z,y_0)\) to real part at least
\(\cos(\pi/8)\eta s^{-Q}\). Moving the two arguments successively in
\eqref{eq:class-holder} gives
\begin{equation}\label{eq:product}
 \operatorname{Re}(\zeta k(x,y))\ge \tfrac12\eta s^{-Q}
 \quad\bigl(x\in B(z,2\gamma s),\ y\in B(y_0,2\gamma s)\bigr).
\end{equation}

\emph{Scales and choice of the root.}
First fix $B_*>100/\gamma$ large enough for the packing estimate below.
Then fix an integer $d_0>64(\Gamma+1)$ large enough for the ancestor estimate.
Both bounds are independent of $J$.
For $J\ge2$ put
\[
 h=d_0^{-J}/B_*,\qquad m_j=d_0^{Q(J-j)}\ (1\le j\le J),
 \qquad N=m_1,\qquad L=N+1 .
\]
A parent $P=B(c,R)$ has one stopped child and $N$ active children, all of radius $hR$. The $j$th group has distance scale $s_j=Rd_0^{-j}$. Thus $m_j s_j^{-Q}=(B_*hR)^{-Q}$.

Choose a density point $c_0\in D$. With $J$ fixed, \eqref{eq:balls} gives $b(\gamma h^L R/2)/b(R)\ge c_n(\gamma h^L/2)^Q$ for $0<R<1/10$. Differentiation at $c_0$ now gives a root $B_0=B(c_0,R_0)$, $R_0<\min\{1/10,r_*\}$, such that
\[
 \sigma(B_0\setminus D)<\tfrac12\sigma(B(c_0,\gamma h^L R_0/2)).
\]
Every ball contained in $B_0$ of radius at least $\gamma h^L R_0/2$ has at least
half its measure in $D$, since ball volumes depend only on the radius.

\emph{Children and mass.}
Start with $c=c_0$. For a parent centered at $c\in D$, apply \eqref{eq:nd} at $c$ at the scales $s_j$ to obtain $z_j$ and the phases in \eqref{eq:product}. The balls $B(z_j,\gamma s_j/2)$ lie in $P$ since $(\Gamma+\gamma)s_1<R/4$. Their radii are at least $\gamma h^L R_0/2$ through generation $L$. A maximal $10hR$-separated subset of $D\cap B(z_j,\gamma s_j/2)$ covers that set by balls of radius $10hR$. By the half-measure bound and \eqref{eq:balls}, its cardinality is at least
\[
 c_{n,\gamma}\bigl(s_j/(hR)\bigr)^Q
 =c_{n,\gamma}B_*^Q m_j\ge m_j ,
\]
by the choice of $B_*$. In particular, the available centers satisfy the same hypothesis at the next generation.

Reserve $j=1$. Among $2\le j\le J$ at least $(J-1)/8\ge J/16$ scales have one phase $\zeta_P$. Let $I_P$ be their index set. Put $m_j$ active children in group $j$ for $j\in I_P$, and the remaining $N-\sum_{j\in I_P}m_j$ in group one. This number lies between $N/2$ and $N$, since $\sum_{j=2}^Jm_j\le N/(d_0^Q-1)$. Stop the central child $B(c,hR)$. Since $s_J=B_*hR$, each group-$j$ child lies in $B(z_j,2\gamma s_j)$ and the stopped child lies in $B(c,2\gamma s_j)$. Thus \eqref{eq:product} holds on their product with the selected phase for $j\in I_P$. Distances of group-$j$ centers from $c$ lie between $(1-\gamma)s_j$ and $(\Gamma+\gamma)s_j$. The choices of $d_0$ and $B_*$ separate centers in different groups, and each from the stopped center, by at least $10hR$. All child balls lie in $P$, and the radii at level $i$ are $R_i=h^iR_0$.

Give the root mass one. Divide each active parent's assigned mass equally among its \(N+1\) children. Stop the central child and continue on the other \(N\) until generation \(L\). Distribute the assigned mass uniformly on
each stopped ball and each remaining terminal ball. Denote the resulting
density by \(g\), the union of all stopped balls by \(G_0\), and the
union of the remaining terminal balls by \(H\). Then
\(\nu(H)=(N/(N+1))^L\in[1/4,e^{-1}]\) and \(\nu(G_0)=1-\nu(H)\).
Each generation-\(i\) child is assigned mass \(a_i=(N+1)^{-i}\).
Put \(b_i=a_i/R_i^Q\). The ratio
\[
 \kappa=\frac{b_{i+1}}{b_i}=\frac{1}{(N+1)h^Q}
 =\frac{N}{N+1}(B_*d_0)^Q
\]
satisfies $(B_*d_0)^Q/4\le \kappa-1<\kappa\le(B_*d_0)^Q$ for every $J$. A stopped or terminal density at level
\(i\) is comparable to \(b_i\). Consequently
\(\sigma(B_0)\|g\|_\infty\lesssim \kappa^L\).

Let $A_i$ be the union of all generation-$i$ balls. By their first split, distinct such balls are separated by at least $8R_i$. For $t\ge R_i$, the balls meeting $B(x,t)$ lie in $B(x,3t)$, so their number is at most $C_n(t/R_i)^Q$ by \eqref{eq:balls}. Each has mass $a_i=b_iR_i^Q$. Thus
\begin{equation}\label{eq:generation-mass}
 \nu(B(x,t)\cap A_i)\le C_n b_i t^Q\qquad (R_i\le t,\ x\in\Sph).
\end{equation}
If $x$ stopped at level $k$ and $R_i\le t<R_{i-1}$ with $i\le k$, the mass outside $A_i$ lies on earlier stopped balls of density at most $C_nb_i$. By \eqref{eq:generation-mass} the centered average on $B(x,t)$ is at most $C_nb_i\le C_nb_k$. For $t<R_k$ all the mass in $B(x,t)$ comes from the stopped ball containing $x$. This follows from the separation at the first split, including splits before level $k$. For $t\ge R_0$ use the total mass one. Doubling gives $Mg\le C_ng$ on $G_0$.

\emph{Summation over the selected scales.}
Fix \(y\) in the stopped child of a level-\((k-1)\) parent \(P\).
In each selected sibling the mass ultimately reaching \(H\) is
\(a_k(N/(N+1))^{L-k}\ge a_k/4\). Hence the contribution of the selected
siblings to \(\operatorname{Re}\int_H\zeta_P k(x,y)\dd\nu(x)\) is at least
\[
 \frac{\eta}{8}\sum_{j\in I_P}m_j a_k s_j^{-Q}
 =\frac{\eta |I_P|}{8B_*^Q}\,b_k\ge c_1 Jb_k,
 \qquad c_1=\frac{\eta}{128B_*^Q}.
\]
The group at the reserved first scale contributes at most $C_n\Lambda N a_ks_1^{-Q}=C_n\Lambda B_*^{-Q}b_k$ in absolute value.

Write $P_0\supset\cdots\supset P_k$ for the path to the stopped child containing $y$. The terminal set outside its parent is the disjoint union of $H_i=H\cap(P_{i-1}\setminus P_i)$, $1\le i<k$. On $H_i$ the distance to $y$ lies between $8R_i$ and $2R_{i-1}$. Write $b=2R_{i-1}$. On $H_i$ we have $\rho(x,y)^{-Q}=b^{-Q}+Q\int_{\rho(x,y)}^b t^{-Q-1}\,dt$. Since $H_i\subset A_i$, Tonelli's theorem and \eqref{eq:generation-mass} give
\[
 \int_{H_i}|k(x,y)|\,d\nu(x)
 \le C_n\Lambda b_i\left(1+\int_{8R_i}^{2R_{i-1}}\frac{dt}{t}\right)
 \le C_n\Lambda b_i\big(1+\log(1/h)\big).
\]
The geometric sum $\sum_{i<k}b_i\le b_k/(\kappa-1)$ now gives
\begin{align*}
 \sum_{i=1}^{k-1}\int_{H_i}|k(x,y)|\,d\nu(x)
 &\le \frac{C_n\Lambda(1+\log B_*+J\log d_0)}{\kappa-1}\,b_k\\
 &\le \frac{C_n\Lambda(1+\log B_*+\log d_0)}{d_0^Q}\,
          \frac{Jb_k}{B_*^Q}.
\end{align*}
The first factor on the last line is at most $\eta/512$ for all sufficiently large $d_0$,
since $(1+\log d_0)/d_0^Q\to0$ with $B_*$ fixed. The ancestors then cost at most $c_1Jb_k/4$ at every depth. Take $J$ large enough that the reserved scale also costs at most $c_1Jb_k/4$. We obtain
\begin{equation}\label{eq:transpose}
 \operatorname{Re}\int_H\zeta_P k(x,y)\dd\nu(x)\gtrsim Jg(y).
\end{equation}

Among the eight phases, choose \(\zeta\) for which the corresponding stopped children have total
mass at least \(\nu(G_0)/8\), and let \(G\) be their union. Distinct leaves of \(G\) and \(H\)
are separated by at least \(8R_L\). Thus \(k\) is bounded on \(H\times G\), and Fubini's
theorem and \eqref{eq:transpose} give
\[
 \int_H\operatorname{Re}(\zeta f_G)\dd\nu
 =\int_G\operatorname{Re}\!\left(\int_H\zeta k(x,y)\dd\nu(x)\right)\dd\sigma(y)
 \gtrsim J\nu(G)\gtrsim J .
\]
In particular $\int_H|f_G|\dd\nu\gtrsim J$. Since $\kappa$ is bounded independently of $J$, we have $\sigma(B_0)\|g\|_\infty\le C\exp(CL)$. Lemma~\ref{lem:transfer} gives a smooth weight
with \([w]_{A_1}\le C L\) and a family member whose weak quotient is at least \(cJL\).
For large \(A\) take the largest \(J\) with \(CL\le A\). Since \(L\asymp d_0^{QJ}\)
with bounded consecutive ratios, \(L\asymp A\) and \(J\asymp\log A\).
For the remaining bounded range of $A$, take $w=1$ and the two balls of radius $\gamma s$ in \eqref{eq:product}. Each has measure comparable to $(\gamma s)^Q$, and the kernel real part after rotation is at least $\eta s^{-Q}/2$. The test in \eqref{eq:sep-indicator} therefore has a positive lower bound independent of the chosen scale and root radius.

Multiplying \(\ind_G\) by a nonzero finite-trace projection preserves the lower quotient by
\eqref{eq:scalar-corner-cut}. Theorem~\ref{thm:scalar-kernel-criterion} gives the upper bound on the same class of weights.
\end{proof}

Under the hypotheses of Theorem~\ref{thm:local-nondegeneracy}, fix $1<s\le2$ and put $s'=s/(s-1)$. Taking the supremum over positive \(u\) with
\(u^s\in L^1(\sigma)\), the common projection constant for \(\mathcal T\) with source
\(M_su\) and target \(u\) has order \(\log(e+s')\). The upper bound is again
Theorem~\ref{thm:scalar-kernel-criterion}.

For $s$ near one choose $A=c_n/(s-1)$ and take the smooth weight from Theorem~\ref{thm:local-nondegeneracy}.
Since $[w]_{A_1}\le A$, \eqref{eq:reverse-maximal} applies at this $s$. For the same
indicator \(\ind_G\), set \(E\) and level \(\lambda\), we get
\[
 \frac{\lambda w(E)}{\int_G M_s w\,d\sigma}
 \ge \frac{1}{C_n A}\frac{\lambda w(E)}{\int_G w\,d\sigma}
 \gtrsim \log(e+A)\asymp\log(e+s').
\]
On the remaining compact range of \(s\), the separated-ball test above applies with \(u=M_su=1\).

\section{Common projections and two-weight upper bounds}\label{sec:bump}
To control all truncations on one projection, we compare them with averages of a fixed scalar
$L^2$ operator. A target density $a$ may vanish on part of the sphere. The norm of the compression is taken on the whole sphere.

\subsection{Ball averages and smooth truncations}\label{subsec:scalar-truncations}

\begin{lemma}\label{lem:bump-max}
Let $a\ge0$ be integrable and let $0\le D\in L^1_0$. For every $t>0$ there is a projection $e\in\N$ such that
\[
 e(x)\langle D\rangle_B e(x)\le t e(x),\qquad
 t\Phi_a(1-e)\le C_n\int_\Sph\tau(D)\,Ma\,d\sigma .
\]
Outside a single null set of $x$, the first inequality holds for every ball $B\ni x$. It also controls the integrals with kernels $p_h^\alpha$, $0<h\le1$, at height $C_{n,\alpha}t$ for each $\alpha>0$.
\end{lemma}
\begin{proof}
In one dyadic system $\mathcal D$, start with the identity above the root. At each cube $P$ let
$p_P$ be the spectral projection of $q_{\widehat P}\langle D\rangle_P q_{\widehat P}$ for
$(t,\infty)$, where $q_{\widehat P}$ was retained at the parent. Retain $q_P=q_{\widehat P}-p_P$.
The averages are positive elements of $L^1(\M)$, so these cuts are defined also for unbounded
averages. The enclosing ball gives $a(P)\le C_n\sigma(P)\operatorname*{ess\,inf}_P Ma$. Since
$tp_P\le p_P\langle D\rangle_Pp_P$ and the $p_P$ on each branch are orthogonal,
\[
 t\sum_P a(P)\tau(p_P)
 \le C_n\sum_P\int_P \tau(p_P D p_P)Ma\,d\sigma
 \le C_n\int_\Sph\tau(D)Ma\,d\sigma .
\]
Put $e_{\mathcal D}(x)=\bigwedge_{P\ni x}q_P$. Normality gives
$\Phi_a(1-e_{\mathcal D})=\sum_P a(P)\tau(p_P)$. Since $e_{\mathcal D}(x)\le q_P$ whenever
$x\in P$, this projection controls every average on the branch. By Hyt\"onen and Kairema~\cite[Theorem~4.1]{HytonenKairema}, each ball $B$ lies in a cube $P$ of diameter at most $C_n$ times
the radius of $B$ in one of finitely many systems. Doubling and positivity give $\langle
D\rangle_B\le[\sigma(P)/\sigma(B)]\langle D\rangle_P\le C_n\langle D\rangle_P$. There are countably many cubes in these finitely many systems, so all the cube inequalities hold off one null set. Taking the meet of their system projections and rescaling $t$ gives the bound there for every ball. On $\rho(x,y)<h$ the integral
with $p_h^\alpha$ is bounded in order by a constant times the average over $B(x,h)$. On
$2^jh\le\rho(x,y)<2^{j+1}h$, it is bounded by $C_{n,\alpha}2^{-j\alpha}$ times the average over
$B(x,2^{j+1}h)$, by \eqref{eq:balls}. The same projection bounds their sum.
\end{proof}

By homogeneity it suffices to prove Theorem~\ref{thm:scalar-kernel-criterion} for $\Lambda=1$.
The constants below may depend on $n,\beta$. Fix a nondecreasing $C^2$ function $\chi_0$
which vanishes on $[0,1]$, equals one on $[2,\infty)$ and takes values in
$[0,1]$. Write $R_h$ for the operator with kernel
$\chi_0(\rho(x,y)/h)k(x,y)$, $0<h\le1$. The difference between this kernel
and that of $U_h$ is bounded by $C p_h^\beta$.

The uniform $L^2$ bound in \eqref{eq:class-annuli} and separability of scalar $L^2(\sigma)$ give a sequence
$\varepsilon_j\downarrow0$ such that $U_{\varepsilon_j}$ converges in the weak operator topology to
a contraction $T$. For tests with separated supports the pairings are constant once $\varepsilon_j$
is smaller than their separation. Thus $k$ represents $T$ off the diagonal.
Fix this limit and put $R_0=T$. We use the column bound in \eqref{eq:class-annuli}
to compare ball averages of $T$ with $R_h$. On $L^2_0=L^2(\sigma)\otimes_2L^2(\M)$
the amplification $T\otimes\Id_{L^2(\M)}$ has the same norm. For the Szeg\H{o}
kernel, Corollary~\ref{cor:hard-normalization} identifies this operator as $\Sz-\tfrac12\Id$.

\begin{lemma}\label{lem:bump-comparison}
Write $t_+=\max\{t,0\}$. Let $P_h$ be the positive averaging operator with kernel
\[
 \phi_{x,h}(z)=
 \frac{(1-\rho(x,z)/h)_+}
      {\int_\Sph (1-\rho(x,v)/h)_+\,d\sigma(v)} .
\]
For each $0<h\le1$, $P_hT$ has a kernel $b_h$ satisfying
\[
 |b_h(x,y)-\chi_0(\rho(x,y)/h)k(x,y)|\le C p_h^\beta(x,y)
 \quad\text{for almost every }(x,y).
\]
\end{lemma}
\begin{proof}
The denominator is comparable to $h^Q$ by \eqref{eq:balls}. Thus
$\phi_{x,h}$ has Lipschitz constant at most $C h^{-Q-1}$. Take
$\varepsilon<h$. The kernel of $P_hU_\varepsilon$ is
\[
 b_{h,\varepsilon}(x,y)=
 \int_{\rho(z,y)>\varepsilon}\phi_{x,h}(z)k(z,y)\,d\sigma(z).
\]
If $d=\rho(x,y)>4h$, the whole support of $\phi_{x,h}$ is separated
from $y$. Its integral is one, so \eqref{eq:class-holder} bounds
$|b_{h,\varepsilon}(x,y)-k(x,y)|$ by $C(h/d)^\beta d^{-Q}$.
If $d\le4h$, the integration is restricted to $\rho(z,y)\le5h$.
On the annulus $\varepsilon<\rho(z,y)\le5h$ subtract
$\phi_{x,h}(y)$ from the averaging kernel. The difference costs at most
\[
 C h^{-Q-1}\int_{\rho(z,y)\le 5h}\rho(z,y)^{1-Q}\,d\sigma(z)
 \le C h^{-Q},
\]
by summation on dyadic annuli. The subtracted constant contributes at
most $C h^{-Q}$ by the second bound in \eqref{eq:class-annuli}. The
smoothly truncated kernel is also bounded by $C h^{-Q}$ in this region.
For fixed $h$, only the countably many annuli with radii $\varepsilon_j,5h$
enter this estimate. The exceptional sets of $y$ in \eqref{eq:class-annuli}
therefore have a null union. The kernels $b_{h,\varepsilon_j}$ are uniformly
bounded for $\varepsilon_j<h$.
Their pairings with $f(y)\overline{g(x)}$, $f,g\in L^2(\sigma)$, converge to
$\langle Tf,P_h^*g\rangle$. Finite sums of these products are dense in $L^1(\Sph\times\Sph)$.
Hence the kernels converge weak-star along the chosen sequence to a kernel $b_h$ of $P_hT$.
Tensoring with the identity gives the same representation on $L^2_0$. For each
$\varphi\in L^1(\Sph\times\Sph)$ the bound
$|\int(b_{h,\varepsilon_j}-\chi_0(\rho/h)k)\varphi|\le C\int p_h^\beta|\varphi|$
passes to the limit and gives the pointwise estimate by duality.
\end{proof}

We use the following order estimate for complex kernels. If $|l(x,y)|\le C p_h^\beta(x,y)$,
both signs of the real and imaginary parts of $\int_\Sph l(x,y)G(y)\,d\sigma(y)$ are bounded above by
\[
 C\int_\Sph p_h^\beta(x,y)(|G(y)|+|G(y)^*|)\,d\sigma(y).
\]
Apply \eqref{eq:polar-form} with the same vector in both entries.

\begin{lemma}\label{lem:cutoff-base}
For $G\in L^2_0$ and $v>0$ there is one projection $e$ such that
\[
 \sup_{0\le h\le1}\|eR_hG e\|_\infty\le v,\qquad
 \Phi_1(1-e)\le C v^{-2}\|G\|_{L^2_0}^2 .
\]
For finite-corner tests the same family has an unweighted common
weak $(1,1)$ estimate with cost $C v^{-1}\|G\|_{L^1_0}$.
\end{lemma}
\begin{proof}
Apply Lemma~\ref{lem:bump-max} with target one to
$|G|^2+|G^*|^2+|TG|^2+|(TG)^*|^2$ at a sufficiently small multiple of
$v^2$. For a positive kernel $p$ of mass at most $C$, Cauchy--Schwarz
on unit vector states gives
\[
 \langle{\textstyle\int}p|D|\xi,\xi\rangle^2
 \le C\langle{\textstyle\int}p|D|^2\xi,\xi\rangle .
\]
For unbounded $|D|$ the inequality follows by increasing spectral truncations. Both $\phi_{x,h}$ and
$p_h^\beta$ have uniformly bounded mass and the
first is dominated by $C p_h^\beta$. Thus the cut controls $P_hTG$
and $(R_h-P_hT)G$ by Lemma~\ref{lem:bump-comparison}. Intersect this cut with $\ind_{[0,v]}(|TG|)$ to include $h=0$ at an additional
cost of at most $v^{-2}\|TG\|_{L^2_0}^2$.

For the second estimate use \eqref{eq:decomposition} at height $t=v$
with $w=1$. We give the off-diagonal calculation, which will also be
used with a target weight. Write $\kappa_h(x,y)=\chi_0(\rho(x,y)/h)k(x,y)$
and $\kappa_0=k$ off the diagonal. If $R=\rho(x,c)\ge Ls$, $L\ge8$,
then
\begin{equation}\label{eq:smooth-cutoff-variation}
 \sup_{y\in B(c,s)}|\Delta_{y,c}\kappa_0(x)|
 +\int_0^1\sup_{y\in B(c,s)}
      |\partial_h\Delta_{y,c}\kappa_h(x)|\,dh
 \le C R^{-Q}(s/R)^\beta .
\end{equation}
Here $\Delta_{y,c}$ denotes difference in the second spatial variable.
Indeed $\partial_h\chi_0(d/h)=-h^{-1}\psi(d/h)$, where
$\psi(v)=v\chi_0'(v)$ is Lipschitz and supported on $[1,2]$. In the
difference of the derivatives the nonzero terms have $h$ comparable
to $R$. Their modulus is bounded by
$C h^{-1} R^{-Q}((s/R)^\beta+s/R)$, using
$|\rho(x,y)-R|\le s$ and \eqref{eq:class-holder}. Integrating $dh/h$
on this interval proves the claim.

For a mean-zero block $b_P$ put $Y_P(h)=\ind_{(P^*)^c}R_hb_P$. On $(P^*)^c$ use the
off-diagonal integral for $Tb_P$. Whenever $2h<\rho(x,c_P)-s_P$, the cutoff equals one on $P$,
so $Y_P(h)(x)=Y_P(0)(x)$ there. Integrating from this value at zero,
we bound both signs of the real and imaginary parts of $Y_P(h)$ by
\[
 H_P=|\operatorname{Re}Y_P(0)|+|\operatorname{Im}Y_P(0)|
 +\int_0^1\bigl(|\operatorname{Re}Y_P'(h)|
                 +|\operatorname{Im}Y_P'(h)|\bigr)\,dh .
\]
The same construction applies to $b_P^\psi$ from Lemma~\ref{lem:block},
since its integral is zero. For either block and any integrable $a\ge0$, that lemma and
\eqref{eq:smooth-cutoff-variation} give
\begin{equation}\label{eq:class-bad-block}
 \|H_P\|_{1,a}\le C t\,\sigma(P)\tau(p_P)
                 \operatorname*{ess\,inf}_{P}Ma .
\end{equation}
Indeed the annulus $R\asymp2^jLs_P$ contributes at most this right
side times $C2^{-j\beta}$, since its outer ball contains $P$.
On $P^*$ the stopping projection is orthogonal to $p_P$. Each summand of $b_P$ has $p_P$ on
the left or right, and all $R_h$, including $T$, commute with constant left and right multiplication.
Thus the compressed block vanishes there. For $a=1$, sum \eqref{eq:class-bad-block} by
\eqref{eq:stopsum}, and intersect the spectral cut of $\sum_P H_P$
with the stopping projection and the preceding $L^2$ cut for $g$.
Estimate \eqref{eq:goodmass} with $w=1$ gives the weak $(1,1)$ cost.
Splitting into four positive parts gives the bound on finite dyadic tests. For a nonzero
finite-corner test $G$, its dyadic expectations $G_N$ satisfy
$\|G_N\|_{L^1_0}\le\|G\|_{L^1_0}$ and converge in $L^2_0$ to $G$.
Choose $N$ with $\|G-G_N\|_{L^2_0}^2\le v\|G\|_{L^1_0}$. Intersect the dyadic cut for $G_N$
with the $L^2_0$ cut for $G-G_N$, both at height $v/2$. Their total cost is at most
$Cv^{-1}\|G\|_{L^1_0}$. Taking $h=0$ and using the right-support argument of
Lemma~\ref{lem:necessary} gives the unweighted spectral weak estimate for $T$.
\end{proof}

\subsection{The logarithmic estimate for a common projection}\label{subsec:log-projection}
Write $b_t(H)(x)=\tau(\ind_{(t,\infty)}(|H(x)|))$, so $d_{t,a}(H)=\int b_t(H)a\,d\sigma$.
We localize the weak $(1,1)$ and $L^2$ estimates to sources supported on $\{Ma\le\gamma\}$.

\begin{lemma}\label{lem:bump-local}
Let $a\ge0$ be integrable and $\gamma>0$. Suppose a finite-corner test $f$ vanishes almost everywhere on $\Omega=\{Ma>\gamma\}$. For either $H=Tf$ or $H=\Sz f$, and every $t>0$,
\[
 t\int_\Sph b_t(H)a\,d\sigma\le C_{n,\beta}\gamma\|f\|_{L^1_0},
 \qquad \|H\|_{2,a}^2\le C_{n,\beta}\gamma\|f\|_{L^2_0}^2 .
\]
\end{lemma}
\begin{proof}
On $\Omega^c$ one has $a\le Ma\le\gamma$ almost everywhere. The unweighted weak $(1,1)$ and
strong $L^2$ bounds suffice there. For $T$ these follow from Lemma~\ref{lem:cutoff-base} and
the choice of $T$. For $\Sz$ they follow from Theorem~\ref{thm:generalnecessity} and orthogonality.
If $\Omega=\Sph$, the support assumption gives $f=0$. If $\Omega$ is empty, the
preceding unweighted estimates suffice. Otherwise $\Omega$ is open since $M$ uses uncentered open balls. Put
$\delta(x)=\operatorname{dist}_\rho(x,\Omega^c)$. Use the maximal dyadic cubes $P$ with
$\operatorname{dist}(P,\Omega^c)>L s_P$, with $s_P$ as in Subsection~\ref{subsec:stopping} and $L$ a
fixed large dimensional constant. They partition $\Omega$ up to null sets. Failure of the condition
for the parent gives
\[
 Ls_P<\delta(x)\le C_n s_P\quad(x\in P).
\]
A ball about $c_P$ of radius $C_n s_P$ therefore contains $P$ and meets $\Omega^c$. Its average of
$a$ is at most $\gamma$, so $a(P)\le C_n\gamma\sigma(P)$.

Since $P$ is separated from $\Omega^c$, the off-diagonal integral represents $H$ almost everywhere on $P$. Use that representative there. For $x,z\in P$ both signs of the real and imaginary parts of $H(x)-H(z)$ are bounded above by
\[
 B_P=C_{n,\beta}\int_{\Omega^c}\frac{s_P^\beta\big(|f(y)|+|f(y)^*|\big)}
                             {\rho(c_P,y)^{2n+\beta}}\,d\sigma(y).
\]
Use \eqref{eq:class-holder} in the first variable (Lemma~\ref{lem:variation} for $K$) and \eqref{eq:polar-form}.
For every $z\in P$ this positive operator is dominated by a constant times the integral with $p_{s_P}^{\beta}(z,y)$ of $|f|+|f^*|$, since $\rho(c_P,y)>L s_P$ on the support. The Whitney cubes have $s_P<1$ if $L$ exceeds the diameter of $\Sph$. Lemma~\ref{lem:bump-max} with target $1$ gives
\[
 t\sum_P\sigma(P)\,\tau(\ind_{(t,\infty)}(B_P))
 \le C_{n,\beta}\|f\|_{L^1_0}.
\]
Indeed, choose the cut from Lemma~\ref{lem:bump-max} at a suitable multiple of $t$.
For almost every $z\in P$ it satisfies $e(z)B_Pe(z)\le t e(z)$. The positive case of Lemma~\ref{lem:necessary} gives
$\tau(\ind_{(t,\infty)}(B_P))\le\tau(1-e(z))$.
Integration over the disjoint cubes gives the displayed estimate.

For $x,z\in P$ where the off-diagonal formula holds, put $Y=H(x)-H(z)$ and $p=\ind_{[0,t/4]}(B_P)$. Then $\|pYp\|_\infty\le t/2$. The right support of $Y-pYp$ has trace at most $2\tau(1-p)$ by Lemma~\ref{lem:necessary}. On its orthogonal complement intersected with $\ind_{[0,t/2]}(|H(z)|)$, the right restriction of $H(x)=H(z)+Y$ has norm at most $t$. Formula \eqref{eq:right-cut} in the fiber gives
\[
 b_t(H)(x)\le b_{t/2}(H)(z)+2\tau(\ind_{(t/4,\infty)}(B_P)).
\]
Average in $z\in P$, integrate in $x$ against $a$ on $P$ and sum. Since $a(P)\le C_n\gamma\sigma(P)$, the unweighted weak estimate proves the first bound.

For the second bound put $g(y)=\|f(y)\|_{L^2(\M)}$. Minkowski's inequality in the off-diagonal integral gives, for $x,z\in P$,
\[
 \|H(x)-H(z)\|_{L^2(\M)}
 \le C_{n,\beta}\int_\Sph p_{s_P}^{\beta}(z,y)g(y)\,d\sigma(y)
 \le C_{n,\beta} M g(z).
\]
The last step is the annular estimate in Lemma~\ref{lem:bump-max}. Average
$\|H(x)\|_{L^2(\M)}^2\le 2\|H(z)\|_{L^2(\M)}^2+C_{n,\beta}(Mg(z))^2$ as above and use $\|H\|_{L^2_0}+\|Mg\|_{L^2(\sigma)}\le C_n\|f\|_{L^2_0}$.
\end{proof}

We use one local property of $M$ both here and in the reduction to general inputs. Fix a dyadic cube $P$, $H\ge1$ and $z\in B(c_P,Hs_P)$. For $b\ge0$ integrable with $Mb(z)<\infty$, the set
\[
 E_P=\{y\in P:Mb(y)\le C_{n,H}Mb(z)\}
 \quad\text{satisfies}\quad \sigma(E_P)\ge\tfrac12\sigma(P).
\]
If $Mb(z)=0$, the whole-sphere average gives $b=0$ almost everywhere. Otherwise, each ball of radius greater than $s_P$ meeting $P$ has a comparable dilation containing $z$, so its average is at most $C_{n,H}Mb(z)$. All smaller balls meeting $P$ lie in $B^*=B(c_P,(H+4)s_P)$, and $\int_{B^*} b\,d\sigma\le C_{n,H}\sigma(P)Mb(z)$. The weak $(1,1)$ bound for $M(b\ind_{B^*})$ gives the assertion on choosing the constant in $E_P$ sufficiently large.

For each such pair $(P,z)$ put $\phi_P=\sigma(P)\ind_{E_P}/\sigma(E_P)$. Then $0\le\phi_P\le2$ and $\langle\phi_P\rangle_P=1$. For a positive integrable operator-valued $U$ on $P$, replacing $U$ by $\phi_P\langle U\rangle_P$ preserves its integral and gives
\[
 \int_P \tau(\phi_P\langle U\rangle_P)\,Mb\,d\sigma
 \le C_{n,H}Mb(z)\int_P\tau(U)\,d\sigma .
\]

We now combine the localized estimates on one projection. Write $\log^+ z=\max(0,\log z)$ for $z>0$.
\begin{lemma}\label{lem:bump-sum}
Let $a\ge0$ be integrable, $J\ge1$ an integer and $t>0$. Suppose $f_1,\dots,f_J$ are finite-corner tests, $\|f_i\|_\infty\le t$, and $f_i$ vanishes on $\{Ma>\gamma_i\}$ for each $i$, with $\gamma_i>0$. For each $\lambda>0$ there is a projection $e$ with
\begin{align*}
 \sup_{0\le h\le1}\Big\|e\sum_{i=1}^J R_h f_i\,e\Big\|_\infty
 &\le\lambda,\\
 \lambda\Phi_a(1-e)
 &\le C_{n,\beta}\big(1+\log^+(Jt/\lambda)\big)
                  \sum_{i=1}^J\gamma_i\|f_i\|_{L^1_0}.
\end{align*}
\end{lemma}
\begin{proof}
Write $\eta=\lambda/(8J)$, $H_i=Tf_i$ and
\[
 D_i=H_i\ind_{(\eta,\infty)}(|H_i|),\qquad
 U_i=|D_i|+|D_i^*|,\qquad F_i=|f_i|+|f_i^*|.
\]
Then $\|H_i-D_i\|_\infty\le\eta$. With $L_\eta=1+\log^+(t/\eta)$ we have
\begin{equation}\label{eq:bump-tail}
 \|U_i\|_{1,a}\le C_{n,\beta}\gamma_i L_\eta\|f_i\|_{L^1_0},\qquad
 \|U_i\|_{L^1_0}\le C_{n,\beta} L_\eta\|f_i\|_{L^1_0}.
\end{equation}
Indeed, for $d_i(z)=\Phi_a(\ind_{(z,\infty)}(|H_i|))$, Lemma~\ref{lem:bump-local} gives
$d_i(z)\le C\gamma_i\|f_i\|_{L^1_0}\min\{z^{-1},t z^{-2}\}$, since
$\|f_i\|_{L^2_0}^2\le t\|f_i\|_{L^1_0}$. Now
$\|D_i\|_{1,a}=\eta d_i(\eta)+\int_\eta^\infty d_i(z)\,dz$.
For $\eta<t$, integration of $z^{-1}$ from $\eta$ to $t$ gives $\log(t/\eta)$,
and integration of $tz^{-2}$ above $t$ gives one. For $\eta\ge t$ the latter integral
from $\eta$ to infinity is at most one. Polar decomposition gives the same trace for
$|D_i^*|$. Taking $a=1$ and $\gamma_i=1$ gives the unweighted bound.

Omit zero terms, so each $\Omega_i=\{Ma>\gamma_i\}$ has nonempty complement. Use the
Whitney cubes of Lemma~\ref{lem:bump-local} in $\Omega_i$. For each such $P$ choose $z\in\Omega_i^c$ with $\rho(z,c_P)\le C_n s_P$.
Take $b=a$ in the preceding construction. Define $\widetilde U_i$ to equal $U_i$ on $\Omega_i^c$ and $\phi_P\langle U_i\rangle_P$ on each Whitney cube. Its integral on each cube agrees with that of $U_i$. The weighted estimate above gives
\begin{equation}\label{eq:bump-move}
 \|\widetilde U_i\|_{1,Ma}\le C_{n,\beta}\gamma_i\|U_i\|_{L^1_0},\qquad
 \|F_i\|_{1,Ma}\le2\gamma_i\|f_i\|_{L^1_0}.
\end{equation}

Put $\delta_i(x)=\operatorname{dist}_\rho(x,\Omega_i^c)$. If $\delta_i(x)\le2h$, then
$h+\rho(x,y)$ and $h+\rho(x,z)$ are comparable for $y,z$ in any one
Whitney cube of $\Omega_i$. Indeed its diameter is at most
$C_{n,\beta}\delta_i(y)\le C_{n,\beta}(2h+\rho(x,y))$, and the same holds with $z$.
Put $m_P=\inf_{y\in P}p_h^\beta(x,y)$. The kernel comparison and the equality of the two cube integrals give, in operator order,
\[
 \int_P \phi_{x,h} U_i\,\dd\sigma
 \le C m_P\int_P U_i\,\dd\sigma
 = C m_P\int_P\widetilde U_i\,\dd\sigma
 \le C\int_P p_h^\beta(x,y)\widetilde U_i(y)\,\dd\sigma(y).
\]
Sum over the cubes and use $\widetilde U_i=U_i$ on $\Omega_i^c$ to obtain the same bound for $P_hU_i(x)$ with the integral over $\Sph$.
The norm of $P_h(H_i-D_i)$ is at most $\eta$. Lemma~\ref{lem:bump-comparison}
controls $(R_h-P_hT)f_i$ by the same positive kernel applied to $F_i$,
in the order sense described after that lemma.

On $\{\delta_i>2h\}$ the source $f_i$ is separated from the output region by at least $2h$. Both $T$ and $R_h$ are therefore given there by integration against $k$, and $R_h f_i=Tf_i$ almost everywhere. Since $R_0=T$, in this region and also at $h=0$ on the whole sphere, $\eta 1+U_i(x)$
bounds both signs of the real and imaginary parts of $R_hf_i(x)$.

The two regional bounds are positive, so we can sum them after dropping their indicators. Put $S=\sum_i U_i$
and $D=\sum_i(\widetilde U_i+F_i)$. Both signs of the real and imaginary parts
of $\sum_i R_h f_i(x)$ are bounded by
\[
 J\eta\,1+S(x)+C\int_\Sph p_h^\beta(x,y)D(y)\,d\sigma(y).
\]
At $h=0$ the first two terms suffice. Cut $S$ at $\lambda/8$ and use Lemma~\ref{lem:bump-max}
for $D$ to bound the last term by $\lambda/8$. On the meet, each real and imaginary part has norm
at most $3\lambda/8$, since $J\eta=\lambda/8$. The full norm is at most $3\lambda/4$ for every $h$.
The discarded trace is at most $C\lambda^{-1}(\|S\|_{1,a}+\|D\|_{1,Ma})$.
Now use \eqref{eq:bump-tail}, \eqref{eq:bump-move} and $L_\eta\le C(1+\log^+(Jt/\lambda))$.
\end{proof}

\begin{proof}[Proof of \eqref{eq:class-conclusion}]
Put $m=M_su$. The power-mean inequality gives $Mu\le m$. The weak $(1,1)$ bound for $M$ gives $\sigma\{m>v\}\le\min\{1,C_n\|u\|_s^s v^{-s}\}$ for $v>0$, so $m$ is integrable for $s>1$. First take a finite-corner test $g$ with $\|g\|_\infty\le\lambda$ and seek a common cut at height $\lambda$. Set
\[
 L=\lceil1/(s-1)\rceil,\qquad \Theta=2^L,\qquad
 T_k=\{\Theta^k\le u<\Theta^{k+1}\},\qquad
 g_\ell=g\ind_{\{\Theta^\ell\le m<\Theta^{\ell+1}\}}\quad(k,\ell\in\mathbb Z).
\]
On $T_k$ first take a cut for $R_h(g\ind_{\{m\ge\Theta^{k+1}\}})$, $0\le h\le1$, at level $\lambda/4$ by Lemma~\ref{lem:cutoff-base}. Its cost in $\lambda\Phi_u$, summed over $k$, is at most
\[
 C_{n,\beta}\sum_k\Theta^{k+1}\int_{\{m\ge\Theta^{k+1}\}}\tau|g|\,d\sigma
 \le C_{n,\beta}\|g\|_{1,m},
\]
since $\sum_{\Theta^{k+1}\le m(x)}\Theta^{k+1}\le\Theta m(x)/(\Theta-1)\le2m(x)$.

The remaining source levels on $T_k$ are $g_{k-b}$, $b\ge0$. Put $a_k=u\ind_{T_k}$ and $\omega_b=2^{-\max\{b-1,0\}}$. Since $a_k\le u$ and $a_k\le\Theta^{k(1-s)}u^s$,
\[
 Ma_k\le m\min\{1,(m/\Theta^k)^{s-1}\}\le\omega_b m
 \qquad\big(\Theta^{k-b}\le m<\Theta^{k-b+1}\big).
\]
The last inequality uses $m<\Theta^{k-b+1}$ there and $\Theta^{s-1}\ge2$. Split $g_{k-b}$ over its $L$ dyadic intervals $2^j\le m<2^{j+1}$. Lemma~\ref{lem:bump-sum} applies with $t=\lambda$, target $a_k$ and thresholds $\gamma_j=2^{j+1}\omega_b$. The sum of the weighted source terms in that lemma is at most $2\omega_b\|g_{k-b}\|_{1,m}$.

Apply Lemma~\ref{lem:bump-sum} at height
$\lambda_b=\tfrac12(1-2^{-1/2})2^{-b/2}\lambda$ to the $L$ pieces of level $k-b$,
and write $e_{k,b}$ for its common cut. The heights sum to $\lambda/2$.
Here $\lambda\omega_b/\lambda_b\le C2^{-b/2}$ and
$1+\log^+(L\lambda/\lambda_b)\le C(b+\log(e+L))$. Thus
\[
 \lambda\Phi_{a_k}(1-e_{k,b})
 \le C_{n,\beta} 2^{-b/2}\big(b+\log(e+L)\big)\|g_{k-b}\|_{1,m}.
\]
For each $k$ meet these cuts with the high-level cut at $\lambda/4$. Only finitely many lower levels are nonempty since $m\ge\|u\|_s>0$. On $T_k$ the resulting $e_k$ controls every $R_hg$ at height at most $3\lambda/4$. On the disjoint target sets put $e=\sum_k\ind_{T_k}e_k$. Then $\Phi_u(1-e)=\sum_k\Phi_{a_k}(1-e_k)$. For fixed $b$ the source levels partition the sphere as $k$ varies, so $\sum_k\|g_{k-b}\|_{1,m}=\|g\|_{1,m}$. Since $\sum_{b\ge0}2^{-b/2}(b+\log(e+L))\lesssim\log(e+L)$ and
$L\le s'\le L+1$, this gives
$\lambda\Phi_u(1-e)\le C_{n,\beta}\log(e+s')\|g\|_{1,m}$.

\smallskip
\noindent\emph{Passage to general inputs.} We give the reduction also used in Lemma~\ref{lem:bounded-kernel-levels}. Let $m=(M(u^r))^{1/r}$ with $1\le r\le2$, $u>0$, and assume $u^r,m\in L^1(\sigma)$. Fix a set of scales $I\subset[0,1]$. Suppose each finite-corner test $g$ admits a common cut for $(R_hg)_{h\in I}$ at each height $v\ge\|g\|_\infty$, $v>0$, with discarded $\Phi_u$-trace at most $C_{\rm test}\|g\|_{1,m}/v$, where $C_{\rm test}\ge1$. We show that the same estimate holds for all $F\in L^1(m)$ with constant $C_{n,\beta}C_{\rm test}$.

Let $F\ge0$ be a finite-corner test
constant on the terminal cells of a finite dyadic tree. Use the stopping projections of
Subsection~\ref{subsec:stopping} at height $t=\lambda/(4D)$, where $D=\sup_P\sigma(\widehat P)/\sigma(P)$ is the dimensional parent-to-child measure bound over proper cells. For each cell $P$ put
$m_P=\operatorname*{ess\,inf}_P m$. Choose $z\in P$ with $M(u^r)(z)\le2m_P^r$ and apply the local estimate preceding Lemma~\ref{lem:bump-sum} to $b=u^r$. On $E_P$ we have $m\le(2C_n)^{1/r}m_P\le C'_n m_P$.
Replace $\ind_Pp_PF_Pp_P$ in the good part of \eqref{eq:decomposition} by $\phi_Pp_PF_Pp_P$. The corresponding bad block is precisely $b_P^{\phi_P}$ of Lemma~\ref{lem:block}. It has zero mean, satisfies \eqref{eq:block}, and each of its terms has $p_P$ on the left or the right. At each point the stopped projections and the retained terminal projection are mutually orthogonal. Thus $0\le\phi_P\le2$ gives $0\le g\le2Dt=\lambda/2$. Since $m\le C_{n,\beta}m_P$ on $E_P$ and $\int_P\phi_P\,d\sigma=\sigma(P)$, we obtain
\[
 \|g\|_{1,m}\le\|F\|_{1,m}
      +C_{n,\beta}t\sum_P\sigma(P)\tau(p_P)m_P\le C_{n,\beta}\|F\|_{1,m}.
\]
The second inequality is \eqref{eq:stopsum} with $m$ in place of $w$ and uses only its essential infima.

The root costs at most $t^{-1}\|F\|_{1,m}$ since $m\ge u(\Sph)$.
Since $P\subset P^*$, we have $\langle u\rangle_{P^*}\le Mu\le m$ on $P$.
Thus $u(P^*)\le C_n\sigma(P)m_P$. Apply \eqref{eq:class-bad-block} to the redistributed blocks with $a=u$. Then
$Mu\le m$ and \eqref{eq:stopsum} bound the $L^1(u)$ norm
of their summed positive majorant by $C\|F\|_{1,m}$.
On the meet of the stopping projection and the spectral cut of this majorant at $\lambda/4$, the compressed sum of the bad terms has real and imaginary parts of norm at most $\lambda/4$ each. The redistributed $g$ meets the bounded-test hypothesis at $v=\lambda/2$, regardless of the shapes of the sets $E_P$. Intersecting its cut with this meet controls every $R_hF$ at $\lambda$. The good part costs at most $2C_{\rm test}\|g\|_{1,m}/\lambda$, and $t^{-1}=4D/\lambda$ bounds the stopping cost.
Splitting into four positive parts gives the assertion for all finite dyadic inputs.

Apply the density argument in the proof of Theorem~\ref{thm:generalnecessity} with source weight $m$ and target trace $\Phi_u$. Here $m\,d\sigma$ is finite and $m\ge\|u\|_{L^r(\sigma)}>0$, so source convergence implies convergence in $L^1_0$. For $h>0$ the bounded kernel gives continuity of $R_h$ on $L^1_0$. If $0\in I$, Lemma~\ref{lem:cutoff-base} gives by density a bounded map $T:L^1_0\to L^{1,\infty}(1)$, giving the required continuity in measure also at $h=0$. Thus one cut controls the whole family on $L^1(m)$.
In the present application $r=s$, $I=[0,1]$ and $C_{\rm test}=C_{n,\beta}\log(e+s')$. At $h=0$ the right-support argument of Lemma~\ref{lem:necessary} also gives the weighted spectral weak estimate for $T$.

Let $e_0$ be the projection for $(R_h)_h$ at height
$\lambda/2$. By \eqref{eq:class-error} and the cutoff bound for $R_h-U_h$, the kernel of
every $T_{h,\theta}-R_h$ is bounded in modulus by $C p_h^\beta$.
Lemma~\ref{lem:bump-max}, applied once to $|F|+|F^*|$ with target
$u$, gives a projection $e_1$ which compresses all these differences
to norm at most $\lambda/2$. It costs at most
$C\|F\|_{1,Mu}/\lambda$ in discarded trace. Thus
$e=e_0\wedge e_1$ works for every admissible $h,\theta$ and for the
hard truncations. Trace subadditivity and $Mu\le M_su$ give \eqref{eq:class-conclusion} for $\Lambda=1$. For general $\Lambda>0$, apply this estimate to $k/\Lambda$ and $k_{h,\theta}/\Lambda$ at height $\lambda/\Lambda$. The same projection controls the original family at height $\lambda$, with the single factor $\Lambda$ in the trace bound.
\end{proof}

Suppose $T_j\to S$ in the weak operator topology on scalar $L^2(\sigma)$ as in
Theorem~\ref{thm:scalar-kernel-criterion}. Uniform boundedness gives the same convergence on $L^2_0$
by density of finite tensor sums. For a test $F$ and its common cut $e$ at height $\lambda$,
$eT_jFe\rightharpoonup eSFe$ in $L^2_0$. Weak closedness in the proof of
Lemma~\ref{lem:necessary} gives $\|eSFe\|_\infty\le\lambda$. At weight one,
Lemma~\ref{lem:necessary} gives each $S$ a weak $(1,1)$ extension to $L^1_0$.
Since $M_su\ge\|u\|_s$ and $w\ge w(\Sph)/[w]_{A_1}$, the summable approximation in
Subsection~\ref{subsec:stopping} applies to the enlarged family on both full source spaces.

For $w\in A_1$, take $s=1+c_n/[w]_{A_\infty}\le2$ in
Theorem~\ref{thm:scalar-kernel-criterion}. By \eqref{eq:reverse-maximal},
$\|F\|_{1,M_sw}\le C_n[w]_{A_1}\|F\|_{1,w}$, and
$\log(e+s')\lesssim_n\log(e+[w]_{A_\infty})$. This gives the one-weight common cut
for all members of the kernel family.

\begin{proof}[The Szeg\H{o} case in Theorems~\ref{thm:logarithmic}
and~\ref{thm:scalar-kernel-criterion}]
For $k=K$ and $h=\sqrt{1-r}$, Lemma~\ref{lem:variation} gives the
size and spatial regularity estimates with $\beta=1$. If $d\le h$,
$|K_r(x,y)|\le C_n h^{-Q}$. If $d>h$, integrate
$|\partial_t K_t(x,y)|\le C_n((1-t)+d^2)^{-n-1}$ from $r$ to $1$.
The two regions give
\begin{equation}\label{eq:szego-truncation}
 |K_r(x,y)-\ind_{\{d>h\}}K(x,y)|
 \le C_n p_h^2(x,y)\le C_n p_h^1(x,y).
\end{equation}
By \eqref{eq:balls} the row and column integrals of $p_h^1$ are
uniformly bounded. Schur's test controls the difference in
\eqref{eq:szego-truncation} on scalar $L^2$. Each $\Sz_r$ is an
$L^2$ contraction, so the truncation bound in \eqref{eq:class-annuli} follows.
Also $\int_\Sph K_r(z,y)\,d\sigma(z)=1$ for every $y$. Rotating $z$ to $e^{it}z$ with $y$ fixed
shows that every nonconstant term in the power series has integral zero. Integrating
\eqref{eq:szego-truncation} in $z$ bounds the column integral of $K$
over $\rho(z,y)>h$ uniformly. For $h>1$ this follows directly from
the size estimate. Subtracting two such integrals proves the annular
condition. Applying Theorem~\ref{thm:scalar-kernel-criterion} with $h=\sqrt{1-r}$ gives the two-weight upper bound in Theorem~\ref{thm:logarithmic} for all $0<r<1$ on the same projection as the hard truncations. The one-weight cut and \eqref{eq:central} give \eqref{eq:mixed-endpoint}.
Since $[w]_{A_\infty}\le[w]_{A_1}$, this gives the upper bound $C_n A\log(e+A)$ for
$[w]_{A_1}\le A$. Since $\Sz_r\to\Sz$ strongly on $L^2_0$, the preceding limit argument includes $\Sz$ on the common cut in both estimates.
\end{proof}

For a nonempty set of radii $J\subset(0,1)$ with $R=\sup J$ we now obtain
\begin{equation}\label{eq:restricted-growth}
 \sup_{[w]_{A_1}\le A}V_J(w)\ \asymp\
 \begin{cases}A\log(e+A),&R=1,\\ A,&R<1,\end{cases}\qquad A\ge2 .
\end{equation}
For $R=1$, $W(w)\le2V_J(w)\le2V(w)$ gives the claim with dimensional constants.
For $R<1$, \eqref{eq:interior-radii} compares $V_J(w)$ with
$w(\Sph)/\operatorname*{ess\,inf}_{\Sph}w$, with constants depending only on $n,R$.
This ratio is at most $A$. Taking $w=1+(A-1)\ind_E$ with $\sigma(E)=1/2$
gives a ratio of $(1+A)/2$ and $[w]_{A_1}\le A$.

For the smooth weights in \eqref{eq:tree-characteristics}, put
$A_J=[w_J]_{A_1}$ and $B_J=[w_J]_{A_\infty}$. The scalar test at level $\lambda$
and \eqref{eq:mixed-endpoint} give
\[
 \frac{\lambda w_J(E)}{A_J w_J(G)}
 \asymp_n \frac{W(w_J)}{A_J}\asymp_n\log(e+B_J).
\]
Since $B_J\asymp_n 2^{QJ}$, replacing $\log(e+t)$ by any positive
$\Psi(t)=o(\log(e+t))$ in the uniform mixed bound fails already on these indicators.

\subsection{H\"older amplitudes and the logarithmic loss}\label{subsec:diagonal-amplitude}
Let $a$ be a bounded complex H\"older function of order $0<\beta\le1$
on $\Sph\times\Sph$ for the sum of the two metrics $\rho$.
Put $k(x,y)=a(x,y)K(x,y)$ and $b(x)=a(x,x)$. Suppose every member of $\mathcal T$
satisfies \eqref{eq:class-error} with the same error constant and the available scales have infimum zero.
For the two-weight estimate put
\[
 \mathcal B_{\mathcal T}(s)=\sup_{u>0,\ u^s\in L^1(\sigma)}
                              V_{\mathcal T}(M_su,u).
\]
Both the hard truncations of $aK$ and the radial kernels $a(x,y)K_r(x,y)$ satisfy the error estimate, with $h=\sqrt{1-r}$ for the radial kernels.

\begin{samepage}
\begin{corollary}\label{cor:amplitude-sharp}
Suppose $a$ is not identically zero. For $A\ge2$ and $1<s\le2$,
\[
\begin{array}{c|cc}
 & \mathcal V_{\mathcal T}(A) & \mathcal B_{\mathcal T}(s)\\[2pt]\hline
 b\not\equiv0 & \asymp A\log(e+A) & \asymp\log(e+s')\\
 b\equiv0     & \asymp A           & \asymp 1
\end{array}
\]
If $b\equiv0$, then for every positive integrable $u$, every $F\in L^1(Mu)$ and every $\lambda>0$
there is a common projection at height $\lambda$ with $\lambda\Phi_u(1-e)\le C\|F\|_{1,Mu}$. When
$b\not\equiv0$
there is a single positive $u$ with $u,Mu\in L^p(\sigma)$ for every
finite $p\ge1$ for which this estimate fails on scalar indicators. The comparison
constants may depend on $n,\beta,a$ and the error constant in
\eqref{eq:class-error} and are uniform over $\M$.
\end{corollary}
\end{samepage}
\begin{proof}
The product kernel obeys \eqref{eq:class-holder} by Lemma~\ref{lem:variation}.
Write $k(x,y)=b(x)K(x,y)+D(x,y)$. H\"older continuity in $y$ gives
$|D(x,y)|\le C\rho(x,y)^{\beta-Q}$, whose row and column integrals are uniformly bounded.
Multiplication by $b$ and Schur's test give the $L^2$ truncation bound. For the column
annuli, hold $y$ fixed and subtract $a(y,y)K(x,y)$ instead. H\"older continuity in $x$
gives the same integrable majorant. This proves \eqref{eq:class-annuli}.
Formula \eqref{eq:szego-truncation} gives \eqref{eq:class-error} for the radial family.

If $b\not\equiv0$, take a ball on which $|b|\ge b_0>0$ and use a root ball inside it in Lemma~\ref{lem:log-tree}. For the separated sets $E,G$ in \eqref{eq:log-level},
\[
 \left|\int_G k(x,y)\,d\sigma(y)\right|
 \ge b_0\lambda-C_D\quad(x\in E),\qquad
 C_D=\sup_x\int_\Sph|D(x,y)|\,d\sigma(y)<\infty .
\]
Here $C_D$ is independent of the root and of $J$. For all sufficiently large $J$ the right side exceeds $b_0\lambda/2$, since $\lambda=c_nJ$. At arbitrarily small available scales, \eqref{eq:class-error} transfers this test to $\mathcal T$ at height $b_0\lambda/4$, by the estimate after \eqref{eq:sep-indicator}. The weights and the choices of $J$ in the proof of Theorem~\ref{thm:logarithmic} now give both lower orders. With $w=u=1$, one fixed large $J$ covers bounded $A$ and $s$ away from one. Theorem~\ref{thm:scalar-kernel-criterion} gives both upper estimates.

For $s=1$ rotate the single-target construction in Theorem~\ref{thm:logarithmic} so that its accumulation point lies inside $\{|b|>b_0/2\}$. Every sufficiently late root is contained in this set. The same kernel estimate with $b_0/2$ in place of $b_0$, together with \eqref{eq:fixed-target-cost} at $s=1$, gives a weak quotient bounded below by a constant times $J_j$ for $\ind_{G_j}$. As $J_j\to\infty$, this fixed pair gives the claimed failure.

If $b\equiv0$, the full kernel is bounded by $C\rho(x,y)^{\beta-Q}$.
For a positive operator the integral with this last positive kernel
is dominated by a sum of concentric ball averages with summable
coefficients $C2^{-j\beta}$, by \eqref{eq:balls}. The perturbations
are bounded by $C p_h^\beta$. The weak $(1,1)$ bound for $M$ gives $Mu<\infty$ almost everywhere,
and $Mu\ge u(\Sph)>0$. Hence $F\in L^1(Mu)$ belongs to $L^1_0$. Lemma~\ref{lem:bump-max} now applies
directly to $|F|+|F^*|$ with target $u$ and gives the stated cost.
This yields both upper orders since $Mw\le A w$ and $Mu\le M_su$.
For the reverse bounds apply \eqref{eq:sep-indicator} to the separated balls around a nonzero value of $k$. The weight $1+(A-1)\ind_E$ gives the linear lower bound. With $u=1$ the same balls give $\mathcal B_{\mathcal T}(s)\gtrsim1$ for every $s$.
\end{proof}

\subsection{Kernels with a directional principal part}
Corollary~\ref{cor:direction-principal} extends the diagonal amplitude test
to kernels whose leading term depends on the direction of approach.
Let \(k\) satisfy the kernel hypotheses of Theorem~\ref{thm:scalar-kernel-criterion}. The direction
parameters are \(y,v\in\Sph\) with \(v\perp y\), and \(|\theta|\le\pi/2\). Fix \(r_0>0\). For
\(0<r<r_0\) with \(r^2\le2\cos\theta\), put
\[
 x=(1-r^2 e^{i\theta})y+r\sqrt{2\cos\theta-r^2}\,v .
\]
Then \(\rho(x,y)=r\). Conversely, for a pair at distance \(r\) take \(r^2e^{i\theta}=1-\langle x,y\rangle\).
The perpendicular component has length \(r\sqrt{2\cos\theta-r^2}\). Normalize it to obtain \(v\),
or take any unit \(v\perp y\) if it vanishes.
Suppose \(P(y,\theta,v)\) is continuous on the compact set of direction parameters and
\[
 |r^Q k(x,y)-P(y,\theta,v)|\le\omega(r)
 \qquad\text{whenever }0<r<r_0,\quad r^2\le2\cos\theta ,
\]
where \(\omega\ge0\) is nondecreasing and \(\int_0^{r_0}\omega(r)\,dr/r<\infty\).
\begin{corollary}\label{cor:direction-principal}
In this class the growth law \(\mathfrak V_k(A)\asymp A\log(e+A)\) for \(A\ge2\) holds if and only if
\(P\not\equiv0\). If \(P\equiv0\) and \(k\) is nonzero off the
diagonal, \(\mathfrak V_k(A)\asymp A\). The same orders hold for the common projection constants of the hard
truncations in every nonzero semifinite algebra.
\end{corollary}
\begin{proof}
If \(P\not\equiv0\), continuity gives \(P(y_0,\theta_0,v_0)\ne0\) at some
\(|\theta_0|<\pi/2\). For \(y\) near \(y_0\), normalize
\(v_0-\langle v_0,y\rangle y\) to obtain a continuous unit vector \(v(y)\perp y\).
On a smaller ball, \(|P(y,\theta_0,v(y))|\ge c>0\).
Choose \(r_*<r_0\) with \(r_*^2<2\cos\theta_0\) and \(\omega(r_*)<c/2\), using monotonicity
and the Dini integral. The displayed parametrization now gives
\(|k(x,y)|\ge(c/2)r^{-Q}\) for every center in this ball and every \(0<r<r_*\).
Theorem~\ref{thm:local-nondegeneracy} gives the logarithmic lower bound, and
Theorem~\ref{thm:scalar-kernel-criterion} gives the matching upper bound.

If \(P\equiv0\), put \(r_j=2^{-j}r_0\). On \(r_{j+1}<d\le r_j\), \(j\ge1\), the size bound
\(|k(x,y)|\le 2^Q r_j^{-Q}\omega(r_j)\) bounds the integral of \(|kf|\) by
\(C\omega(r_j)M(|f|)(x)\). For \(j\ge2\), \((\log 2)\omega(r_j)\le\int_{r_j}^{2r_j}\omega(t)\,dt/t\).
The Dini integral therefore bounds the sum for \(j\ge2\), and the \(j=1\) term is finite.
On \(\rho(x,y)\ge r_0/2\) the kernel is bounded,
so it costs at most a constant times the whole-sphere average. For an
operator-valued $F$, apply Lemma~\ref{lem:bump-max} to $|F|+|F^*|$.
On the resulting projection the annular order bounds for both real and
imaginary parts sum uniformly in $h$. Since $Mw\le Aw$, this gives
the linear upper bound. At any nonzero off-diagonal value the separated test \eqref{eq:sep-indicator} gives the matching lower bound in every nonzero semifinite algebra.
\end{proof}

For \(k=aK+b\overline K\) with H\"older amplitudes of common exponent $\beta$, the proof of
Corollary~\ref{cor:amplitude-sharp} and conjugation give the kernel hypotheses. The remainder is uniformly $O(r^\beta)$ and
\[
 P(y,\theta,v)=a(y,y)e^{-in\theta}+b(y,y)e^{in\theta}.
\]
The two exponentials are linearly independent on every open interval.
The full logarithm therefore occurs exactly when at least one of
\(a(y,y), b(y,y)\) is nonzero at some \(y\). For \(K-\overline K\) the criterion applies even though the principal part vanishes in the
horizontal direction \(\theta=0\).

\subsection{Boundary values of the truncations}\label{subsec:truncation-limit}
We identify scalar limits by their action on the constant function and compare the two truncations on weighted $L^1$. For
$T_{h,\theta}$ as in \eqref{eq:class-error}, put
\[
 m_{h,\theta}(x)=(T_{h,\theta}-U_h)1(x),
\]
where $1$ denotes the constant scalar function. For each $(h,\theta)$, \eqref{eq:class-error} gives
$\|m_{h,\theta}\|_{L^\infty(\sigma)}\le C_{n,\beta}\Lambda$.
In this subsection take either $v=M_su$ with $u>0$, $u^s\in L^1(\sigma)$ and $1<s\le2$, or $v=u=w$ with $w\in A_1$.

\begin{proposition}\label{prop:mass-correction}
Let $0<h_j\le1$ with $h_j\to0$. For each $j$ let $A_j$ be either $U_{h_j}$ or a chosen $T_{h_j,\theta_j}$.
On scalar $L^2(\sigma)$ the sequence $(A_j)$ converges in the weak operator topology
if and only if $(A_j1)$ converges weakly in $L^2(\sigma)$. It converges in the strong
operator topology if and only if $(A_j1)$ converges in $L^2(\sigma)$ norm.

If $S$ and $T$ are two such weak operator limits along scales tending to zero,
then $S-T$ is multiplication by $S1-T1\in L^\infty(\sigma)$.

For every $F\in L^1(v)$ and $\epsilon>0$ there is a projection $e$ with
$\Phi_u(1-e)<\epsilon$ such that
\[
 \lim_{\delta\downarrow0}\
 \sup_{\substack{0<h<\delta\\\theta}}
 \big\|e\big((T_{h,\theta}-U_h)F-m_{h,\theta}F\big)e\big\|_\infty=0 .
\]
\end{proposition}
\begin{proof}
Write $Z_{h,\theta}F=(T_{h,\theta}-U_h)F-m_{h,\theta}F$.
For a polynomial $P$ in $z,\bar z$ with bounded coefficients in a finite-trace corner,
$Z_{h,\theta}P(x)$ is the integral of $P(y)-P(x)$ against the kernel difference in
\eqref{eq:class-error}. For $0<\gamma<\beta$ we have
$\|P(y)-P(x)\|_\infty\le C_P\rho(x,y)^\gamma$ since $|x-y|\le\sqrt2\,\rho(x,y)$. Hence
\[
 \sup_\theta\|Z_{h,\theta}P\|_\infty
 \le C_P\Lambda\sup_{x\in\Sph}\int_\Sph p_h^\beta(x,y)\rho(x,y)^\gamma\,d\sigma(y)
 \le C_{n,\beta,\gamma,P}\Lambda h^\gamma .
\]
By \eqref{eq:balls} the inner ball contributes $O(h^\gamma)$ to the integral and each annulus
$2^jh\le\rho(x,y)<2^{j+1}h$ contributes $O(h^\gamma 2^{-j(\beta-\gamma)})$.

For a scalar polynomial $P$ in $z,\bar z$, put
\begin{equation}\label{eq:row-limit}
 L_kP(x)=\int_\Sph k(x,y)(P(y)-P(x))\,d\sigma(y),\qquad
 \|A_jP-P\,A_j1-L_kP\|_\infty\le C_{n,\beta,\gamma,P}\Lambda h_j^\gamma .
\end{equation}
Indeed, the part of this absolutely convergent integral with $\rho(x,y)\le h_j$ is
at most $C_{n,\gamma,P}\Lambda h_j^\gamma$, by summing $\rho(x,y)^{\gamma-Q}$ on dyadic annuli.
The regularization error is bounded by the preceding polynomial estimate.
The $A_j$ are uniformly bounded on $L^2(\sigma)$ by \eqref{eq:class-annuli} and Schur's test
on $p_{h_j}^\beta$. If $A_j1\to b$ weakly or in norm, then $A_jP\to L_kP+bP$
in the same sense. The limit map on polynomials is bounded by $\sup_j\|A_j\|_{2\to2}$,
by weak lower semicontinuity of the norm. Density then gives the asserted operator
convergence on $L^2(\sigma)$. The converses follow by testing on $1$.

To compare two limits, put $b=S1-T1\in L^2(\sigma)$. Formula \eqref{eq:row-limit}
gives $(S-T)P=bP$ on scalar polynomials in $z,\bar z$. Thus
$\|bP\|_2\le\|S-T\|_{2\to2}\|P\|_2$. These polynomials are dense in
$L^2((1+|b|^2)\,d\sigma)$ by Stone--Weierstrass and regularity of this finite measure.
Approximating the indicator of each measurable set gives $|b|\le\|S-T\|_{2\to2}$
almost everywhere. Density in $L^2(\sigma)$ now gives $S-T=M_b$, where $M_bf=bf$.

For $G\in L^1(v)$, Lemma~\ref{lem:bump-max} applied to
$|G|+|G^*|$ controls $(T_{h,\theta}-U_h)G$ for every $h,\theta$.
A right spectral cut of $|G|$ controls all $m_{h,\theta}G$ by their
uniform scalar bound. Their meet controls $Z_{h,\theta}G$ at height
$t$ with discarded trace at most
$C_{n,\beta}\Lambda\|G\|_{1,Mu}/t$, since $u\le Mu$ almost everywhere.
Here $Mu\le v$ in the two-weight case and $Mw\le[w]_{A_1}w$ in the
one-weight case. The polynomial estimate and the density argument in the proof of Corollary~\ref{cor:bau} now give the limit uniformly in $\theta$, since $v\,d\sigma$ is finite.
\end{proof}

Let $U_h^K$ denote the hard truncation of $K$. For the same distance $\rho$, Kor\'anyi and V\'agi~\cite[Theorem~7.1 and the following remark, p.~627]{KoranyiVagi}
obtained the scalar principal value $\Sz-\tfrac12\Id$ for $n>1$. We verify the sign with our
normalization of $\sigma$ and prove simultaneous weighted convergence on a common projection.
\begin{corollary}\label{cor:hard-normalization}
Under the weight assumptions of Proposition~\ref{prop:mass-correction}, for every $F\in L^1(v)$ one has
\[
 U_h^K F\longrightarrow \Sz F-\tfrac12 F \quad(h\downarrow0),
 \qquad \Sz_rF\longrightarrow\Sz F \quad(r\uparrow1)
\]
bilaterally almost uniformly with respect to $\Phi_u$. For each $\epsilon>0$ the two limits hold on one projection $e$ with $\Phi_u(1-e)<\epsilon$.
\end{corollary}
\begin{proof}
By unitary invariance $c_h=U_h^K1$ is constant. At $e_1$ put $\varepsilon=h^2$,
$\Omega_\varepsilon=\{w\in\D:|1-w|>\varepsilon\}$ and
$G(w)=(1-w)^{-1}[(1-|w|^2)/(1-\bar w)]^{n-1}$.
Since $\partial_{\bar w}G=(n-1)(1-|w|^2)^{n-2}(1-\bar w)^{-n}$,
\eqref{eq:push} and the Cauchy--Green formula give
$c_h=(2\pi i)^{-1}\int_{\partial\Omega_\varepsilon}G\,dw$. Since $n\ge2$, $G$ vanishes on the outer arc. On the inner arc put $w=1-\varepsilon e^{i\theta}$. With the clockwise orientation, $\theta$ decreases from $\theta_\varepsilon=\arccos(\varepsilon/2)$ to $-\theta_\varepsilon$, and $dw/(1-w)=-i\,d\theta$. Thus
\[
 c_h=\frac1{2\pi}\int_{-\theta_\varepsilon}^{\theta_\varepsilon}
        (2\cos\theta-\varepsilon)^{n-1}e^{i(n-1)\theta}\,d\theta .
\]
Dominated convergence and the binomial formula give
\begin{equation}\label{eq:cutoff-mass}
 \lim_{h\downarrow0}c_h
 =\frac1{2\pi}\int_{-\pi/2}^{\pi/2}(1+e^{2i\theta})^{n-1}\,d\theta
 =\tfrac12 .
\end{equation}

For $r=1-h^2$ the row integrals are $\Sz_r1=1$ and $U_h^K1=c_h$.
By \eqref{eq:row-limit} and \eqref{eq:cutoff-mass}, $\Sz_r-U_h^K\to\frac12\Id$
strongly on scalar $L^2(\sigma)$. Since $\Sz_r\to\Sz$ strongly, $T=\Sz-\frac12\Id$.
The same limit holds on $L^2_0$ by uniform boundedness and density of simple tensors. Put $Z_hF=(\Sz_r-U_h^K)F-(1-c_h)F$.

For $F\in L^1(v)$, Proposition~\ref{prop:mass-correction} gives $Z_hF\to0$
bilaterally almost uniformly. Theorem~\ref{thm:logarithmic} and the density argument in Corollary~\ref{cor:bau} give the radial limit on $L^1(v)$. Since $u\le v$ almost everywhere, the projection $p_N=\ind_{[0,N]}(|F|)$ has $\Phi_u(1-p_N)\le\|F\|_{1,u}/N$. On this projection \eqref{eq:cutoff-mass} gives $(1-c_h)F\to F/2$ after compression. Taking the meet of $p_N$ and the cuts for the radial limit and $Z_hF$ proves both limits on one projection.
\end{proof}

For the H\"older amplitude of Corollary~\ref{cor:amplitude-sharp},
let $m_h^a$ be the row difference of $aK_{1-h^2}$ and the hard
truncation of $aK$. By \eqref{eq:szego-truncation},
\[
 |m_h^a(x)-a(x,x)(1-c_h)|
 \le C\int_\Sph \rho(x,y)^\beta p_h^2(x,y)\,d\sigma(y)
 \le C' h^\beta .
\]
The last bound follows from the annular sum above, since $\beta<2$.
Proposition~\ref{prop:mass-correction} shows that the difference of
these two operators on $F$ tends bilaterally almost uniformly to
$a(x,x)F/2$, using the spectral cut $\ind_{[0,N]}(|F|)$ as in Corollary~\ref{cor:hard-normalization} to pass from uniform convergence of the coefficient to its product with $F$. For the lower-bound tests $F=\ind_G p$, this multiplication
term vanishes on the disjoint set $E$ where the image is measured.

\subsection{Source levels and the boundary weak norm}\label{subsec:source-levels}

For positive locally integrable $u,v$, the inequality $Mu\le\mathcal A(v,u)v$
allows us to apply Lemma~\ref{lem:bump-local} on each dyadic level of $v$.
The cost of adding these estimates depends on the distribution of the source norm
among the levels.

\begin{theorem}\label{thm:weight-entropy}
Let $u,v$ be positive locally integrable weights with $A=\mathcal A(v,u)<\infty$.
For $j\in\mathbb Z$ write $D_j=\{2^j\le v<2^{j+1}\}$. Given $0\ne F\in L^1(v)$,
let $p_j=\|F\ind_{D_j}\|_{1,v}/\|F\|_{1,v}$ be the fraction of its source norm on $D_j$. Then
\begin{equation}\label{eq:weight-entropy}
 \|\Sz F\|_{1,\infty(u)}
 \le C_n A\,\|F\|_{1,v}
       \left(1+\sum_{p_j>0}p_j\log\frac1{p_j}\right).
\end{equation}
The entropy sum may be infinite. If $F$ is supported on at most $N$ such levels, the factor in
parentheses is at most $1+\log N$. For every integer $N\ge1$,
\[
 \sup\big\{W(v,u):\ \mathcal A(v,u)\le1,\
         \#\{j:\sigma(D_j)>0\}\le N\big\}\asymp_n 1+\log N
\]
in every nonzero semifinite algebra. The lower estimate is witnessed by $\ind_Gp$ for any nonzero finite-trace projection $p\in\M$.
\end{theorem}
\begin{proof}
The whole-sphere test gives $v\ge u(\Sph)/A>0$ almost everywhere. We use the
unweighted weak extension of $\Sz$ on $L^1(v)$ and the lower semicontinuity
proved in \eqref{eq:target-lsc}.

Put $F_j=F\ind_{D_j}$ and $H_j=\Sz F_j$. On $D_j$ one has $Mu\le A2^{j+1}$. For every
finite-corner test $g$ supported there, Lemma~\ref{lem:bump-local} gives
$\|\Sz g\|_{1,\infty(u)}\le C_n A2^{j+1}\|g\|_{L^1_0}\le C'_n A\|g\|_{1,v}$.
Approximate $F_j$ in $L^1(v)$ by such tests. Their images converge in unweighted measure, so the
preceding limit inequality gives $\|H_j\|_{1,\infty(u)}\le C'_n A\|F_j\|_{1,v}=:b_j$.

Fix a finite set $I\subset\{j:p_j>0\}$ and numbers $\theta_j>0$ with $\sum_{j\in I}\theta_j\le1$.
At height $\lambda>0$, split each $H_j$ on the right by the spectral projections of $|H_j|$ for
$[0,\theta_j\lambda/4]$, $(\theta_j\lambda/4,\lambda]$ and $(\lambda,\infty)$.
The first parts sum to an operator of norm at most $\lambda/4$. The join of the right supports
of the last parts has $\Phi_u$-trace at most $\lambda^{-1}\sum_{j\in I}b_j$.
The $j$th middle part has trace norm at most $b_j(1+\log(4/\theta_j))$ by integration of the
distribution function. Write $Y$ for the sum of the middle parts. Intersect the complement of
the join with $\ind_{[0,\lambda/2]}(|Y|)$. On this projection the right restriction of the full sum
has norm at most $3\lambda/4$. Chebyshev's inequality and \eqref{eq:right-cut} give
\[
 \left\|\sum_{j\in I}H_j\right\|_{1,\infty(u)}
 \le C\sum_{j\in I} b_j\left(1+\log(1/\theta_j)\right).
\]
When the entropy sum is finite, take $\theta_j=p_j$ on $I$. Their sum is at most one,
and $b_j=C'_n A\|F\|_{1,v}p_j$ gives a bound uniform in $I$.
The symmetric partial sums of $F_j$ converge in $L^1_0$ to $F$. Their images converge in
unweighted measure, so lower semicontinuity gives \eqref{eq:weight-entropy}.
For infinite entropy the right-hand side is infinite.
On at most $N$ levels, Jensen's inequality gives
$\sum_{p_j>0}p_j\log(1/p_j)\le\log\#\{j:p_j>0\}\le\log N$.

For the lower bound fix the root radius in Lemma~\ref{lem:log-tree} and take $a=\ind_H/\sigma(H)$ as in the proof of \eqref{eq:log-witness}. With $u=1+a$ and $v=1+Ma=Mu$ the ball testing constant is one. By \eqref{eq:log-source} we have $\int_G v\,d\sigma\le C_n$, while $u(E)\ge c_n$ and $\lambda=c_nJ$. Thus the weak quotient for $\ind_G$ is at least $c_n'J$. Since $a\le C_ng$, the interval $[1,1+\|a\|_\infty]$ contains the range of $v$ and meets at most $2+\log_2(1+\|a\|_\infty)\le C_n L$ dyadic levels by \eqref{eq:tree-size}. Thus the total number of occupied levels is at most
$C_*2^{QJ}$ with $C_*$ dimensional. For large $N$ take the largest $J$ with $C_*2^{QJ}\le N$.
Then $J\asymp_n\log N$. The constant weight with $G=\Sph$ covers the remaining $N$.
Multiplication of $\ind_G$ by $p$ multiplies both its source norm and the target distribution by
$\tau(p)$.
\end{proof}

\section{Testing for sharpness and intermediate growth}\label{sec:sharp-tests}
\subsection{Separated tests for the hard truncations}
We prove Theorem~\ref{thm:sharpness-criterion} by comparing the weak constant with separated
tests at the same scales. Let $\mathcal H$ be $(0,1]$ or $\{2^{-j}:j=0,1,\ldots\}$. Restricting the
scales in \eqref{eq:test} to $\mathcal H$ defines $D_k^{\mathcal H}$.
Write $\mathfrak V_{k,\chi}^{\mathcal H}(A)$ for the supremum, over $[w]_{A_1}\le A$,
of the scalar weak $(1,1)$ norm of $f\mapsto\sup_{h\in\mathcal H}|T_h^\chi f|$
on $L^1(w\,d\sigma)$.
On each strip $0<h_0\le h\le1$ the cutoff kernel is continuous in $(x,y,h)$
and vanishes near the diagonal. It is bounded by compactness. For
$f\in L^1(\sigma)$, dominated convergence gives continuity of $T_h^\chi f(x)$
in $(x,h)$. Thus rational scales suffice for the full supremum. For hard
truncations the same reduction follows from the right continuity proved after
\eqref{eq:scalar-corner-cut}.

We use one consequence of nonatomicity twice. Let $D\subset\Sph$ be measurable, let $q:D\to[0,1]$ be measurable, and let $\mathcal K$ be a compact subset of $L^1(D,\sigma)$. Given $\varepsilon>0$, there is a measurable $B\subset D$ such that
\[
 \sup_{\phi\in\mathcal K}\left|\int_D(\ind_B-q)\phi\,d\sigma\right|<\varepsilon .
\]
Choose a finite $\varepsilon/3$-net in $\mathcal K$. Approximate its members in $L^1$ to within $\varepsilon/3$ by simple functions on a common finite partition. In each cell $P$, choose a subset of measure $\int_Pq\,d\sigma$ and take their union $B$. The displayed integral vanishes for each simple function, and $|\ind_B-q|\le1$ gives the bound on $\mathcal K$.

\begin{proposition}\label{prop:separated-test}
There are dimensional constants \(C_1,C_2,C_3\ge1\) such that for either choice of $\mathcal H$,
\[
 tD_k^{\mathcal H}(t)\le C_1\mathfrak V_{k,\chi}^{\mathcal H}(C_2t),\qquad
 \mathfrak V_{k,\chi}^{\mathcal H}(t)\le C_1tD_k^{\mathcal H}(C_3t)\qquad(t\ge2).
\]
\end{proposition}
\begin{proof}
Fix a test in \eqref{eq:test} with scales in $\mathcal H$. Put \(b=g^{s_t}\) and
\(\delta=1/s_t=1-1/t\), so \(v=M_{s_t}g=(Mb)^\delta\).
By \eqref{eq:max-power}, $Mv\le C_ntv$.
For \(w_0=g+t^{-1}v\), the inequality \(Mg\le v\) gives \(Mw_0\le C_ntw_0\).
Since \(w_0(E)\ge1\) and \(\|f\|_{1,w_0}=t^{-1}\int_G|f|v\,d\sigma\), testing at heights
below the numerator in \eqref{eq:test} gives \(tD_k^{\mathcal H}(t)\le\mathfrak V_{k,\chi}^{\mathcal H}(C_2t)\).

Conversely, fix \([w]_{A_1}\le t\) and choose \(C_3=C_3(n)\) so that \(s_{C_3t}\le1+c_n/t\)
for \(t\ge2\). Since \([w]_{A_\infty}\le t\), \eqref{eq:reverse-maximal} applies with this exponent.

Fix \(f\in L^1(w\,d\sigma)\), \(\lambda>0\) and finitely many scales $h_j\in\mathcal H$.
Since \(w\ge w(\Sph)/t\) almost everywhere, \(f\in L^1(\sigma)\).
Put \(m_D=\max_j|T^\chi_{h_j}(f\ind_D)|\) for measurable \(D\) and \(E_0=\{m_\Sph>\lambda\}\). Assume \(w(E_0)>0\).
For fixed $h_1,\ldots,h_J$, the rows $k^\chi_{h_j}(x,\cdot)f$, $x\in\Sph$, form a compact subset of $L^1(\sigma)$ by joint continuity of the kernels and integrability of $f$. Adjoin $w\ind_{E_0}$ to this family and apply the preceding approximation with $D=\Sph$, $q=1/2$ and $\varepsilon<\min\{\lambda,w(E_0)\}/8$. The resulting set $H$ satisfies
\[
 m_H>3\lambda/8\ \text{on }E_0,\qquad
 w(E_0\setminus H)>3w(E_0)/8.
\]
Choose a compact $E\subset(E_0\setminus H)\cap\{w\le B_0\}$ of weight at least $w(E_0)/4$, first taking $B_0$ large and then using inner regularity. Choose a compact $G\subset H$ with $\max_j\|k^\chi_{h_j}\|_\infty\int_{H\setminus G}|f|\,d\sigma<\lambda/8$. Then $E$ and $G$ have positive distance and $m_G>\lambda/4$ on $E$.
The density \(g=w\ind_E/w(E)\) is bounded and \eqref{eq:reverse-maximal} gives
\(M_{s_{C_3t}}g\le C_ntw/w(E)\). Testing \eqref{eq:test} with \(f\ind_G\) gives
\(\lambda w(E_0)\le 4\lambda w(E)\le C_ntD_k^{\mathcal H}(C_3t)\|f\|_{1,w}\).
Exhaust the rational scales in $\mathcal H$ by increasing finite sets and use continuity from below for $w\,d\sigma$.
\end{proof}

\begin{proof}[Proof of Theorem~\ref{thm:sharpness-criterion}]
For $0<h\le1$ choose $\delta=h$ in the full case and round $h$ down to a dyadic $\delta$ otherwise. Then $\delta\le h<2\delta$, and the kernels of $U_h$ and $T^\chi_\delta$ differ only on $\delta\le d\le2\delta$. The size bound and \eqref{eq:balls} give
\[
 |U_h f(x)-T^\chi_\delta f(x)|\le C_n\Lambda M|f|(x).
\]
With $T^*_{\mathcal H}f=\sup_{\delta\in\mathcal H}|T^\chi_\delta f|$, this gives
$U^*f\le T^*_{\mathcal H}f+C_n\Lambda M|f|$. Taking $h=\delta$ gives $T^*_{\mathcal H}f\le U^*f+C_n\Lambda M|f|$. At half the testing height the scalar case of Lemma~\ref{lem:bump-max} bounds either weak constant by twice the other plus $C_n\Lambda A$. Proposition~\ref{prop:separated-test} now gives, for either $\mathcal H$ and $A\ge2C_2$,
\[
 c A D_k^{\mathcal H}(A/C_2)-C_n\Lambda A
 \le\mathfrak V_k(A)
 \le C A D_k^{\mathcal H}(C_3 A)+C_n\Lambda A .
\]
In the scalar case the one-weight consequence of Theorem~\ref{thm:scalar-kernel-criterion} bounds $\mathfrak V_k(A)$ by $C_{n,\beta}\Lambda A\log(e+A)$. The left inequality thus gives $D_k^{\mathcal H}(t)\lesssim_{n,\beta}\Lambda\log(e+t)$. If $D_k^{\mathcal H}(t)\gtrsim\log t$ for all sufficiently large $t$, the same inequality gives $\mathfrak V_k(A)\gtrsim A\log A$. Conversely, a lower bound $\mathfrak V_k(A)\gtrsim A\log A$ absorbs the linear error in the second inequality. Setting $A=t/C_3$ gives the test lower bound for every sufficiently large $t$. This proves the scalar equivalence for both choices of scales.

The one-weight upper bound in Theorem~\ref{thm:scalar-kernel-criterion} holds in
every algebra. The finite-corner argument following \eqref{eq:interior-radii} transfers
the scalar lower bound to each nonzero $\M$. Conversely, the asserted uniform lower
bound includes $\M=\mathbb C$, so the scalar equivalence gives the testing condition.
\end{proof}

For $\mathcal H=\{2^{-j}:j=0,1,\ldots\}$ write $D_k^{\rm dyad}=D_k^{\mathcal H}$.
Let $I_k(t)$ denote the same supremum in \eqref{eq:test} restricted further to
$f=\ind_G$. The full logarithmic order in \eqref{eq:iff} is equivalent to
$I_k(2^m)\ge cm$ for some $c>0$ and all sufficiently large integers $m$. To see this,
we first prove
\[
 I_k(t)\le D_k^{\rm dyad}(t)\le 4\sqrt{2}\,I_k(t).
\]
The dyadic supremum over nonnegative inputs equals $I_k(t)$. Indeed, fix $E,G,g$ and finitely many dyadic scales. Truncation of $f\ge0$ changes each output uniformly on $E$ by at most $\max_j\|k_{h_j}^\chi\|_\infty$ times the $L^1$ error, and the denominator converges since $v=M_{s_t}g$ is bounded. By homogeneity take $0\le f\le1$ on $G$. Apply the approximation preceding Proposition~\ref{prop:separated-test} on $G$ with $q=f$. Use the rows $k^\chi_{h_j}(x,\cdot)|_G$, $x\in E$, together with $v|_G$. This compact family in $L^1(G,\sigma)$ gives indicator approximants with error at most $\varepsilon$ in all outputs on $E$ and in the source integral. By inner regularity we can take compact subsets of the chosen sets losing at most $\varepsilon$ in measure. The rows and $v$ are bounded, so these further errors tend to zero. Using each compact subset as the new source set, the minima on $E$ converge and the denominators tend to the positive denominator for $f$. This proves the equality for nonnegative inputs.

For a complex input with numerator $a>0$, write $f=f_1-f_2+i(f_3-f_4)$ using the positive and negative parts of its real and imaginary parts. The four compact sets
\[
 E_\ell=\{x\in E:\max_j|T_{h_j}^\chi f_\ell(x)|\ge a/4\}
\]
cover $E$. Write $b_\ell=\int_{E_\ell}g\,d\sigma$ and $v=M_{s_t}g$. If $b_\ell>0$, test the nonnegative case on $E_\ell$ with density $g\ind_{E_\ell}/b_\ell$ and input $f_\ell$. The new source weight is bounded by $v/b_\ell$, so
\[
 a b_\ell\le 4 I_k(t)\int_G f_\ell v\,d\sigma .
\]
This also holds when $b_\ell=0$. Sum over $\ell$, using $\sum b_\ell\ge1$ and $\sum f_\ell=|\operatorname{Re}f|+|\operatorname{Im}f|\le\sqrt2\,|f|$, to obtain the comparison. Since $s_t$ decreases with $t$, so does $M_{s_t}g$, and hence $I_k(t)$ is nondecreasing. For $2^m\le t<2^{m+1}$ the lower bound $I_k(2^m)\ge cm$ gives $I_k(t)\gtrsim\log t$. The converse follows by taking $t=2^m$.

\subsection{A test using only kernel rows}
To eliminate \(f\) from \eqref{eq:test}, take admissible \(E,G,g\) and partition \(E\) into finitely
many compact sets \(E_i\). On \(E_i\times G\) put \(R=\zeta_i k^\chi_{h_i}\), with \(h_i\in(0,1]\)
and \(\zeta_i\) an eighth root of unity. Write \(\mathcal P(E)\) for the Borel probability measures on \(E\) and set
\[
 B_k(t)=\sup_{E,G,g,(E_i,h_i,\zeta_i)}
 \inf_{\mu\in\mathcal P(E)}
 \operatorname*{ess\,sup}_{y\in G}
 \frac{\left|\int_E R(x,y)\dd\mu(x)\right|}{M_{s_t}g(y)} .
\]
The essential supremum is taken with respect to \(\sigma\) on \(G\).
\begin{corollary}\label{cor:rows}
For \(t\ge2\) one has \(\cos(\pi/8)D_k(t)\le B_k(t)\le D_k(t)\).
Thus \(B_k(t)\) may replace \(D_k(t)\) in \eqref{eq:iff}. If the phases on the pieces may be any complex numbers of modulus one, the row supremum equals \(D_k(t)\) for every \(t\ge2\). For fixed data a probability in \(\mathcal P(E)\) attains the infimum. Finitely supported probabilities give the same infimum.
\end{corollary}
\begin{proof}
Put \(v=M_{s_t}g\ge1\). Each \(E_i\) is open and closed in \(E\), so \(R\in C(E\times G)\).
Use the weak-star topology on the compact convex set \(\mathcal P(E)\) and the norm topology
on the complex \(L^1(G,v\,d\sigma)\) unit ball. The functional
\(\operatorname{Re}\int_E\int_G R(x,y)f(y)\,d\sigma(y)\,d\mu(x)\) is separately continuous
and real affine in each variable. The minimax theorem of Sion~\cite[Corollary~3.3, p.~174]{Sion} gives
\[
 \inf_{\mu\in\mathcal P(E)}
 \left\|\frac{\int_E R(x,\cdot)\,d\mu(x)}{v}\right\|_{L^\infty(G)}
 =
 \sup_{\int_G |f|v\,d\sigma\le1}\min_{x\in E}
        \operatorname{Re}\int_G R(x,y)f(y)\,d\sigma(y).
\]
For fixed $\mu$, the supremum over $f$ gives the dual norm on the left. For fixed
$f$, minimizing the real pairing over $\mu$ amounts to evaluating it at a point
of minimum in $E$. Bounding this real part by the maximum of the moduli over the
selected scales gives $B_k(t)\le D_k(t)$ for any choice of unit phases.

The family $\{R(\cdot,y):y\in G\}$ is compact in $C(E)$. A finite $\varepsilon$-net shows that weak-star convergence of probabilities is uniform on this family. Since $v\ge1$, the norm on the left is continuous in $\mu$ and has a minimizer
on $\mathcal P(E)$. Weak-star density gives the same infimum over finitely supported probabilities.
A point mass need not minimize it. For $k\equiv1$, let $E$ consist of two disjoint
positive-measure compact pieces with phases $1$ and $-1$, and take $2h<\operatorname{dist}_\rho(E,G)$.
Each point mass gives $\|1/v\|_{L^\infty(G)}>0$, while a probability assigning mass $1/2$ to each piece gives zero.

Conversely, normalize a test in \eqref{eq:test} by \(\int_G|f|v\,d\sigma=1\) and let its numerator be \(a>0\). For an integer \(m\ge3\), take the \(m\)th roots of unity. For every \(x\in E\), some scale \(h_j\) and some root \(\zeta\) give \(\operatorname{Re}(\zeta T^\chi_{h_j}f(x))\ge a\cos(\pi/m)\). These finitely many closed sets cover \(E\). Assign each point to the first set containing it. Choose compact subsets of the resulting disjoint Borel pieces with union \(E'\) of mass \(b=\int_{E'}g\,d\sigma>1-\varepsilon\). With \(g'=g\ind_{E'}/b\) the new weight satisfies \(M_{s_t}g'\le v/b\), so \(bf\) belongs to the new unit ball. The minimax identity gives a row value at least \(ba\cos(\pi/m)\). Let \(\varepsilon\downarrow0\) and take the supremum over tests. The choice \(m=8\) gives the stated finite-phase bound. Allowing all unit phases and letting \(m\to\infty\) gives equality.
\end{proof}

\subsection{What fixed-center tests determine}
Theorem~\ref{thm:local-nondegeneracy} uses a set of centers of positive measure.
Proposition~\ref{prop:pole} tests what remains when there is only one such center.
In the next two propositions $\mathcal T$ satisfies \eqref{eq:class-error} with a common bound
and has members at arbitrarily small scales. In particular one may take the hard truncations.
\begin{proposition}\label{prop:pole}
For each \(o\in\Sph\) there is a kernel satisfying the hypotheses of
Theorem~\ref{thm:scalar-kernel-criterion} with \(\beta=1\) and
\(|k(x_s,o)|\ge s^{-Q}\) at points with \(\rho(x_s,o)=s\) for all sufficiently small \(s>0\).
For this kernel \(\mathcal V_{\mathcal T}(A)\asymp A\) for \(A\ge2\).
\end{proposition}
\begin{proof}
Since \(n\ge2\), choose a unit vector \(v\perp o\) and put \(r(x)=\rho(x,o)\).
Take a smooth \(0\le\psi\le1\) on \([0,\infty)\), equal to one near zero and supported in
\([0,1/8]\). Off the diagonal put
\[
 k(x,y)=\frac{\operatorname{Re}\langle x,v\rangle}{r(x)^{Q+1}}\,
                \psi\bigl(r(y)/r(x)\bigr) \quad(x\ne o),
 \qquad k(o,y)=0 .
\]
On the support, \(8r(y)\le r(x)\), so \(d\asymp r(x)\) and \(d\ge7r(y)\).
Thus for every \(y\ne o\) the column vanishes when \(0<d<7r(y)\).
Since \(|\langle x,v\rangle|\le\|x-o\|\le\sqrt2\,r(x)\), the size bound follows.
Both \(r\) and \(\operatorname{Re}\langle\cdot,v\rangle\) are \(\rho\)-Lipschitz.
If \(\rho(x,x')=\delta<d/16\) and either kernel value is nonzero, then
\(r(x),r(x')\asymp d\) and \(r(y)\lesssim d\). The ratio \(r(y)/r(x)\) therefore varies
by \(O(\delta/d)\) and the prefactor by \(O(\delta d^{-Q-1})\). Moving \(y\) instead changes
only the ratio, by at most \(\delta/r(x)\lesssim\delta/d\) whenever either value is nonzero.
Size gives \eqref{eq:class-holder} for \(d/16\le\delta\le d/2\).

The unitary reflection \(z\mapsto z-2\langle z,v\rangle v\) fixes \(o\) and negates \(k(z,y)\).
Hence the integral over each annulus about \(o\) of positive inner radius vanishes.
Moving a boundary of radius \(t\) from \(o\) to \(y\) affects only the shell
\(|r(z)-t|\le r(y)\). On the support, \(r(y)\le r(z)/8\), hence \(8t/9\le r(z)\le8t/7\).
By \eqref{eq:balls} the integral of \(r(z)^{-Q}\) on this shell is bounded independently of \(t,y\).
Applying this estimate at both boundaries proves the column bound in \eqref{eq:class-annuli}.
For \(x\ne o\) the absolute row is bounded by \(C r(x)^{-Q}\ind_{B(x,2r(x))}\).
Thus \(|U_h f|\le C_n M|f|\), giving the scalar \(L^2(\sigma)\) estimate.

For operator-valued \(F\), put \(D=|F|+|F^*|\). By \eqref{eq:polar-form}, both signs of the real and imaginary parts of \(T_{h,\theta}F(x)\)
are bounded in operator order, for \(x\ne o\), by
\[
 C_n\langle D\rangle_{B(x,2r(x))}
 +\Lambda\int_\Sph p_h^\beta(x,y)D(y)\,d\sigma(y).
\]
Lemma~\ref{lem:bump-max} controls both terms on one projection, with \(Mw\le Aw\).
For \(0<s<1\), \(x_s=(1-s^2)o+s\sqrt{2-s^2}\,v\) gives \(r(x_s)=s\)
and \(k(x_s,o)=\sqrt{2-s^2}\,s^{-Q}\). The two-ball test gives the linear lower bound.
\end{proof}

\begin{proposition}\label{prop:moving}
There exists a kernel satisfying the size bound and \eqref{eq:class-holder}--\eqref{eq:class-annuli} such that, for every fixed $y\in\Sph$, some $\varepsilon_y>0$ satisfies
\begin{equation}\label{eq:pointwise}
 k(x,y)=0\qquad(0<\rho(x,y)\le\varepsilon_y),
\end{equation}
and every family specified above satisfies $\mathcal V_{\mathcal T}(A)\asymp A\log(e+A)$ for $A\ge2$.
\end{proposition}
\begin{proof}
Fix a pole \(c_*\) and the real circle of Lemma~\ref{lem:log-tree}. For \(j\ge2\) put \(c_j=p_{2^{-j}}(c_*)\), \(R_j=2^{-j-5}\) and \(B_j=B(c_j,R_j)\). For \(i<j\) the center distance is at least \(2^{-i}-2^{-j}\ge2^{-i-1}>R_i+R_j\).
Choose \(C/R_j\)-Lipschitz cutoffs \(0\le\chi_j\le1\) supported in \(B_j\) and equal to one
on \(\tfrac12 B_j=B(c_j,R_j/2)\). Use this half-ball as the root in Lemma~\ref{lem:log-tree}, with $J=j$ and $L_j=2^{Qj}$. By \eqref{eq:log-level} and the smooth-weight estimate \eqref{eq:tree-characteristics}, there are separated sets $E_j,G_j$ in the half-ball, a level $\lambda_j=c_n j$ with $\operatorname{Re}\Sz\ind_{G_j}>\lambda_j$ on $E_j$, and a smooth positive weight $w_j$ satisfying
\[
 [w_j]_{A_1}\le C L_j,\qquad \lambda_j w_j(E_j)\ge c j L_j w_j(G_j).
\]
The tree gives \(\operatorname{dist}_\rho(E_j,G_j)\ge8d_j\), where
\[
 d_j=(R_j/2)(\eta2^{-j})^{L_j}.
\]
Use the nondecreasing cutoff $\chi_0$ from Subsection~\ref{subsec:scalar-truncations}. For $\varepsilon>0$ put $K^\varepsilon(x,y)=\chi_0(\rho(x,y)/\varepsilon)K(x,y)$ off the diagonal, and set
\begin{equation}\label{eq:sum}
 k_j(x,y)=\chi_j(x)K^{d_j}(x,y)\chi_j(y),\qquad k=\sum_{j\ge2}k_j .
\end{equation}
At most one $\chi_j(y)$ is nonzero for a fixed $y$. If such a $j$ exists, take $\varepsilon_y=d_j$. Otherwise the entire column vanishes. This proves \eqref{eq:pointwise}. To see the dependence on $y$, put $s_j=R_j/4$ and $z_j=p_{s_j}(c_j)$. Both outer cutoffs equal one and $s_j\ge2d_j$. The centers lie on the same real circle, so $s_j^Q k(z_j,c_j)=1$.

We verify the kernel bounds also for $k_a=\sum_j a_jk_j$ with $|a_j|\le1$. Write $d=\rho(x,y)$ and $\delta=\rho(x,x')\le d/2$. The size bound for $K^\varepsilon$ follows from $|K|=d^{-Q}$. If the inner cutoff changes between $x$ and $x'$, then $2\varepsilon/3\le d\le4\varepsilon$, so its change is at most $C\delta/d$. Lemma~\ref{lem:variation} for $\delta$ small relative to $d$, and size otherwise, give
\[
 |K^\varepsilon(x,y)-K^\varepsilon(x',y)|\le C_n\delta d^{-Q-1}.
\]
For the one block that can contribute at $y$, either both outer cutoffs at $x,x'$ vanish or $d\le4R_j$. The Lipschitz bound on $\chi_j$ then gives \eqref{eq:class-holder} in the first variable with $\beta=1$. Conjugate symmetry of $K^\varepsilon$ gives the other estimate by replacing $a_j$ with $\overline{a_j}$.

Since $\chi_0'$ has integral one on $[1,2]$,
\[
 \ind_{\{d>h\}}\chi_0(d/\varepsilon)K
   =\int_1^2\chi_0'(s)\ind_{\{d>\max(h,s\varepsilon)\}}K\,ds .
\]
For $\varepsilon=d_j$ the truncation radii on the right are at most one when $h\le1$. Thus the scalar $L^2$ bound for the hard truncations of $K$ also holds uniformly for those of $K^{d_j}$. The same identity on an annulus $b<d\le c$ averages column integrals over $\max(b,sd_j)<d\le c$, taking the integral to be zero for an empty annulus. These are uniformly bounded by \eqref{eq:class-annuli} for $K$.

Multiplication by the outer cutoffs preserves the $L^2$ bound for each block. Their disjoint supports give the bound for the sum by adding squared norms. For $\chi_j(y)\ne0$, only the annulus $b<d\le\min(c,2R_j)$ contributes to the column integral. Replacing $\chi_j(x)$ by $\chi_j(y)$ on this annulus gives $a_j\chi_j(y)^2$ times a column integral of $K^{d_j}$, already bounded. The remainder is bounded by $C R_j^{-1}\int_{0<d\le2R_j} d^{1-Q}\,d\sigma(x)\le C_n$ by \eqref{eq:balls}. This proves \eqref{eq:class-annuli} uniformly in $a$.

On $E_j\times G_j$ the cutoffs in \eqref{eq:sum} are one because $\operatorname{dist}_\rho(E_j,G_j)\ge8d_j$. Hence $k_a=a_j K$ there. By \eqref{eq:log-level} and \eqref{eq:sep-indicator}, $\mathcal V_{\mathcal T}(A)\ge |a_j|\lambda_j w_j(E_j)/w_j(G_j)\gtrsim |a_j|jL_j$ whenever $A\ge[w_j]_{A_1}$ and the family is associated with $k_a$.

For \(k\) in \eqref{eq:sum}, take \(a_j=1\) throughout. Fix \(C_*\) with \([w_j]_{A_1}\le C_*2^{Qj}\).
For large \(A\), choose \(j\) with \(C_*2^{Qj}\le A<C_*2^{Q(j+1)}\), so \(L_j\asymp A\) and \(j\asymp\log A\).
The two-ball test at \((z_2,c_2)\) covers bounded \(A\ge2\). The upper bound is Theorem~\ref{thm:scalar-kernel-criterion}.
\end{proof}

\subsection{Growth strictly between the two endpoint orders}
We use the blocks of Proposition~\ref{prop:moving} at decreasing amplitudes. The next estimate controls the contribution of a single bounded block.
\begin{lemma}\label{lem:bounded-kernel-levels}
Suppose the kernel hypotheses of Theorem~\ref{thm:scalar-kernel-criterion} hold with $\Lambda=1$, and $|k|\le B$ with $B\ge2$. For $[w]_{A_1}\le A$, the common weak constant of the hard truncations is at most
\[
 C_{n,\beta} A\bigl(1+\log(1+\log B)\bigr).
\]
\end{lemma}
\begin{proof}
Write $m=Mw$ and $b=\int_\Sph w\,d\sigma$. Then $0<b\le m\le Aw$ almost everywhere. First take a finite-corner test $g$ with $\|g\|_\infty\le\lambda$. Let $R_h$ be the smooth truncations of Subsection~\ref{subsec:scalar-truncations}. On $\{m<Bb\}$ split $g$ into the pieces $g_i$ supported where $2^ib\le m<2^{i+1}b$. There are at most $J=\lceil\log_2 B\rceil$ pieces, starting at $i=0$. In Lemma~\ref{lem:bump-sum} take target $w$, $t=\lambda$ and $\gamma_i=2^{i+1}b$. Since $\sum_i\gamma_i\|g_i\|_{L^1_0}\le2\|g\|_{1,m}$, at height $\lambda/4$ the cost in $\lambda\Phi_w$ is at most $C(1+\log(e+J))\|g\|_{1,m}$.

For $g_{\rm hi}=g\ind_{\{m\ge Bb\}}$, both signs of the real and imaginary parts of every $R_hg_{\rm hi}$, $h>0$, are bounded above by the constant positive operator
\[
 D=B\int_\Sph(|g_{\rm hi}|+|g_{\rm hi}^*|)\,d\sigma .
\]
The spectral cut of $D$ at $\lambda/8$ controls these outputs at $\lambda/4$ and costs at most $8b\tau(D)\le16\|g_{\rm hi}\|_{1,m}$ in $\lambda\Phi_w$. Taking the meet proves the bounded-input estimate for every $0<h\le1$.

Apply the bounded-input reduction of Subsection~\ref{subsec:log-projection} with target $u=w$, exponent $r=1$ and $I=(0,1]$. Its integrability hypothesis holds because $m=Mw\le Aw$. The preceding two cuts give $C_{\rm test}=C_{n,\beta}(1+\log(e+J))$ at every height $\lambda\ge\|g\|_\infty$, $\lambda>0$. Thus the same order holds for all $F\in L^1(m)$. At height $\lambda/2$ use this estimate for the smooth truncations and Lemma~\ref{lem:bump-max} for $R_h-U_h$. The latter contributes at most $C\|F\|_{1,m}$ to $\lambda\Phi_w(1-e)$. Since $J=\lceil\log_2 B\rceil$ and $m\le Aw$, the meet gives the asserted bound.
\end{proof}

\begin{proof}[Proof of Theorem~\ref{thm:intermediate}]
Use the fixed blocks \eqref{eq:sum} with $a_j=j^{\alpha-1}$ and put $k_\alpha=\sum_{j\ge2}a_jk_j$. The size, H\"older and annular estimates and the $L^2$ truncation bound follow for each block and their sum from the proof of Proposition~\ref{prop:moving}. Since $k_j$ vanishes when $\rho(x,y)\le d_j$, we have $\|k_j\|_\infty\le d_j^{-Q}$. The formula for $d_j$ gives $\log(1/d_j)\le C_n jL_j$. Since $L_j=2^{Qj}$, $1+\log(1+\log(d_j^{-Q}))\le C_n j$.

After dividing each block by the same dimensional bound (with the cutoff fixed), Lemma~\ref{lem:bounded-kernel-levels} and Theorem~\ref{thm:scalar-kernel-criterion} bound its hard-truncation constant by $C_nA\min\{j,\log(e+A)\}$. Apply the block estimate to $F\ind_{B_j}$ at height $\lambda/a_j$. If $e_j$ is the resulting projection, take $e=\sum_j\ind_{B_j}e_j+\ind_{(\bigcup_j B_j)^c}1$. On $B_j$ each hard truncation equals that of the $j$th weighted block, so $e$ controls the whole family at height $\lambda$. Normality of the trace and disjointness give
\[
 \lambda\Phi_w(1-e)=\sum_j\lambda\Phi_w(\ind_{B_j}(1-e_j))
 \le C_n A\sum_j a_j\min\{j,\log(e+A)\}\,\|F\ind_{B_j}\|_{1,w}.
\]
The source norms sum to at most $\|F\|_{1,w}$. The resulting constant is bounded by
\[
 C_n A\sup_{j\ge2} j^{\alpha-1}\min\{j,\log(e+A)\}
 \le C_n A\bigl(\log(e+A)\bigr)^\alpha .
\]
Here $j^{\alpha-1}\min\{j,x\}\le x^\alpha$ follows by considering $j\le x$ and $j>x$. Use the hard-truncation cut at height $\lambda/2$. By Lemma~\ref{lem:bump-max}, one further cut $e_{\rm err}$ controls every error in \eqref{eq:class-error} at height $\lambda/2$ with $\lambda\Phi_w(1-e_{\rm err})\le C A\|F\|_{1,w}$. Their meet works at height $\lambda$. This proves the upper bound for $\mathcal T$.

Fix the dimensional constant $C_*$ in $[w_j]_{A_1}\le C_*2^{Qj}$ from Proposition~\ref{prop:moving}. For each sufficiently large $A$, choose $j$ with $C_*2^{Qj}\le A<C_*2^{Q(j+1)}$. Then $L_j\asymp A$ and $j\asymp\log A$. The separated test in the proof of Proposition~\ref{prop:moving} gives
\[
 \mathcal V_{\mathcal T}(A)\ge
 a_j\lambda_j\,\frac{w_j(E_j)}{w_j(G_j)}
 \gtrsim j^\alpha L_j\gtrsim A(\log A)^\alpha .
\]
For bounded $A\ge2$, the same test with $j=2$ and $w=1$ gives a fixed positive lower bound. For $m\ge2$ and $0<\rho(x,y)\le\min_{2\le j\le m}d_j$ all blocks through $m$ vanish. At most one later block contributes, so $\rho(x,y)^Q|k_\alpha(x,y)|\le a_{m+1}$ there. Since $a_{m+1}\to0$, the vanishing is uniform.
\end{proof}

\section{Two-weight criteria for radial profiles and distance weights}\label{sec:profiles}
Fix a finite-corner test $F=pFp$ and a height $\lambda>0$. To integrate estimates for different balls we associate to the entire radial family a function of $x$, independent of the target weight. Let $\mathcal E$
consist of the projections $e\in\N$, $e\le p$, such that
\[
 \sup_{0<r\le1}\|e\Sz_r F e\|_\infty\le\lambda .
\]
For $e\in\mathcal E$ let $d_e(x)=\tau(p-e(x))$ be the discarded fiber trace, equivalently $d_e=(\Id\otimes\tau|_{p\M p})(p-e)$. Put $d_{F,\lambda}=\operatorname*{ess\,inf}_{e\in\mathcal E}d_e$ with respect to $\sigma$. The zero projection belongs to $\mathcal E$, and $0\le d_e\le\tau(p)$. For $0\le a\in L^1(\sigma)$ the same trace formula gives $\Phi_a(p-e)=\int_\Sph d_e\,a\,d\sigma$.

\begin{lemma}\label{lem:cut-density}
For every nonnegative integrable $a$ on $\Sph$,
\begin{equation}\label{eq:cut-density}
 \inf_{e\in\mathcal E}\int_\Sph d_e\,a\dd\sigma
   =\int_\Sph d_{F,\lambda}\,a\dd\sigma .
\end{equation}
\end{lemma}
\begin{proof}
For $e,f\in\mathcal E$ let $A=\{d_e\le d_f\}$. Centrality of $\ind_A$ makes $\ind_A e+\ind_{A^c}f$ admissible at every radius. Its density is $\min(d_e,d_f)$. Choose densities whose unweighted integrals tend to $c=\inf_{e\in\mathcal E}\int d_e\,d\sigma$, and let $d_j$ be their successive finite minima. Then $d_j\downarrow d$ almost everywhere and $\int d\,d\sigma=c$, since $0\le d_j\le\tau(p)$. For every admissible $e$, each $\min(d_j,d_e)$ has integral at least $c$. Passing to the limit gives $\int\min(d,d_e)\,d\sigma\ge c=\int d\,d\sigma$, hence $d\le d_e$ almost everywhere. Conversely, each $d_j$ is the density of an admissible cut, so $d_{F,\lambda}\le d_j$ almost everywhere. Thus $d=d_{F,\lambda}$ almost everywhere. For each integrable $a\ge0$, dominated
convergence gives $\int d_j a\,d\sigma\downarrow\int d_{F,\lambda}a\,d\sigma$.
Each $d_j$ comes from a single admissible cut, proving \eqref{eq:cut-density}.

Adjoining $1-p$ to a corner cut preserves its cost because every $\Sz_r F$ is supported on $p$. Conversely, a global admissible $q$ restricts to the corner cut $p\wedge q\le q$. The operator $(1-q)p$ has right support $p-(p\wedge q)$ and left support at most $1-q$, so $\Phi_a(p-(p\wedge q))\le\Phi_a(1-q)$ for each target $a$. Thus \eqref{eq:cut-density} equals $\inf_q\Phi_a(1-q)$ over global cuts. Taking $a$ to be indicators shows that $d_{F,\lambda}$ is independent of the containing corner up to null sets.
\end{proof}

\subsection{A single center}\label{sec:pair}
Use the ball volume $b$ and diameter $D_0$ of Subsection~\ref{sec:geometry}. For scalar $a\in L^1(\sigma)$ define
\[
 H_\xi a(y)=\langle a\rangle_{B(\xi,2\rho(\xi,y))}\quad(y\ne\xi),
 \qquad H_\xi a(\xi)=\langle a\rangle_\Sph .
\]
For each finite-corner test $F$ write $f(y)=\tau(|F(y)|)$.
\begin{lemma}\label{lem:cap-testing}
Every ball $B=B(\xi,s)$ and every finite-corner test function satisfy
\begin{equation}\label{eq:cap-testing}
 \lambda\int_B d_{F,\lambda}\dd\sigma
 \le C_n\int_\Sph \tau(|F(y)|)\,H_\xi\ind_B(y)\dd\sigma(y).
\end{equation}
\end{lemma}
\begin{proof}
Write $2B=B(\xi,2s)$. Apply the unweighted case of Theorem~\ref{thm:generalnecessity}, including $r=1$, to $F\ind_{2B}$ at height $\lambda/2$. It gives a projection $e_0\le p$ with $\lambda\Phi_1(p-e_0)\le C_n\int_{2B}f\,d\sigma$.

For $x\in B$ and $y\notin2B$, one has $\rho(x,y)\ge\rho(\xi,y)/2$. The size estimate of Lemma~\ref{lem:variation} gives $|K_r(x,y)|\le C_n\rho(\xi,y)^{-Q}$ for $0<r\le1$. Define the positive operator $L\in p\M p$ by the ultraweak integral
\[
 L=C_n\int_{(2B)^c}
     \frac{|F(y)|+|F(y)^*|}{\rho(\xi,y)^Q}\dd\sigma(y).
\]
Set $P=\ind_{[0,\lambda/2]}(L)$ in the corner. For unit vectors $z,w$ in its range,
integrating \eqref{eq:polar-form} against $|K_r(x,y)|$ gives
$2|\langle\Sz_r(F\ind_{(2B)^c})(x)z,w\rangle|
\le\langle Lz,z\rangle+\langle Lw,w\rangle\le\lambda$ on $B$.
Thus $\ind_B(e_0\wedge P)$ is admissible for every $0<r\le1$. Since $\lambda\tau(p-P)\le2\tau(L)$ and $\tau(|F(y)^*|)=f(y)$, subadditivity of the discarded trace on $B$ gives
\[
 \lambda\int_B d_{F,\lambda}\dd\sigma\le C_n
 \left(\int_{2B} f\dd\sigma+
 \sigma(B)\int_{(2B)^c}\frac{f(y)}{\rho(\xi,y)^Q}\dd\sigma(y)\right).
\]
For $R=\rho(\xi,y)>0$, concentricity gives $H_\xi\ind_B(y)=\min\{1,b(s)/b(2R)\}$. By \eqref{eq:balls} this is at least $c_n$ on $2B\setminus\{\xi\}$ and at least $c_n\sigma(B)R^{-Q}$ off $2B$. The value $H_\xi\ind_B(\xi)=\sigma(B)$ does not affect the integral.
\end{proof}

\begin{proof}[Proof of Theorem~\ref{thm:radial-pair} for a single center]
Lemma~\ref{lem:necessary} gives both lower estimates. For the upper estimate, after absorbing $\mu(\{\xi\})$ into $\psi$, take $\mu=\delta_\xi$. Up to a null set, each superlevel set of $u(x)=\psi(\rho(x,\xi))$ is empty, the whole sphere, or a ball centered at $\xi$, since the boundary of each such ball has zero surface measure. Integrating \eqref{eq:cap-testing} over the levels with $d_{F,\lambda}$ fixed gives
\begin{equation}\label{eq:local-source}
 \lambda\int_\Sph d_{F,\lambda}\,u\dd\sigma
 \le C_n\int_\Sph \tau(|F(y)|)\,H_\xi u(y)\dd\sigma(y).
\end{equation}
Lemma~\ref{lem:cut-density} identifies the left side of \eqref{eq:local-source} with
$\lambda$ times the infimum of the discarded $u$-trace over global cuts. For each
nonzero test one may approach this infimum within $\epsilon\|F\|_{1,v}/\lambda$
and then let $\epsilon\downarrow0$ in the constant defining $V(v,u)$. The ball
defining $H_\xi u(y)$ contains $y$, so $H_\xi u\le Mu\le\mathcal A(v,u)v$ almost
everywhere. It follows that
\begin{equation}\label{eq:source-comparison}
 c_n\mathcal A(v,u)\le W(v,u)\le2V(v,u)
 \le C_n\|H_\xi u/v\|_\infty\le C_n\mathcal A(v,u).
\end{equation}
\end{proof}

For a fixed target $u$, call a positive integrable source $v$ \emph{admissible} if $V(v,u)<\infty$.
Since $V(cv,u)=c^{-1}V(v,u)$ for $c>0$, size comparisons between admissible sources
require a normalization.

\begin{corollary}\label{cor:minimal-source}
Let $u(x)=\psi(\rho(x,\xi))$ be positive and integrable, with $\psi$ nonincreasing.
An admissible source exists if and only if
\begin{equation}\label{eq:logmoment}
 \int_\Sph u(x)\left(1+\log^+\frac{1}{\rho(x,\xi)}\right)\dd\sigma(x)<\infty .
\end{equation}
In that case $H_\xi u$ is admissible and $H_\xi u\le C_n W(v,u)v$ almost everywhere
for every admissible $v$. Among sources normalized by $V(v,u)\le1$, a dimensional
multiple of $H_\xi u$ is minimal up to dimensional constants.
\end{corollary}
\begin{proof}
If $H_\xi u$ is integrable, \eqref{eq:source-comparison} gives $V(H_\xi u,u)\le C_n$,
so $V(C_n H_\xi u,u)\le1$ by scaling. Conversely, Lemma~\ref{lem:necessary}
gives $H_\xi u\le Mu\le C_n W(v,u)v\le 2C_n V(v,u)v$ almost everywhere.
This proves the minimality statement and reduces existence to the integrability of $H_\xi u$. For $R=\rho(x,\xi)>0$, the factor multiplying $u(x)$ in Tonelli's formula for $\int H_\xi u\,d\sigma$ is
\[
 \int_{R/2}^{D_0}\frac{db(s)}{b(2s)}
 \asymp_n \log\frac1{b(R/2)}
 \asymp_n 1+\log^+\frac1R .
\]
Indeed, doubling gives $b(2s)\asymp_n b(s)$, and integration of $db/b$ gives the logarithm since $b(D_0)=1$. The last comparison follows from \eqref{eq:balls} near zero and $b(D_0/2)<1$ away from zero. Thus $H_\xi u$ is integrable exactly under \eqref{eq:logmoment}.
\end{proof}

For example, let $h=\rho(\cdot,\xi)^2$. For $\gamma>1$ take $u=h^{-n}(\log(e/h))^{-\gamma}$ near the pole and extend the profile by a positive constant from a sufficiently small radius so that it remains nonincreasing. By \eqref{eq:density}, $u$ is integrable, while \eqref{eq:logmoment} is finite exactly when $\gamma>2$. Thus for $1<\gamma\le2$ this integrable target has no integrable admissible source.

\subsection{Measures of centers}\label{sec:centers}
Let $\mu$ be as in Theorem~\ref{thm:radial-pair}, with support $E$. Write $R(y)=\rho(y,E)=\inf_{\xi\in E}\rho(y,\xi)$ and $E_t=\{R<t\}$. If $x\in E_t$ and $0<t\le D_0$, choose $\eta\in E$ with $\rho(x,\eta)<t$. Then $\mu(B(x,2t))\ge\mu(B(\eta,t))\ge\kappa^{-1}(t/(2D_0))^d\mu(E)$ by \eqref{eq:center-growth}. Since $\int_\Sph\mu(B(x,s))\,d\sigma(x)=b(s)\mu(E)$ by Tonelli's theorem, integration over $E_t$ gives $\sigma(E_t)\le C_{d,\kappa}t^{-d}b(2t)\le C_{n,d,\kappa}t^{Q-d}$. In particular $\sigma(E)=0$. For $y\notin E$ put $H_Ea(y)=\langle a\rangle_{B(y,4R(y))}$. Here the ball is
centered at $y$. The average $H_\xi$ in the preceding subsection uses a ball centered
at $\xi$. Values of $H_Ea$ on the null set $E$ are immaterial.

\begin{lemma}\label{lem:centers}
For $t>0$ let $U_t(x)=\mu(B(x,t))$. Under \eqref{eq:center-growth},
\begin{equation}\label{eq:center-cap}
 J_t(y):=\int_E H_\xi\ind_{B(\xi,t)}(y)\dd\mu(\xi)
 \le C_{n,d,\kappa}\,H_E U_t(y)\qquad(y\notin E).
\end{equation}
\end{lemma}
\begin{proof}
For $t>D_0$ both $J_t$ and $H_EU_t$ equal $\mu(E)$. For $0<t\le D_0$, fix $y\notin E$, choose a nearest point $\eta\in E$, and put $s=R(y)$, $T=\max\{s,t\}$. The integrand in \eqref{eq:center-cap} is $\min\{1,b(t)/b(2\rho(y,\xi))\}$. It is at most $C_n(t/T)^Q$ on $E\cap B(y,2T)$ since $\rho(y,\xi)\ge s$. On the shell $2^jT\le\rho(y,\xi)<2^{j+1}T$, $j\ge1$, the bound is $C_n2^{-jQ}(t/T)^Q$ by \eqref{eq:balls}. As $B(y,2^{j+1}T)\subset B(\eta,3\cdot 2^jT)$ for $j\ge0$, \eqref{eq:center-growth} gives
\begin{equation}\label{eq:center-series}
 J_t(y)\le C_n\kappa 3^d(t/T)^Q\mu(B(\eta,T))
                    \sum_{j=0}^\infty 2^{-j(Q-d)}.
\end{equation}
The sum is $(1-2^{-(Q-d)})^{-1}$. This is the step that requires $d<Q$ and
accounts for the dependence of the upper estimate on $d$.

Put $D=B(y,4s)$. By Fubini, $H_E U_t(y)$ is the integral of $\sigma(D\cap B(\xi,t))/b(4s)$ against $\mu(\xi)$. Only $\xi\in B(\eta,6T)$ contribute, and the integrand is at most $\min\{1,b(t)/b(4s)\}$. By \eqref{eq:balls} and \eqref{eq:center-growth} this gives the upper bound in
\[
 H_E U_t(y)\asymp_{n,d,\kappa}(t/T)^Q\mu(B(\eta,T)).
\]
For $t\le s$, the intersection contains $B(\xi,t)$ whenever $\xi\in B(\eta,s)$, and $b(t)/b(4s)\ge c_n(t/s)^Q$. For $t\ge s$, it contains $B(\eta,s/2)$ whenever $\xi\in B(\eta,t/2)$. Here $b(s/2)/b(4s)\ge c_n$ and $\mu(B(\eta,t/2))\ge(\kappa 2^d)^{-1}\mu(B(\eta,t))$. These lower bounds and \eqref{eq:center-series} prove \eqref{eq:center-cap}.
\end{proof}

\begin{proof}[Proof of Theorem~\ref{thm:radial-pair} for a measure of centers]
For fixed $F,\lambda$, integrate \eqref{eq:cap-testing} for $B=B(\xi,t)$ against $\mu(\xi)$. Fubini's theorem and Lemma~\ref{lem:centers} give
\[
 \lambda\int_\Sph d_{F,\lambda}\,U_t\dd\sigma
       \le C_{n,d,\kappa}\int_\Sph f\,H_E U_t\dd\sigma .
\]
To recover the profile from its level sets, put $t_\alpha=\sup\{s\in(0,D_0]:\psi(s)>\alpha\}$, for $\alpha>0$, with $\sup\varnothing=0$ and $U_0=0$. For fixed $\alpha$, the indicators of $\{\psi(\rho(x,\xi))>\alpha\}$ and $\{\rho(x,\xi)<t_\alpha\}$ agree off the product-null sets $\rho(x,\xi)=0$ and $\rho(x,\xi)=t_\alpha$. Since $\alpha\mapsto t_\alpha$ is nonincreasing, Tonelli's theorem gives $u=\int_0^\infty U_{t_\alpha}\,d\alpha$ almost everywhere. Integrating in $\alpha$ and using $H_Eu\le Mu$ gives the upper bound by \eqref{eq:cut-density}.
Lemma~\ref{lem:necessary} gives the lower bounds, and Subsection~\ref{subsec:stopping}
extends the finite estimate to $L^1(v)$ with $r=1$ included.
\end{proof}

At $d=Q$ take $\mu=\sigma$, so that $E=\Sph$ and $U_t\equiv b(t)$. For $0<t<1/4$ and every $y$, the integral of the single-center averages is
\[
 \int_\Sph H_\xi\ind_{B(\xi,t)}(y)\,d\sigma(\xi)
 = b(t/2)+b(t)\int_{t/2}^{D_0}\frac{db(s)}{b(2s)}
 \asymp_n b(t)\bigl(1+\log(1/t)\bigr)
\]
by the calculation in Corollary~\ref{cor:minimal-source}. Here the averaged target $u$ is constant by unitary invariance. As $u\le\mathcal A(v,u)v$, Theorem~\ref{thm:generalnecessity} with weight one gives $V(v,u)\le C_n\mathcal A(v,u)$. Thus the logarithm measures the loss in summing the single-center estimates.

\subsection{Distance to a regular set}
For $d\ge0$, a probability measure $\mu$ with support $E$ is \emph{$d$-regular} if there are $c_0,C_0>0$ such that
\begin{equation}\label{eq:regular}
 c_0 t^d\le\mu(B(\eta,t))\le C_0t^d
 \qquad(\eta\in E,\ 0<t\le D_0).
\end{equation}
For $s>D_0$ each ball has mass one. Hence $\mu(B(\eta,s))\le\max\{C_0,D_0^{-d}\}s^d$ for all $s>0$, and \eqref{eq:center-growth} holds with $\kappa$ depending only on $d,c_0,C_0$.

For a $d$-regular support with $d<Q$, disjoint packing and maximal covering in
\eqref{eq:regular} show that $E\cap B(\eta,s)$ needs $\asymp (s/t)^d$ balls of radius $t$ for $\eta\in E$ and $0<t\le s\le D_0$.
Putting $\delta=Q-d$, Dyda et al.~\cite[Theorem~1.1]{DydaEtAl} thus give
$\rho(\cdot,E)^{-\beta}\in A_p$ exactly for $-(p-1)\delta<\beta<\delta$ if $p>1$,
and membership in $A_1$ exactly for $0\le\beta<\delta$.
We use tube averages to estimate the weak constants for general decreasing profiles.
\begin{theorem}\label{thm:tubes}
Let $E=\operatorname{supp}\mu$ for a $d$-regular probability measure $\mu$ on $\Sph$,
with $0\le d<Q$. Put $R(x)=\rho(x,E)$ and $\delta=Q-d$. Let $\varphi:[0,D_0]\to[0,\infty]$ be nonincreasing and suppose $u(x)=\varphi(R(x))$ is positive almost everywhere and integrable. For $0<R\le D_0$ set
\[
 h_\varphi(R)=\frac{\delta}{R^\delta}\int_0^R\varphi(t)t^{\delta-1}\dd t .
\]
For every positive locally integrable source $v$,
\begin{equation}\label{eq:tube-source}
 c_n\mathcal A(v,u)\le W(v,u)\le2V(v,u)
 \le C\,\|h_\varphi(R(\cdot))/v\|_\infty
 \le C'\mathcal A(v,u),
\end{equation}
where $C,C'$ depend only on $n,d,c_0,C_0$. In particular, for the one-weight pair $v=u=R^{-\beta}$ and $0\le\beta<\delta$ both weak constants have order $\delta/(\delta-\beta)$, uniformly in $\beta$.
\end{theorem}
\begin{proof}
Since $E=\operatorname{supp}\mu$, \eqref{eq:regular} gives, for $0<t\le D_0$,
\[
 U_t(x)\le C t^d\ind_{E_t}(x),\qquad
 \ind_{E_t}(x)\le C t^{-d}U_{2t}(x).
\]
For $x\in E_t$, a nearest point $\eta\in E$ satisfies $B(\eta,t)\subset B(x,2t)$. The lower bound in \eqref{eq:regular} gives the second inequality. For the first, $U_t=0$ off $E_t$. If $x\in E_t$, a nearest point $\eta$ gives $B(x,t)\subset B(\eta,2t)$, whose mass is at most $Ct^d$.

For $y\notin E$ put $s=R(y)$ and $m_t(y)=\min\{1,(t/s)^\delta\}$. For $0<t\le2D_0$ and $T=\max\{s,t\}$, a nearest point $\eta$ satisfies $\mu(B(\eta,T))\asymp T^d$ by \eqref{eq:regular} and $\mu(E)=1$. For $D_0<t\le2D_0$, $H_EU_t=1\asymp_{n,d}t^d$ and $m_t=1$. For $0<t\le D_0$, the proof of Lemma~\ref{lem:centers} gives $H_E U_t(y)\asymp (t/T)^QT^d=t^d m_t(y)$. Applying $H_E$ to the preceding bounds for $U_t$ and $\ind_{E_t}$ and using $m_t\le m_{2t}\le2^\delta m_t$ gives
\[
 H_E\ind_{E_t}(y)\asymp m_t(y)\qquad(0<t\le D_0,\ y\notin E).
\]
For the operator estimate, integrate \eqref{eq:cap-testing} at radius $2t$ over the centers and apply \eqref{eq:center-cap}. The upper bound for $\ind_{E_t}$ gives
\[
 \lambda\int_{E_t}d_{F,\lambda}\dd\sigma
 \le C t^{-d}\int_\Sph f\,H_E U_{2t}\dd\sigma
 \le C\int_\Sph f\,m_t\dd\sigma .
\]
For $t>D_0$ the tube is the whole sphere, $m_t=1$, and the cut estimate is the unweighted bound. For $t>0$ the inclusions $E_t\subset\{R\le t\}\subset E_{2t}$ and $m_t\le m_{2t}\le2^\delta m_t$ give the same two-sided comparison for $H_E\ind_{\{R\le t\}}$ by monotonicity. The cut estimate for $E_{2t}$ gives the upper bound on the closed tube with the same factor $2^\delta$.

For $s=R(y)>0$, the probability measure $\delta z^{\delta-1}dz/s^\delta$ on $(0,s)$ gives both $\{z<t\}$ and $\{z\le t\}$ mass $m_t(y)$. The nonempty superlevel sets of $\varphi$ are initial intervals in $[0,D_0]$.
A singleton $\{0\}$ contributes zero since $\sigma(E)=0$. The open and closed tube estimates therefore give
\[
 H_Eu(y)\asymp h_\varphi(R(y))\quad(y\notin E),\qquad
 \lambda\int_\Sph d_{F,\lambda}\,u\dd\sigma
 \le C\int_\Sph f\,h_\varphi(R(\cdot))\dd\sigma .
\]
The constants depend only on $n,d,c_0,C_0$. Since $H_Eu\le Mu$, \eqref{eq:cut-density} and Lemma~\ref{lem:necessary} give \eqref{eq:tube-source}. For $\mathcal A(v,u)<\infty$, Subsection~\ref{subsec:stopping} gives the full-space cut, including $r=1$.

For the power weights, integrate $U_t\le Ct^d\ind_{E_t}$. Since $\int U_t\,d\sigma=b(t)$, we get $\sigma(E_t)\ge c\,t^\delta$ for small $t$. Together with the upper bound of Subsection~\ref{sec:centers}, this gives $\sigma(E_t)\asymp t^\delta$. For $\beta>0$, layer integration gives $R^{-\beta}\in L^1$ exactly when $\int_0^1 t^{\delta-\beta-1}\,dt<\infty$. For $\varphi(s)=s^{-\beta}$ and $0\le\beta<\delta$, direct integration gives $h_\varphi(s)=\delta s^{-\beta}/(\delta-\beta)$. Now $h_\varphi(R)\le C Mu$ gives $[u]_{A_1}\ge c\delta/(\delta-\beta)$, and \eqref{eq:tube-source} gives both weak bounds uniformly in $\beta$.
\end{proof}

\section{Point power weights}\label{sec:point-powers}
By unitary invariance we may fix $\xi=e_1$. Then $w_\alpha=h^\alpha$,
where $h(x)=|1-x_1|=\rho(x,e_1)^2$. Write $L^p_\alpha=L^p(w_\alpha)$
for the amplified space and $L^p_\alpha(\Sph)=L^p(\Sph,w_\alpha\,d\sigma)$
for the scalar space.
The single-center criterion reduces the weak estimate to the $A_1$ characteristic. For the strong estimates we use annuli about $e_1$ for the upper bound and a sector in the disk for the lower bound.

\subsection{Weak estimates and strong upper bounds}\label{sec:upper}
\begin{lemma}\label{lem:density}
The image of $\sigma$ under $h$ has a density $m_n$ on $(0,2)$ satisfying
\begin{equation}\label{eq:density}m_n(u)\le C_nu^{n-1}\ (0<u<2),\qquad m_n(u)\ge c_nu^{n-1}\ (0<u<1/2).\end{equation}
\end{lemma}
\begin{proof}
By \eqref{eq:push}, the distribution of $h$ is the image of $\mu_n$ under $w\mapsto|1-w|$. Putting $w=1-ue^{i\theta}$ and using $|w|<1$ gives
\[
 m_n(u)=\frac{n-1}{\pi}u^{n-1}
 \int_{|\theta|<\arccos(u/2)}(2\cos\theta-u)^{n-2}\dd\theta,
 \qquad 0<u<2 .
\]
The angular integral is bounded above. For $u<1/2$, restricting to $|\theta|\le\pi/3$ gives the lower bound in \eqref{eq:density}.
\end{proof}

\begin{lemma}\label{lem:Ap}
For $1<p<\infty$, $w_\alpha\in A_p(\Sph)$ if and only if $-n<\alpha<n(p-1)$. In this range,
\begin{equation}\label{eq:Ap-intro}
 [w_\alpha]_{A_p}\asymp_{n,p}
 \frac1{n+\alpha}\left(\frac1{n-\alpha/(p-1)}\right)^{p-1}.
\end{equation}
Also, $w_\alpha\in A_1(\Sph)$ if and only if $-n<\alpha\le0$, and for $0\le\beta<n$,
\begin{equation}\label{eq:A1power}[w_{-\beta}]_{A_1}\asymp_n\frac1{n-\beta}.\end{equation}
\end{lemma}
\begin{proof}
For $s>-n$ and $0<R^2<1/2$, \eqref{eq:balls} and \eqref{eq:density} give
\[
 \langle h^s\rangle_{B_\rho(e_1,R)}
 \asymp_n R^{-2n}\int_0^{R^2}u^{n+s-1}\,du
 =\frac{R^{2s}}{n+s}.
\]
The choices $s=\alpha,-\alpha/(p-1)$ give the lower bound in
\eqref{eq:Ap-intro}. For $0\le\beta<n$ the essential infimum of
$h^{-\beta}$ there is $R^{-2\beta}$, giving the lower bound in
\eqref{eq:A1power}. Centered integrals diverge for $s\le-n$, and positive
powers have essential infimum zero on centered balls.

For $B=B_\rho(x,r)$ let $d=\rho(x,e_1)$. If $d\le2r$, put
$t=\min\{9r^2,2\}$. Then $h\le t$ on $B$ and $\sigma(B)\asymp_n t^n$
by \eqref{eq:balls}. By \eqref{eq:density},
$\langle h^s\rangle_B\le C_n t^s/(n+s)$ for $s>-n$. The factors $t^\alpha$ and $(t^{-\alpha/(p-1)})^{p-1}$ cancel in the $A_p$ product and $h^{-\beta}\ge t^{-\beta}$ gives
the $A_1$ bound. If $d>2r$, then $d/2<\rho(y,e_1)<3d/2$ on $B$.
The relevant exponents lie in bounded intervals, so the characteristic
on $B$ is at most $C_{n,p}$ for $A_p$ and $C_n$ for $A_1$.
The weighted arithmetic--geometric mean inequality gives
$(n+\alpha)(n-\alpha/(p-1))^{p-1}\le n^p$, and $n-\beta\le n$.
Taking the supremum over balls proves \eqref{eq:Ap-intro} and \eqref{eq:A1power}.
\end{proof}

\begin{proof}[Proof of the weak estimates in Theorem~\ref{thm:strong}]
By Theorem~\ref{thm:generalnecessity} and Lemma~\ref{lem:Ap}, either weak estimate
holds exactly when $-n<\alpha\le0$. In that range $w_\alpha$ is nonincreasing in
$\rho(x,e_1)$, so the single-center case of \eqref{eq:pair} gives
$W(w_\alpha)\asymp_n V(w_\alpha)\asymp_n[w_\alpha]_{A_1}$. Formula
\eqref{eq:A1power} now gives \eqref{eq:weak-main}.
\end{proof}

To compare point powers with the smooth weights in
\eqref{eq:tree-characteristics}, we first estimate the Fujii--Wilson characteristic.
\begin{equation}\label{eq:point-characteristics}
 [w_\alpha]_{A_\infty}\asymp_n [w_\alpha]_{A_1}
 \asymp_n (n+\alpha)^{-1}\qquad(-n<\alpha\le0).
\end{equation}
Fix $B_0=B_\rho(e_1,1/4)$. If $0<R=\rho(x,e_1)<1/8$, then
$x\in B_\rho(e_1,2R)\subset B_0$. The centered average computed in the proof of
Lemma~\ref{lem:Ap} gives
\[
 M(w_\alpha\ind_{B_0})(x)
 \ge\langle w_\alpha\rangle_{B_\rho(e_1,2R)}
 \gtrsim_n (n+\alpha)^{-1}w_\alpha(x).
\]
The same calculation gives
$w_\alpha(B_\rho(e_1,1/8))/w_\alpha(B_0)\asymp_n 2^{-2(n+\alpha)}$,
which is bounded below uniformly in $\alpha$. Integrating the preceding maximal
bound on this smaller ball proves the lower estimate in \eqref{eq:point-characteristics}.
The upper estimate follows from $[w_\alpha]_{A_\infty}\le[w_\alpha]_{A_1}$.

Fix an integer $J\ge2$ and put $L=2^{QJ}$, $\alpha_J=-n+1/L$ and
$u_J=h^{\alpha_J}$. For $\epsilon>0$ the smooth positive function
$u_{J,\epsilon}=(h^2+\epsilon^2)^{\alpha_J/2}$ is nonincreasing in $\rho(x,e_1)$.
It is comparable to $\min\{u_J,\epsilon^{\alpha_J}\}$ with constants depending only
on $n$. Since $M(\min\{u_J,c\})\le\min\{Mu_J,c\}$ for $c>0$, we obtain
$[u_{J,\epsilon}]_{A_1}\lesssim_n [u_J]_{A_1}\lesssim_n L$.
As $\epsilon\downarrow0$, $u_{J,\epsilon}\uparrow u_J$, and
$M(u_{J,\epsilon}\ind_{B_0})\uparrow M(u_J\ind_{B_0})$ by taking the supremum of
the increasing ball averages. Monotone convergence on the fixed ball $B_0$ gives
convergence of its Fujii--Wilson quotient. We may therefore choose
$\widetilde u_J=u_{J,\epsilon_J}$ with $[\widetilde u_J]_{A_\infty}\gtrsim_n L$.

Both characteristics are now of order $L$ for each of $w_J$ and $\widetilde u_J$.
The single-center case of \eqref{eq:pair} gives
$W(\widetilde u_J)\asymp_n V(\widetilde u_J)\asymp_n [\widetilde u_J]_{A_1}$.
By \eqref{eq:tree-characteristics} and \eqref{eq:sharp-scalar-growth},
\begin{equation}\label{eq:smooth-weight-comparison}
 \frac{W(w_J)}{W(\widetilde u_J)}
 \asymp_n\frac{V(w_J)}{V(\widetilde u_J)}
 \asymp_n\log(e+L).
\end{equation}

For $1<p<\infty$ write $p'=p/(p-1)$.
The annuli $A_j=\{2^{-j-1}<h\le2^{-j}\}$, $j\ge-1$, partition
$\Sph\setminus\{e_1\}$, and $\sigma(A_j)\le C_n2^{-jn}$ by \eqref{eq:density}.
For $x\in A_j$, $y\in A_k$ and $|j-k|>4$, the larger distance to $e_1$
is at least twice the smaller. The triangle inequality and Lemma~\ref{lem:variation} give
\begin{equation}\label{eq:separation}
 \sup_{0\le r\le1}|K_r(x,y)|\le C_n\max\{h(x),h(y)\}^{-n}.
\end{equation}
\begin{proposition}\label{prop:strong-upper}
If $1<p<\infty$ and $-n<\alpha<n(p-1)$, then for every nonempty finite $I\subset(0,1]$ and $F\in L^p_\alpha$,
\[
 \|T_IF\|_{L^p(w_\alpha;\ell_\infty(I))}
 \le C_{n,p}\left(\frac1{n+\alpha}+\frac1{n(p-1)-\alpha}\right)\|F\|_{p,w_\alpha}.
\]
\end{proposition}
\begin{proof}
Put $Y=L^p(\M;\ell_\infty(I))$. First take a finite-corner test supported
on finitely many annuli. Write $F_k=\ind_{A_k}F$ and
$g_k=2^{-k\alpha/p}\|F_k\|_{L^p_0}$. On $A_k$,
$h^\alpha\asymp_{n,p}2^{-k\alpha}$ uniformly in \eqref{eq:range}, so
$\sum_k g_k^p\asymp_{n,p}\|F\|_{p,w_\alpha}^p$.

For $|k-j|\le4$, $2^{-j\alpha}\asymp_{n,p}2^{-k\alpha}$. Apply
\eqref{eq:weightedfamily} at $w=1$ with $M_p\le C_{n,p}$ from
Subsection~\ref{subsec:compare-strong}. The $F_k$ have disjoint supports and each $k$
occurs for at most nine indices $j$. Hence \eqref{eq:fiber-norm} gives
\[
 \sum_j 2^{-j\alpha}
 \left\|\ind_{A_j}T_I\!\left(\sum_{|k-j|\le4}F_k\right)\right\|_{L^p(\sigma;Y)}^p
 \le C_{n,p}\sum_k g_k^p .
\]
For $|k-j|>4$, the off-diagonal integral represents every coordinate,
including $r=1$. The tuple $(c_ra)_{r\in I}$ has fiber norm $\max_r|c_r|\,\|a\|_{L^p(\M)}$ by the proof of Lemma~\ref{lem:strongfamily}. Thus \eqref{eq:separation} and
H\"older's inequality give on $A_j$
\[
 \|T_IF_k(x)\|_Y\le C_n2^{n\min(j,k)}
       \sigma(A_k)^{1/p'}\|F_k\|_{L^p_0}.
\]
Set $a=(n(p-1)-\alpha)/p$ and $b=(n+\alpha)/p$. Both are positive
and $a+b=n$. Taking the weighted norm on $A_j$ bounds this term by
$C_{n,p}2^{-jb+n\min(j,k)-ka}g_k$. The factor is $2^{-(k-j)a}$ for
$k>j$ and $2^{-(j-k)b}$ for $k<j$. Since $\sum_{\ell\ge1}2^{-\ell a}=(2^a-1)^{-1}\le(a\log2)^{-1}$
and likewise for $b$, Young's inequality on $\ell^p$ gives
$C_{n,p}(a^{-1}+b^{-1})\|F\|_{p,w_\alpha}$. Since $a^{-1}+b^{-1}\ge4/n$, this
absorbs the neighboring terms. Finite-corner tests are dense in $L^p_\alpha$,
and restricting each test to $\bigcup_{j=-1}^J A_j$ converges in that norm.
\end{proof}

\subsection{Strong lower bounds and necessity}\label{sec:lower}
Pott and Reguera~\cite[Section~5, (5.1)--(5.2)]{PottReguera} used a power test and control of the kernel argument to prove sharpness for the Bergman projection on the upper half-plane. We pass to the first-coordinate disk to apply a sector test.

\begin{lemma}\label{lem:fiber}
For $g\in L^2(\D,\mu_n)$ and $f(y)=g(y_1)$,
\[
 (\Sz f)(x)=P_{n-2}g(x_1)\quad\text{almost everywhere},\qquad
 P_{n-2}g(z)=\int_\D(1-z\bar w)^{-n}g(w)\,d\mu_n(w).
\]
The integral defines $P_{n-2}g(z)$ for $g\in L^1(\mu_n)$ and $|z|<1$.
\end{lemma}
\begin{proof}
For $0<r<1$, average the absolutely convergent series for $K_r(x,y)$ over $(y_1,y')\mapsto(y_1,e^{i\theta}y')$. Only the terms independent of $y'$ survive. By \eqref{eq:push}, $\Sz_r f(x)=P_{n-2}g(rx_1)$. For $|x_1|<1$ the disk integral converges to $P_{n-2}g(x_1)$ by dominated convergence. This set has full measure, and $\Sz_r f\to\Sz f$ in $L^2(\sigma)$.
\end{proof}

\begin{proof}[Proof of the strong estimates in Theorem~\ref{thm:strong}]
Proposition~\ref{prop:strong-upper} gives the upper bounds. For every real $\alpha$, \eqref{eq:radial-liminf} with $v=u=w_\alpha$ gives
\[
 N_{p,\alpha}\le \liminf_{r\uparrow1}\|\Sz_r\|_{L^p_\alpha\to L^p_\alpha}
 \le N^*_{p,\alpha},
\]
because each singleton $I=\{r\}$ is included in the radial supremum.

Put $\vartheta=1/(16n)$ and take the sector
\[
 D=\{1-u e^{i\phi}:0<u<1/4,\ |\phi|<\vartheta\}\subset\D .
\]
For $z=1-u e^{i\phi}$ and $w=1-v e^{i\theta}$ in $D$,
$1-z\bar w=u e^{i\phi}+v e^{-i\theta}-uv e^{i(\phi-\theta)}$.
Since $uv\le(u+v)/8$, its real part is at least $(u+v)/2$, its imaginary part has modulus at most $2\vartheta(u+v)$, and its modulus is at most $2(u+v)$. Thus $|\arg(1-z\bar w)|\le4\vartheta$ and
\[
 \operatorname{Re}(1-z\bar w)^{-n}\ge c_n(u+v)^{-n}
 \qquad(z,w\in D).
\]
In these coordinates $d\mu_n(w)=\tfrac{n-1}{\pi}(2\cos\theta-v)^{n-2}v^{n-1}\,dv\,d\theta\asymp_n v^{n-1}\,dv\,d\theta$ on $D$. For $0<\epsilon<1$ put $g_\epsilon(w)=\ind_D(w)|1-w|^{-n+\epsilon}$. For $z\in D$ every contribution to the real part is nonnegative. Keeping $v<u$ gives
\[
 \operatorname{Re}P_{n-2}g_\epsilon(z)
 \ge c_n u^{-n}\int_0^u v^{\epsilon-1}\,dv
 =\frac{c_n}{\epsilon}g_\epsilon(z).
\]
Take $\alpha=(n-\epsilon)(p-1)$. By \eqref{eq:push} the lift $f_\epsilon(x)=g_\epsilon(x_1)$ has finite, nonzero $L^p_\alpha(\Sph)$ norm, since $|g_\epsilon(w)|^p|1-w|^\alpha=g_\epsilon(w)\in L^1(\mu_n)$. Apply Lemma~\ref{lem:fiber} to $g_m=\min\{g_\epsilon,m\}$. The bounded disk kernel at each $|z|<1$ gives $P_{n-2}g_m(z)\to P_{n-2}g_\epsilon(z)$. Fatou's lemma on $\{x:x_1\in D\}$ and monotone convergence of the source norms give
\begin{equation}\label{eq:upperedge}
 \|\Sz\|_{L^p_\alpha(\Sph)\to L^p_\alpha(\Sph)}
 \ge c_n/\epsilon\qquad
 (\alpha=(n-\epsilon)(p-1),\ 0<\epsilon<1).
\end{equation}
Multiplication by a projection $e\in\M$ with $0<\tau(e)<\infty$ scales
both norms by $\tau(e)^{1/p}$, giving the amplified lower bound.

Put $\alpha'=-\alpha/(p-1)$. In \eqref{eq:range}, the dual of $L^p(w_\alpha)$ under the pairing $(F,G)\mapsto\Phi_1(G^*F)$ is $L^{p'}(w_{\alpha'})$, since $w_{\alpha'}=w_\alpha^{-1/(p-1)}$. On finite-corner tests, self-adjointness on $L^2_0$ gives $\Phi_1(G^*\Sz F)=\Phi_1((\Sz G)^*F)$. Both weighted operators are bounded by Proposition~\ref{prop:strong-upper} with $I=\{1\}$, so density gives $N_{p,\alpha}=N_{p',\alpha'}$. For $\alpha=-n+\epsilon$ one has
$\alpha'=(n-\epsilon)(p'-1)$, so \eqref{eq:upperedge} at $p'$ gives the lower bound
at $-n$. In particular the lower edge diverges as $(n+\alpha)^{-1}$. At the upper
edge the test in \eqref{eq:upperedge} gives the other rate, since
$\epsilon^{-1}=(p-1)/(n(p-1)-\alpha)$. On the remaining compact subinterval of \eqref{eq:range} both reciprocals in \eqref{eq:strong-main} are bounded, and
$\Sz e=e$ gives $N_{p,\alpha}\ge1$.

If $\alpha\le-n$, the test set $E=\{|z_1|<1/2\}$ has positive measure and finite
$w_\alpha$-mass, while $w_\alpha(\Sph)=\infty$. By \eqref{eq:rotation-indicator},
$\Sz_r\ind_E$ is a nonzero constant at every $0<r\le1$, which excludes the strong bounds.
For $\alpha\ge n(p-1)$, choose small caps $U,V$ about $-e_1,e_1$, respectively,
with disjoint closures and $\operatorname{Re}K\ge c_n>0$ on $U\times V$.
This is possible because $K(-e_1,e_1)=2^{-n}$. Choose $0<h_0<1/2$ with $\{h<h_0\}\subset V$. Set $D_\delta=\{\delta<h<h_0\}$, $f_\delta=w_\alpha^{-1/(p-1)}\ind_{D_\delta}$ and $I_\delta=\int f_\delta\,d\sigma$. Then $\|f_\delta\|_{L^p(w_\alpha\,d\sigma)}^p=I_\delta$. On $U$ we have $|\Sz f_\delta|\ge c_n I_\delta$ by the uniform lower bound for $\operatorname{Re}K$ on $U\times V$. Since $0<w_\alpha(U)<\infty$, the norm ratio is at least $c_{n,\alpha,p} I_\delta^{1/p'}$, and \eqref{eq:density} gives
\[
 I_\delta\asymp_n\int_\delta^{h_0} t^{n-1-\alpha/(p-1)}\,dt\longrightarrow\infty
 \qquad(\delta\downarrow0).
\]
The divergence is logarithmic at $\alpha=n(p-1)$. Tensoring with $e$ and using $N_{p,\alpha}\le N^*_{p,\alpha}$ excludes both bounds.
\end{proof}

The behavior at the ends of \eqref{eq:range} determines the exponent in the $A_p$ bound.
\begin{corollary}\label{cor:sharpAp}
Fix $1<p<\infty$. For the boundary projection on $L^p(w)$, the least exponent in a
bound $C_{n,p}[w]_{A_p}^{\gamma}$ uniform over $w\in A_p$ and $\M$ is
$\gamma_p=\max\{1,1/(p-1)\}$. Let $J\subset(0,1)$ be nonempty, $R=\sup J$, and
require a bound in \eqref{eq:weightedfamily} uniform over the nonempty finite
$I\subset J$. The least exponent is $\gamma_p$ if $R=1$ and $1/p$ if $R<1$.
In the latter case the constant may depend on $R$. Both assertions remain true
if only singletons $I=\{r\}$ are tested.
\end{corollary}
\begin{proof}
Lemma~\ref{lem:strongfamily} and Subsection~\ref{subsec:compare-strong}
give sufficiency. At the two ends \eqref{eq:Ap-intro} has orders
$(n+\alpha)^{-1}$ and $(n(p-1)-\alpha)^{-(p-1)}$. By \eqref{eq:strong-main}
these force $\gamma\ge1$ and $\gamma\ge1/(p-1)$, already for scalars.
If $R=1$, choose $r_j\in J$ with $r_j\uparrow1$. The boundary norm is at most
$\liminf_j\|\Sz_{r_j}\|$ by \eqref{eq:radial-liminf}, so singletons impose both
restrictions on $\gamma$.
If $R<1$, put $Y=L^p(\M;\ell_\infty(I))$. The tuple $(c_ra)_{r\in I}$ has
$Y$-norm $\max_{r\in I}|c_r|\,\|a\|_{L^p(\M)}$. Hence the triangle inequality for
the $Y$-valued integral and $|K_r|\le(1-R)^{-n}$ give
\[
 \|T_IF(x)\|_Y\le(1-R)^{-n}\int_\Sph\|F(y)\|_{L^p(\M)}\,d\sigma(y).
\]
Integrating in $x$, applying H\"older in $y$ and using the whole-sphere $A_p$ test
give the upper bound $(1-R)^{-n}[w]_{A_p}^{1/p}$ by \eqref{eq:fiber-norm}, uniformly in $I$.
For the lower bound take a set
$E=\{|z_1|<b\}$ of measure $1/2$, which exists by \eqref{eq:push}.
For $A\ge2$ put $w_A=\ind_E+A\ind_{E^c}$. Then $[w_A]_{A_p}\le A$.
By \eqref{eq:rotation-indicator}, $\Sz_r\ind_E=1/2$, and
\[
 \frac{\|\Sz_r\ind_E\|_{L^p(w_A\,d\sigma)}}
      {\|\ind_E\|_{L^p(w_A\,d\sigma)}}=\frac{(1+A)^{1/p}}{2}.
\]
The scalar test also works in every nonzero semifinite algebra after multiplication
by a nonzero finite-trace projection.
\end{proof}

\section{Powers transverse to a complex subsphere}\label{sec:subspace}
Theorem~\ref{thm:strong} treats a singularity at one point. For a complex subsphere the tube estimate of Theorem~\ref{thm:tubes} gives the weak endpoint, while coordinate rotations yield an exact boundary norm on $L^2$.

Fix $1\le k<n$ and put $\ell=n-k$. For $z=(z',z'')\in\Sph\subset\mathbb C^k\times\mathbb C^\ell$, write $t=|z''|^2$ and $E_k=\{t=0\}$. For $\alpha\in\mathbb R$ put $\omega_\alpha=t^\alpha$ off the null set $E_k$. For $\zeta\in\mathbb T^n$ write $\zeta z=(\zeta_1z_1,\ldots,\zeta_nz_n)$ and
$\zeta^m=\prod_i\zeta_i^{m_i}$ for $m\in\mathbb Z^n$. The block of index $m$ consists
of the functions satisfying $F(\zeta\,\cdot)=\zeta^m F$ in the weighted space for
each $\zeta$. For a holomorphic monomial $(z')^{\gamma'}(z'')^{\gamma''}$,
$|\gamma'|$ is its tangential degree and $|\gamma''|$ its transverse degree.
We use the tuple norms of Theorem~\ref{thm:strong}.

\begin{theorem}\label{thm:subspace}
Each of $W(\omega_\alpha)$ and $V(\omega_\alpha)$ is finite exactly for $-\ell<\alpha\le0$. In that range
$W(\omega_\alpha)\asymp_{n,k}V(\omega_\alpha)\asymp_{n,k}\ell/(\ell+\alpha)$.
The boundary $L^2(\omega_\alpha)$ norm and the supremum of the radial tuple norms over nonempty finite $I\subset(0,1)$ are finite exactly for $|\alpha|<\ell$. There the two norms are comparable with universal constants, and in every nonzero semifinite algebra
\begin{equation}\label{eq:gamma-norm}
 \|\Sz\|_{L^2(\omega_\alpha)\to L^2(\omega_\alpha)}
     =\frac{\sqrt{\Gamma(\ell+\alpha)\Gamma(\ell-\alpha)}}{\Gamma(\ell)} .
\end{equation}
Here $\Gamma$ is Euler's gamma function.
For fixed $\ell$, both norms have order $(\ell-|\alpha|)^{-1/2}$ as $|\alpha|\uparrow\ell$. For $|\alpha|<\ell$ and $0<r<1$ a block attaining the norm of $\Sz_r$ has
transverse degree zero and tangential degree $m=\max\{0,\lceil|\alpha|/\sqrt{1-r^2}-n\rceil\}$.
In the full scalar space $L^2(\omega_\alpha\,d\sigma)$, $z_1^m/\omega_\alpha$
attains this norm. For this fixed $r$ a bounded scalar extremizer exists exactly when $-\ell<\alpha\le0$.
\end{theorem}
For the individual norms we use coordinate rotations. The tuple estimate also requires the circle Poisson semigroup.
Barrett and Lanzani~\cite[Corollary~23 and Proposition~26]{BarrettLanzani}
obtained rank-one blocks at nonnegative indices for the Leray transform on a class
of convex Reinhardt domains in $\mathbb C^2$, with zero blocks at the other indices.

\begin{lemma}\label{lem:torus}
Let $u,v$ be positive integrable weights. For $\gamma\in\mathbb N_0^n$ and measurable $h\ge0$ put $m_\gamma(h)=\int_\Sph|z^\gamma|^2h(z)\,d\sigma(z)$, allowing $+\infty$.
If $u,v$ are invariant under coordinatewise rotations, then for $0<r\le1$, with $\Sz_1=\Sz$,
\[
 \|\Sz_r\|_{L^2(v)\to L^2(u)}
 =\sup_{\gamma\in\mathbb N_0^n}r^{|\gamma|}
       \frac{[m_\gamma(u)m_\gamma(v^{-1})]^{1/2}}{m_\gamma(1)}.
\]
For the following comparison $v$ may be any positive integrable weight. If $u$ is invariant under the common rotations $z\mapsto e^{i\theta}z$, then for $J=(0,1)$ or $J=(0,1]$
\begin{equation}\label{eq:hopf-max}
 \|\Sz\|_{L^2(v)\to L^2(u)}
 \le \sup_{\substack{\varnothing\ne I\subset J\\ |I|<\infty}}
 \|T_I\|_{L^2(v)\to L^2(u;\ell_\infty(I))}
 \le C_2\|\Sz\|_{L^2(v)\to L^2(u)} ,
\end{equation}
with a universal $C_2$, allowing infinite norms. The lower bound requires no rotation invariance.
\end{lemma}
\begin{proof}
With $H=L^2(\M,\tau)$ identify $L^2(w)$ with $L^2(w\,d\sigma;H)$. Assume first
that both weights are invariant under coordinatewise rotations. With normalized Haar
measure the orthogonal projection onto block $m\in\mathbb Z^n$ is
$F_m=\int_{\mathbb T^n}\overline{\zeta^m}F(\zeta\,\cdot)\,d\zeta$ in each space. Density of holomorphic polynomials gives Hardy range $z^m H$ on component $m\in\mathbb N_0^n$ and zero on all other components.
Orthogonal projection and radial evaluation give
$m_\gamma(1)(\Sz_r F_\gamma)(z)=r^{|\gamma|}z^\gamma\int_\Sph\overline{y^\gamma}F_\gamma(y)\,d\sigma(y)$.
Put $u_j=\min\{u,j\}$. On tests the unweighted Hardy expansion converges in $L^2(u_j)$ since $u_j\le j$.
Write $B_r$ for the moment supremum in the statement. If $B_r<\infty$, orthogonality and Cauchy--Schwarz give
$\|\Sz_r F\|_{2,u_j}^2\le B_r^2\sum_\gamma\|F_\gamma\|_{2,v}^2\le B_r^2\|F\|_{2,v}^2$.
Let $j\uparrow\infty$ and use density of tests.

Take $F=z^\gamma v^{-1}\ind_D p$, where $p$ is a nonzero finite-trace projection and
$D$ is torus-invariant with $v^{-1}$ bounded there. For $F\ne0$, $\tau(p)$ cancels and
\[
 \frac{\|\Sz_rF\|_{2,u}^2}{\|F\|_{2,v}^2}
 =r^{2|\gamma|}\frac{m_\gamma(u)m_\gamma(v^{-1}\ind_D)}{m_\gamma(1)^2}.
\]
Taking $D=\{v^{-1}\le N\}$ and then $N\uparrow\infty$ gives the reverse inequality at each $r$, including infinite norms. For these torus-invariant weights the moment formula shows that the individual norms increase to the boundary norm as $r\uparrow1$.

For arbitrary $u,v$, \eqref{eq:radial-liminf} at $p=2$ gives the lower bound in \eqref{eq:hopf-max} by taking single radii.

If $u$ is invariant under common rotations and the boundary norm is finite, then
$\Sz F\in L^2_0\cap L^2(u)$ for every test $F$. Approximation in $L^2((1+u)\,d\sigma;H)$
identifies the two Poisson averages. Thus $\Sz_rF=Q_r\Sz F$ in $L^2(u)$,
and the target-space Poisson bound in Lemma~\ref{lem:strongfamily} gives
$\|T_IF\|_{L^2(u;\ell_\infty(I))}\le C_2\|\Sz F\|_{2,u}$. Extend by density.
\end{proof}

\begin{proof}[Proof of Theorem~\ref{thm:subspace}]
Let $\sigma_j$ be normalized surface measure on $\partial\B^j$. For $z=(\sqrt{1-t}\,\xi,\sqrt t\,\eta)$
the angular factors $(1-t)^{k-1/2}$, $t^{\ell-1/2}$ and the speed $(2\sqrt{t(1-t)})^{-1}$ give
density $t^{\ell-1}(1-t)^{k-1}/\mathrm B(\ell,k)$ relative to $dt\,d\sigma_k(\xi)\,d\sigma_\ell(\eta)$, where $\mathrm B$ is the beta function.
For $\gamma=(\gamma',\gamma'')$ of degrees $a=|\gamma'|$, $b=|\gamma''|$, the $t$-factor in $|z^\gamma|^2$ is $(1-t)^at^b$. Thus
\begin{equation}\label{eq:transverse-moment}
 \frac{m_\gamma(t^s)}{m_\gamma(1)}
 =\frac{\mathrm B(\ell+b+s,k+a)}{\mathrm B(\ell+b,k+a)}
 \qquad(s>-\ell-b).
\end{equation}
The moment is infinite for $s\le-\ell-b$, with logarithmic divergence at equality.
If $\alpha\le-\ell$, $\omega_\alpha(\Sph)=\infty$, which excludes both weak bounds
by Theorem~\ref{thm:generalnecessity}. For $E=\{1/2<t<3/4\}$ we have
$0<\omega_\alpha(E)<\infty$ and $\Sz_r\ind_E=\sigma(E)>0$ by \eqref{eq:rotation-indicator}.
Testing $\ind_E p$ in a nonzero finite corner rules out the strong estimates for every $0<r\le1$.

If $\alpha>0$, the whole-sphere $A_1$ test fails since $\operatorname*{ess\,inf}\omega_\alpha=0$.
For $-\ell<\alpha\le0$ this infimum is one, so \eqref{eq:transverse-moment} gives
$[\omega_\alpha]_{A_1}\ge m_0(\omega_\alpha)=\prod_{j=0}^{k-1}(\ell+j)/(\ell+\alpha+j)\ge\ell/(\ell+\alpha)$.
Apply Lemma~\ref{lem:necessary} for the weak lower bounds.
For the upper bound, $\sigma_k$ on $E_k$ is $2k$-regular by \eqref{eq:balls} in $\mathbb C^k$
if $k\ge2$, and by $|1-e^{i\theta}|\asymp|\theta|$ near zero if $k=1$. For $R=\rho(z,E_k)$,
minimization over $E_k$ gives $R^2=1-|z'|$ and $t=R^2(1+|z'|)$. Thus $2^{-\ell}R^{2\alpha}\le \omega_\alpha\le R^{2\alpha}$
off $E_k$ for $-\ell<\alpha\le0$. Comparing the source norm and discarded trace gives
$V(\omega_\alpha)\le2^\ell V(R^{2\alpha})\lesssim_{n,k}\ell/(\ell+\alpha)$ by \eqref{eq:tube-source} with $\delta=2\ell$.

For $\alpha\ge\ell$, \eqref{eq:transverse-moment} gives $m_0(t^{-\alpha})=\infty$. The zero-degree block in Lemma~\ref{lem:torus} then has infinite norm for every $0<r\le1$. For $|\alpha|<\ell$, Lemma~\ref{lem:torus} and the beta moment \eqref{eq:transverse-moment} give the squared block norm as the finite product
\[
 \frac{m_\gamma(t^\alpha)m_\gamma(t^{-\alpha})}{m_\gamma(1)^2}
 =\prod_{j=0}^{k+a-1}\left(1-\frac{\alpha^2}{(\ell+b+j)^2}\right)^{-1}.
\]
Here $\mathrm B(x,m)=(m-1)!/[x(x+1)\cdots(x+m-1)]$. For each $a$ the product
is largest at $b=0$, where it increases strictly in $a$ if $\alpha\ne0$.
By the gamma ratio asymptotic its limit is
$\Gamma(\ell+\alpha)\Gamma(\ell-\alpha)/\Gamma(\ell)^2$, proving \eqref{eq:gamma-norm}.
For $0<|\alpha|<\ell$ each block has strictly smaller norm. Orthogonality rules out a nonzero vector attaining the boundary norm.
Normalize $z_1^a/\omega_\alpha$ in scalar $L^2(\omega_\alpha\,d\sigma)$.
Equality in the block Cauchy--Schwarz estimate shows that the norm quotients
tend to the boundary norm as $a\to\infty$. For an algebra-valued sequence,
tensor these functions with $p/\sqrt{\tau(p)}$, where $0<\tau(p)<\infty$.
For $\alpha>0$, first cut to $\{t>1/N\}$ at each fixed $a$. Convergence in the
source norm and boundedness of the projection give the same limiting quotients on
finite-corner tests.
At $\alpha=0$ every nonzero constant with value in $L^2(\M)$ attains norm one. Since $\Gamma(s)\sim1/s$ at zero,
$\sqrt{\ell-|\alpha|}\,\|\Sz\|\to\sqrt{\Gamma(2\ell)}/\Gamma(\ell)$ as $|\alpha|\uparrow\ell$.
Formula \eqref{eq:hopf-max} applies to the radial tuples.

For one fixed $0<r<1$, multiply the squared block norm by $r^{2(a+b)}$. The maximum at fixed $a$ has $b=0$. The ratio from $a$ to $a+1$ is $r^2/(1-\alpha^2/(n+a)^2)$. It exceeds one exactly when $a<d_r=|\alpha|/\sqrt{1-r^2}-n$. Thus for $m=\max\{0,\lceil d_r\rceil\}$,
\[
 \|\Sz_r\|_{L^2(\omega_\alpha)\to L^2(\omega_\alpha)}^2
 =r^{2m}\prod_{j=0}^{k+m-1}\left(1-\frac{\alpha^2}{(\ell+j)^2}\right)^{-1}.
\]
The maximizing degrees are $m$ alone, or $m$ and $m+1$ when $d_r$ is a nonnegative
integer. Since $r<1$, a block with $b>0$ is strictly smaller than the one with the
same $a$ and $b=0$. In a maximizing block equality in Cauchy--Schwarz requires
a multiple of $z^\gamma/\omega_\alpha$, which belongs to the source space by
\eqref{eq:transverse-moment}. Orthogonality gives all nonzero scalar extremizers
as $P(z')/\omega_\alpha$, where $P$ has homogeneous terms only of the maximizing degrees.

These functions are bounded for $\alpha\le0$. For $\alpha>0$, the maximum principle
and continuity give an open patch of $\partial\B^k$ on which
$|P(\sqrt{1-t}\,\xi)|\ge c>0$ for small $t$. The beta density is positive there,
so $P(z')/t^\alpha$ is essentially unbounded. Cutting to $\{t>1/N\}$ gives bounded
tests converging in the source norm, with quotients tending to $\|\Sz_r\|$.
\end{proof}

\Needspace{7\baselineskip}
\begin{corollary}\label{cor:subspace-pair}
Let $\alpha,\beta>-\ell$, with source weight $t^\beta$ and target weight $t^\alpha$. Table~\ref{tab:transverse-pair} gives the necessary and sufficient conditions, with the uniform radial bound taken over all nonempty finite $I\subset(0,1)$. For $-\ell<\alpha<\beta<\ell$, put $\delta=\beta-\alpha$. The individual norms have the limit
\[
 \lim_{r\uparrow1}(1-r)^{\delta/2}\|\Sz_r\|_{L^2(t^\beta)\to L^2(t^\alpha)}
 =\frac{\sqrt{\Gamma(\ell+\alpha)\Gamma(\ell-\beta)}}{\Gamma(\ell)}
   \left(\frac{\delta}{2e}\right)^{\delta/2}.
\]
\end{corollary}
\begin{table}[!ht]
\caption{Two-weight bounds for source $t^\beta$ and target $t^\alpha$, with $\alpha,\beta>-\ell$.}\label{tab:transverse-pair}
\centering\small
\begin{tabular}{@{}ll@{}}
\hline
Estimate & Condition \\
\hline
Boundary weak $(1,1)$ or radial common projection & $\beta\le\min\{\alpha,0\}$ \\
Strong $L^2$ at a fixed radius $0<r<1$ & $\beta<\ell$ \\
Boundary $L^2$ or uniform radial $L^2$ & $\beta<\ell$ and $\beta\le\alpha$ \\
\hline
\end{tabular}
\end{table}
\begin{proof}
By Lemma~\ref{lem:necessary}, either weak bound implies
$\max\{m_0(t^\alpha),t^\alpha\}\le M(t^\alpha)\lesssim t^\beta$.
Since $m_0(t^\alpha)>0$ and the beta density is positive near $0$, this requires
$\beta\le\min\{\alpha,0\}$. For $\beta\le\alpha$ we have $t^\alpha\le t^\beta$.
Theorem~\ref{thm:subspace} and \eqref{eq:fiber-norm} then give the weak estimates
when $\beta\le0$ and the strong estimates when $\beta<\ell$.

For $0<r<1$ and $\beta<\ell$, the bound $|K_r|\le(1-r)^{-n}$ and Cauchy--Schwarz give
\[
 \|\Sz_rF\|_{2,t^\alpha}\le(1-r)^{-n}[m_0(t^\alpha)m_0(t^{-\beta})]^{1/2}\|F\|_{2,t^\beta}.
\]
If $\beta\ge\ell$ the inverse moment diverges by \eqref{eq:transverse-moment},
so the zero block in Lemma~\ref{lem:torus} is unbounded at every $0<r\le1$.

Suppose $\alpha<\beta<\ell$. Put $G(x)=\Gamma(x+\alpha)\Gamma(x-\beta)/\Gamma(x)^2$ for $x\ge\ell$. At total degree $d=a+b$, Lemma~\ref{lem:torus} and \eqref{eq:transverse-moment} give squared block norm $r^{2d}G(\ell+b)/G(n+d)$. The gamma recurrence gives $G(x+1)/G(x)=(1+\alpha/x)(1-\beta/x)<1$ since the positive factors have arithmetic mean $1-\delta/(2x)<1$. Hence $b=0$ maximizes the block at each $d$.

By Stirling's formula, $a_d=1/G(n+d)\sim d^\delta$, so the boundary norm is infinite. The lower inequality in \eqref{eq:hopf-max} also excludes a uniform radial tuple bound. Set $s=-2\log r$. The maximum of $x^\delta e^{-x}$ is attained at $x=\delta$. Since $s\lfloor\delta/s\rfloor\to\delta$ and $a_d/d^\delta\to1$, comparison on the tail gives
\[
 \lim_{s\downarrow0}s^\delta\sup_{d\ge0}e^{-sd}a_d
   =(\delta/e)^\delta .
\]
The finitely many initial terms vanish after multiplication by $s^\delta$. The claimed limit follows from $(1-r)/s\to1/2$ and the block formula at $b=0$.
\end{proof}

\section*{Statements and Declarations}
\noindent\textbf{Funding.} This work was supported by the National Natural
Science Foundation of China (Grant No.~12401154).

\smallskip
\noindent\textbf{Data availability.} No datasets were generated or
analysed in this theoretical study.

\smallskip
\noindent\textbf{Competing interests.} The author declares no competing interests.

\smallskip
\noindent\textbf{Use of AI.} ChatGPT assisted with language editing. I used ChatGPT~6.2 to discuss and revise the tree arguments in Section~\ref{sec:logarithmic}, including the construction of a single target weight in the proof of Theorem~\ref{thm:logarithmic}(iii).

\renewcommand{\bibliofont}{\small}


\begin{thebibliography}{99}
\hypersetup{urlcolor=black}
\bibitem{BarrettLanzani} D. E. Barrett and L. Lanzani, \papertitlelink{10.1016/j.jfa.2009.04.011}{The spectrum of the Leray transform for convex Reinhardt domains in $\mathbb C^2$}, \emph{J. Funct. Anal.} \textbf{257} (2009), 2780--2819.
\bibitem{Buckley} S. M. Buckley, \papertitlelink{10.1090/S0002-9947-1993-1124164-0}{Estimates for operator norms on weighted spaces and reverse Jensen inequalities}, \emph{Trans. Amer. Math. Soc.} \textbf{340} (1993), 253--272.
\bibitem{CadilhacCondeParcet} L. Cadilhac, J. M. Conde-Alonso and J. Parcet, \papertitlelink{10.1016/j.matpur.2022.05.011}{Spectral multipliers in group algebras and noncommutative Calder\'on--Zygmund theory}, \emph{J. Math. Pures Appl.} \textbf{163} (2022), 450--472.
\bibitem{CoifmanRochberg} R. R. Coifman and R. Rochberg, \papertitlelink{10.1090/S0002-9939-1980-0565349-8}{Another characterization of BMO}, \emph{Proc. Amer. Math. Soc.} \textbf{79} (1980), 249--254.
\bibitem{CriadoSoria} A. Criado and F. Soria, \papertitlelink{10.4064/sm8357-3-2016}{Muckenhoupt--Wheeden conjectures in higher dimensions}, \emph{Studia Math.} \textbf{233} (2016), 25--45.
\bibitem{DuongLanzaniLiWick} X. T. Duong, L. Lanzani, J. Li and B. D. Wick, \papertitlelink{10.1007/s12220-026-02341-z}{The Cauchy--Szeg\H{o} projection for domains in $\mathbb C^n$ with minimal smoothness: weighted theory}, \emph{J. Geom. Anal.} \textbf{36} (2026), article 104.
\bibitem{DydaEtAl} B. Dyda, L. Ihnatsyeva, J. Lehrb\"ack, H. Tuominen and A. V. V\"ah\"akangas, \papertitlelink{10.1007/s11118-017-9674-2}{Muckenhoupt $A_p$-properties of distance functions and applications to Hardy--Sobolev-type inequalities}, \emph{Potential Anal.} \textbf{50} (2019), 83--105.
\bibitem{EdmundsKokilashvili} D. E. Edmunds and V. M. Kokilashvili, \papertitlelink{10.4153/CMB-1995-043-5}{Two-weighted inequalities for singular integrals}, \emph{Canad. Math. Bull.} \textbf{38} (1995), 295--303.
\bibitem{FanJiaoWuZhou} W. Fan, Y. Jiao, L. Wu and D. Zhou, \papertitlelink{10.1007/s00041-026-10238-2}{Weighted norm estimates of noncommutative Calder\'on--Zygmund operators}, \emph{J. Fourier Anal. Appl.} \textbf{32} (2026), article 25.
\bibitem{Galazka} T. Ga{\l}\k{a}zka, Y. Jiao, A. Os\k{e}kowski and L. Wu, \papertitlelink{10.1016/j.jfa.2023.110270}{The sharp weighted maximal inequalities for noncommutative martingales}, \emph{J. Funct. Anal.} \textbf{286} (2024), article 110270.
\bibitem{HongLaiRayXu} G. Hong, X. Lai, S. K. Ray and B. Xu, \papertitlelink{10.1007/s11856-025-2883-2}{Noncommutative maximal strong $L_p$-estimates of Calder\'on--Zygmund operators}, \emph{Israel J. Math.} \textbf{274} (2026), 21--38.
\bibitem{HongLaiXu} G. Hong, X. Lai and B. Xu, \papertitlelink{10.1007/s00208-022-02401-z}{Maximal singular integral operators acting on noncommutative $L_p$-spaces}, \emph{Math. Ann.} \textbf{386} (2023), 375--414.
\bibitem{Hyt} T. P. Hyt\"onen, \papertitlelink{10.1016/j.matpur.2021.10.007}{The $L^p$-to-$L^q$ boundedness of commutators with applications to the Jacobian operator}, \emph{J. Math. Pures Appl.} \textbf{156} (2021), 351--391.

\bibitem{HytonenKairema} T. Hyt\"onen and A. Kairema, \papertitlelink{10.4064/cm126-1-1}{Systems of dyadic cubes in a doubling metric space}, \emph{Colloq. Math.} \textbf{126} (2012), 1--33.
\bibitem{HytonenPerezMaximal} T. Hyt\"onen and C. P\'erez, \papertitlelink{10.1016/j.jmaa.2015.03.017}{The $L(\log L)^\epsilon$ endpoint estimate for maximal singular integral operators}, \emph{J. Math. Anal. Appl.} \textbf{428} (2015), 605--626.
\bibitem{HytonenPerezRela} T. Hyt\"onen, C. P\'erez and E. Rela, \papertitlelink{10.1016/j.jfa.2012.09.013}{Sharp reverse H\"older property for $A_\infty$ weights on spaces of homogeneous type}, \emph{J. Funct. Anal.} \textbf{263} (2012), 3883--3899.
\bibitem{JungeXu} M. Junge and Q. Xu, \papertitlelink{10.1090/S0894-0347-06-00533-9}{Noncommutative maximal ergodic theorems}, \emph{J. Amer. Math. Soc.} \textbf{20} (2007), 385--439.
\bibitem{KoranyiVagi} A. Kor\'anyi and S. V\'agi, \href{https://www.numdam.org/item/ASNSP_1971_3_25_4_575_0/}{Singular integrals on homogeneous spaces and some problems of classical analysis}, \emph{Ann. Scuola Norm. Sup. Pisa Cl. Sci.} (3) \textbf{25} (1971), 575--648.
\bibitem{LeeRim} J. Lee and K. S. Rim, \papertitlelink{10.1006/jmaa.2001.7731}{Weighted norm inequalities for pluriharmonic conjugate functions}, \emph{J. Math. Anal. Appl.} \textbf{268} (2002), 707--717.
\bibitem{LernerNazarovOmbrosi} A. K. Lerner, F. Nazarov and S. Ombrosi, \papertitlelink{10.2140/apde.2020.13.1939}{On the sharp upper bound related to the weak Muckenhoupt--Wheeden conjecture}, \emph{Anal. PDE} \textbf{13} (2020), 1939--1954.
\bibitem{LernerOmbrosiPerez} A. K. Lerner, S. Ombrosi and C. P\'erez, \papertitlelink{10.4310/MRL.2009.v16.n1.a14}{$A_1$ bounds for Calder\'on--Zygmund operators related to a problem of Muckenhoupt and Wheeden}, \emph{Math. Res. Lett.} \textbf{16} (2009), 149--156.
\bibitem{Lorist} E. Lorist, \papertitlelink{10.1007/s12220-020-00514-y}{On pointwise $\ell^r$-sparse domination in a space of homogeneous type}, \emph{J. Geom. Anal.} \textbf{31} (2021), 9366--9405.
\bibitem{PottReguera} S. Pott and M. C. Reguera, \papertitlelink{10.1016/j.jfa.2013.08.018}{Sharp B\'ekoll\'e estimates for the Bergman projection}, \emph{J. Funct. Anal.} \textbf{265} (2013), 3233--3244.
\bibitem{RegueraThiele} M. C. Reguera and C. Thiele, \papertitlelink{10.4310/MRL.2012.v19.n1.a1}{The Hilbert transform does not map $L^1(Mw)$ to $L^{1,\infty}(w)$}, \emph{Math. Res. Lett.} \textbf{19} (2012), 1--7.
\bibitem{RudinBall} W. Rudin, \papertitlelink{10.1007/978-1-4613-8098-6}{\emph{Function Theory in the Unit Ball of $\mathbb C^n$}}, Grundlehren der mathematischen Wissenschaften, vol. 241, Springer-Verlag, New York, 1980.
\bibitem{Sion} M. Sion, \papertitlelink{10.2140/pjm.1958.8.171}{On general minimax theorems}, \emph{Pacific J. Math.} \textbf{8} (1958), 171--176.

\bibitem{StockdaleWagner} C. B. Stockdale and N. A. Wagner, \papertitlelink{10.1512/iumj.2022.71.9052}{Weighted endpoint bounds for the Bergman and Cauchy--Szeg\H{o} projections on domains with near minimal smoothness}, \emph{Indiana Univ. Math. J.} \textbf{71} (2022), 2099--2125.
\bibitem{WagnerWick} N. A. Wagner and B. D. Wick, \papertitlelink{10.1016/j.aim.2021.107745}{Weighted $L^p$ estimates for the Bergman and Szeg\H{o} projections on strongly pseudoconvex domains with near minimal smoothness}, \emph{Adv. Math.} \textbf{384} (2021), article 107745.
\bibitem{Xia} J. Xia, \papertitlelink{10.1016/j.jfa.2003.08.006}{Bounded functions of vanishing mean oscillation on compact metric spaces}, \emph{J. Funct. Anal.} \textbf{209} (2004), 444--467.
\end{thebibliography}
\end{document}